\documentclass[11pt]{amsart}
\usepackage{enumerate}
\usepackage{amssymb}
\usepackage{amsthm}
\usepackage{amsmath}
\usepackage{amsfonts}
\usepackage{setspace}
\usepackage{graphicx}
\usepackage{xcolor}
\usepackage{hyperref}

\usepackage[lmargin=2.3cm,tmargin=2.3cm,bmargin=2.3cm,rmargin=2.3cm]{geometry}
\usepackage{indentfirst}

\makeatletter
\hypersetup{colorlinks=true}
\AtBeginDocument{\@ifpackageloaded{hyperref}
  {\def\@linkcolor{blue}
    \def\@citecolor{red}
     \def\@urlcolor{orange}

}{}}
\makeatother

\newcommand{\s}{\Sigma}

\newcommand{\e}{\varepsilon}

\newcommand{\Cr}{\mathcal{C}^{\infty}}
\newcommand{\Xr}{\chi^{\infty}}
\newcommand{\Or}{\Omega^{\infty}}
\newcommand{\rn}[1]{\mathbb{R}^{#1}}

\newcommand{\er}{\mathcal{O}}

\newcommand{\ag}{\alpha}
\newcommand{\bg}{\beta}

\newcommand{\dg}{\delta}
\newcommand{\sgn}{\textrm{sgn}}

\newtheorem {theorem} {Theorem}[section]
\newtheorem {prop} {Proposition}[section]

\newtheorem {lemma}  {Lemma}[section]

\newtheorem {remark}{Remark}[section]

 \newtheorem{definition}{Definition}[section]
\newtheorem {claim} {Claim}[section]
\newtheorem{mainthm}{Theorem}



\begin{document}

\title{Polycycles through Typical Singularities in 3D Nonsmooth Dynamical Systems}

\author{Ot\'avio M. L. Gomide}
\address{Department of Mathematics, UFG, IME, Goi\^ania-GO, 74690-900, Brazil.}
\email{otaviomarcal@ufg.br}

\author{Marco A. Teixeira}
\address{Department of Mathematics, UNICAMP, IMECC, Campinas-SP, 13083-970, Brazil.}
\email{teixeira@unicamp.br}

\subjclass[2020]{34A36, 34C23, 37G15}
\keywords{piecewise smooth vector fields, refractive systems, two-fold singularity, polycycles, crossing limit cycles}

\begin{abstract}
	Piecewise smooth vector fields find applications in several fields, including mechanical and electrical engineering, ecology, and others. In the present context, we consider systems in which $\mathbb{R}^3$ is divided by a two-dimensional switching surface $\Sigma$ into two regions, and in each of them the dynamics is given by a smooth vector field. As usual, we denote such a system by $Z=(X,Y)$, where $X$ and $Y$ act on each side of $\Sigma$.
	Our focus is the study of homoclinic-like polycycles associated with typical singularities in a class of three-dimensional piecewise smooth vector fields. These polycycles are closed curves formed by two trajectory curves, one from each smooth vector field, that begin and end at a point where both vector fields are tangent to the switching surface. We restrict attention to the refractive case, in which the components of the two vector fields that are normal to the switching surface coincide. Results for symmetric reversible systems are also presented.
	We show that, under generic conditions, such a polycycle is isolated among the closed orbits that surround it once. Moreover, under generic perturbations it either disappears or gives rise to a unique crossing limit cycle. We further show that the smoothness of the transition map induced by the flow near a two-fold singularity depends on the relative position of the two vector fields at that point.
\end{abstract}

\maketitle

\tableofcontents

\section{Introduction}\label{introsec}

Due to the inherent complexity of the problem and the coupling between local and global phenomena involved, we have chosen to present a detailed introduction which is divided into three parts. Subsection \ref{form_Sec} is devoted to providing a simple explanation of the problem studied in this paper. In Subsection \ref{hist_sec}, we detail the background and historical facts related to the problem, such as previous developments in the area and the main difficulties it presents, in order to justify its importance in the literature. Finally, Subsection \ref{mainint_sec} offers a description of the results obtained in this paper highlighting our contribution to the subject.

\subsection{Formulation of the problem} \label{form_Sec}

Applied problems in many areas of Science frequently present abrupt changes which lead to different regimes of behavior (see for instance \cite{Br}). Such features offer natural complications to the mathematical modeling of these phenomena, since classical smooth systems cannot take into account these regime transitions. In this scenario, Piecewise Smooth Vector Fields (PSVFs) have been extensively studied over the last decades as an attempt to provide an appropriate tool to model real problems displaying such behavior. In light of this, we are encouraged to study this class of systems.

A PSVF is typically defined on an $n$-dimensional manifold partitioned into a finite number of smooth submanifolds with boundary $G_i$, where each $G_i$ is associated with a smooth vector field $X_i$. The union of the boundaries of $G_i$ defines the so-called \textbf{switching manifold}, denoted by $\s$. In this paper, we consider PSVFs $Z=(X,Y)$ defined in an open set $M\subset\rn{3}$, where $X$ acts in $M^+$, $Y$ acts in $M^-$ and $\s$ is a smooth surface separating $M$ into the sets $M^+$ and $M^-$.

When we restrict $X$ to $M^+$ and $Y$ to $M^-$ and assume that they are defined over the boundary of these sets, we have vector fields defined in manifolds with boundary which display a new kind of singularity known as \textbf{tangential singularity}, which occurs at the points of the boundary where the vector field is tangent to it. This gives rise to the so-called \textbf{$\s$-singularities} of the PSVF $Z$, which are the points of the switching manifold where $X$ or $Y$ presents a tangential singularity. It is worth mentioning that such kind of singularity has no counterpart for smooth vector fields  and they are not necessarily isolated.

Among all $\s$-singularities of $3$-dimensional PSVFs, the \textbf{two-fold singularity} ($p\in\s$ where both $X$ and $Y$ present a quadratic contact with $\s$) has caught the attention of researchers due to its persistence under small perturbations and due to the complexity of its local structure. In particular, when $p$ is a two-fold singularity of $Z$ and the local orbits of $X$ and $Y$ through $p$ are contained in $M^+$ and $M^-$, respectively, except for the point $p$, then $p$ is called a \textbf{hyperbolic two-fold} and it has local invariant manifolds arriving at and departing from $p$ in finite time.

The existence of such local invariant manifolds may give rise to global objects that have no counterpart in the smooth framework. More specifically, if $p$ is a hyperbolic two-fold of $Z$ and the orbits of $X$ and $Y$ through $p$ return to the switching manifold at the same point for positive and negative time, respectively, it follows that the union of these two arcs is a closed curve $\Gamma_0$, which we refer as a \textbf{homoclinic-like $\s$-polycycle} through $p$ (see Figure \ref{gamma0_fig}).

We study PSVFs around a homoclinic-like $\s$-polycycle $\Gamma_0$ at a hyperbolic two-fold singularity. In light of the complex local structure of the two-fold singularity, we restrict ourselves to PSVFs $Z=(X,Y)$ such that, at the points of the switching manifold which are not $\s$-singularities, $X$ and $Y$ point to the same side of $\s$. This framework excludes sliding and escaping regions, since their presence near a two-fold singularity deserves further investigation, and the orbits of $Z$ are obtained by the concatenation of orbits of $X$ and $Y$, which implies that our results do not depend on the choice of a specific convention (such as Filippov's convention \cite{F}) to define the dynamics on $\s$. More specifically, we consider two classes of such PSVFs: the locally refractive ones, where $X$ and $Y$ have the same normal component on $\s$ near $p$, and the locally $\varphi$-weakly reversible ones, where the orbits of $Y$ are images of the orbits of $X$ through an involution $\varphi$.

In this work, we analyze under which conditions $\Gamma_0$ is isolated among the one-loop closed orbits of $Z$, and we describe how $\Gamma_0$ unfolds in generic one-parameter families when the isolation property holds.

\subsection{Historical background}\label{hist_sec}

The study of vector fields on manifolds with boundary is essential for understanding the dynamics of PSVFs.
Classical contributions in this field include the works by Andronov et al., Peixoto and Teixeira in dimension two (see \cite{ALGM, PP, T1}), and by Sotomayor, Teixeira, Vishik and Percell in higher dimensions (see \cite{ST, V, PE}). The tangential singularities of vector fields on manifolds with boundary are crucial in the classification of structural stability (see \cite{ST, PP}), and Vishik \cite{V} provided a local normal form for such generic tangencies using techniques from the Theory of Singularities such as the remarkable Malgrange Preparation Theorem. This normal form has been responsible for most general results on the characterization of the local dynamics of singularities of PSVFs, and is a fundamental tool in this paper.

In the PSVF context, the tangential singularities correspond to the so-called $\s$-singularities, which are known to exhibit rich local dynamics and play a central role in the qualitative description of the global phase space of PSVFs. Their classification, particularly under Filippov's convention \cite{F}, has been the subject of extensive study, especially in low-dimensional settings (see \cite{ ST, CJ1, GT, T2}).

Over the last years, special attention has been paid to $\s$-singularities of a particular class of PSVFs named \textbf{refractive systems} (or refracted systems). In fact, I. Ekeland proved in  \cite{Ekeland77} the existence of solutions for a one-dimensional variational problem. The Hamiltonian formulation of such problem leads to PSVF $Z=(X,Y)$ having a switching manifold where both $X$ and $Y$ have the same normal component on it, which means that $Z$ is a refractive system. His work has classified generic typical singularities in $2$-dimensional  refracted Hamiltonian vector fields. Later, Klok  addressed the same question in \cite{Klok84} for two-dimensional variational problems satisfying a homogeneity hypothesis.

Also, the interest of researchers in refractive systems goes beyond the theoretical reasons above, since they frequently appear in  automatic control problems (see \cite{luis} and references therein). In fact, works of Tsypkin \cite{Tsypkin55} and Anosov \cite{Anosov59} explored the class known as \textbf{relay systems}, which include an important class of refractive systems. A typical example of relay system is the linear PSVF $\dot{u}=Au+\textrm{sgn}(u_1)k$ in $\rn{n}$, where $A$ is a constant matrix and $k\in\rn{n}$ is a constant vector. If $k_1=0$, the two vector fields $Au+k$ and $Au-k$ have the same first component on $\s=\{u_1=0\}$. Therefore, every point of $\s$ is either a crossing point or a common tangency point, and no sliding motion can occur.

\subsubsection{Local scenario: two-fold singularities}

Among the $\s$-singularities, a particularly intriguing case is the two-fold singularity. In dimension two, these singularities are generic in one-parameter families of PSVFs, and their local structure (and its versal unfolding) has been studied in \cite{K}, among others. In dimension three, two-fold singularities are generic. Jeffrey developed intuitive normal forms for analyzing their local behavior (see \cite{CJ1}), and the locally structurally stable PSVFs at two-fold singularities have been classified in \cite{GT, GTSL}.

In this paper, we consider two classes of PSVFs which are relevant at a hyperbolic two-fold singularity $p$. The first one is composed by the \textit{locally refractive} PSVFs. In this class, the tangency sets of $X$ and $Y$ coincide, thus every tangency point is a two-fold singularity and, in dimension three, two-fold singularities appear in curves of $\s$. The local theory of refractive systems is well developed. In \cite{T82}, Teixeira studied when a pair of fold maps defined on the same space is topologically stable, which is a local problem that also appears in the analysis of two-fold singularities. Also, the typical singularities of relay systems and their one-parameter families were studied in \cite{luis, JT03, T2}, the codimension-one bifurcations of the typical singularities of refracted systems were described in \cite{BMT13}. As far as we know, non-local phenomena of refractive systems in dimension three, such as the global connections at their typical singularities, have not been described yet.

We notice that hyperbolic two-fold singularities appear naturally in the linear relay systems $\dot{x}=Ax+\sgn(x_1)k$, where $x=(x_1,\cdots, x_n)$, $A$ is a $n\times n$ matrix and $k=(k_1,\cdots,k_n)$ is  a vector in $\rn{n}$. In fact, for $n=3$, $k_1=0$ and $(Ak)_1>0$, the origin is a locally refractive hyperbolic two-fold singularity. In this example, $X(0)=k$ and $Y(0)=-k$ are anti-collinear, where $X(u)=Au+k$ and $Y(u)=Au-k$, which shows that the anti-collinear case, although non-generic, is meaningful from the point of view of applications.

The second class is composed by the \textit{locally $\varphi$-weakly reversible} PSVFs. In this class, the tangency sets of $X$ and $Y$ also coincide, and the vector fields are automatically anti-collinear at the two-fold singularities when the set $\textrm{Fix}(\varphi)$ of fixed points of $\varphi$ satisfies $\textrm{Fix}(\varphi)=\s$.

The natural tool to analyze the local dynamics of a PSVF near a $\s$-singularity is the so-called transition map (see \cite{AGN19}), which is the map induced by the crossing orbits of $Z$ between two transversal sections near the singularity. At a hyperbolic two-fold singularity, the regularity of the transition map depends strongly on the relative position of $X(p)$ and $Y(p)$, as we shall see below.

\subsubsection{Global scenario: $\s$-polycycles and chains}

In the PSVF setting, global phenomena increase the complexity of the qualitative analysis due to the emergence of new types of singular connections, such as those involving $\s$-singularities, which have no analogue in the smooth setting. The characterization of such global connections is challenging and there are few works exploring their features. Nevertheless, we are encouraged to explore this subject since understanding non-local connections between generic $\s$-singularities has meaningful implications for structural stability and bifurcation theory in PSVFs.

Global connections involving $\s$-singularities in planar Filippov systems have been investigated in \cite{AGN19, NTZ18}. Particularly, in \cite{AGN19}, Andrade et al. introduced methods to analyze certain non-local structures involving degenerate $\s$-singularities in planar Filippov systems, and in \cite{NTZ18} Novaes et al. described the bifurcation diagram of a homoclinic-like connection at a two-fold singularity in planar Filippov systems. In dimension three, the unfolding of a homoclinic-like connection involving a fold-regular singularity was studied in \cite{CICLOGT}, while chains of connections between invisible two-fold singularities, which give rise to a chaotic behavior, were analyzed in \cite{CHAINS}.

Inspired by the results in \cite{NTZ18}, we investigate a three-dimensional analogue of the homoclinic-like connection at a hyperbolic two-fold singularity. We notice that, in dimension three, the two-fold singularity is not isolated in $\s$, since it lies on a curve of two-fold singularities. Hence, the orbits of $Z$ near $\Gamma_0$ can either cross $\s$ near $p$ or touch the curve $S_{Z_0}$ of two-fold singularities containing $p$, and the analysis of the closed orbits near $\Gamma_0$ requires a careful description of how the flow carries $S_{Z_0}$ along $\Gamma_0$.

\subsection{Main results and structure of the paper} \label{mainint_sec}

\begin{figure}[htbp]
	\centering
	\includegraphics[width=\linewidth]{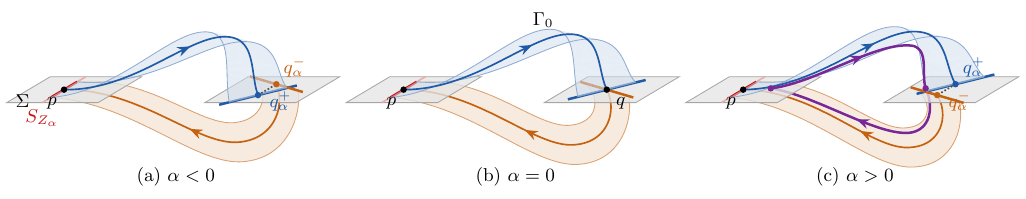}
	\caption{Unfolding of the homoclinic-like $\s$-polycycle $\Gamma_0$ described in Theorem \ref{refractivebif_thm} and Proposition \ref{refractivebif_prop} in a one-parameter family $Z_{\ag}=(X_{\ag},Y_{\ag})$. (a) For $\ag<0$, the orbits of $X_\ag$ and $Y_\ag$ through $p$ reach $\s$ at different points $q_\ag^+$ and $q_\ag^-$, and $Z_\ag$ has no one-loop closed orbits near $\Gamma_0$. (b) For $\ag=0$, $Z_0$ has the $\s$-polycycle $\Gamma_0$ which is isolated among the one-loop closed orbits as described by Theorem \ref{refractivess_thm}. (c) For $\ag>0$, the connection is also broken and $Z_\ag$ has a unique crossing limit cycle near $\Gamma_0$. The roles of the signs of $\ag$ may be exchanged.}
	\label{bifpolicycle_fig}
\end{figure}

In the locally refractive case, we show that two generic conditions control the dynamics of a PSVF $Z_0=(X_0,Y_0)$ near a $\s$-polycycle $\Gamma_0$ through a hyperbolic two-fold singularity $p$. The first one, called $(T)$, requires that the images $\gamma_0^+$ and $\gamma_0^-$ of $S_{Z_0}$ through the flows of $X_0$ and $Y_0$, which are contained in the switching manifold, are transverse at $q$, where $q$ is the point of $\Gamma_0\cap\s$ distinct from $p$. The second one, called $(AC)$, requires that $X_0(p)$ and $Y_0(p)$ are not anti-collinear. Under these conditions, $\Gamma_0$ is isolated among the one-loop closed orbits of $Z_0$ (Theorem \ref{refractivess_thm}), and in generic one-parameter families of locally refractive PSVFs, $\Gamma_0$ either disappears or it gives rise to a unique crossing limit cycle, depending on the sign of the bifurcating parameter (Theorem \ref{refractivebif_thm} and Proposition \ref{refractivebif_prop}). See Figure \ref{bifpolicycle_fig}. More precisely, the germs of locally refractive PSVFs near $Z_0$ which present such a $\s$-polycycle compose a codimension one submanifold, and the generic one-parameter families are the ones which are transverse to it. It means that, generically, $\Gamma_0$ is the result of a collision of a crossing limit cycle with the curve of two-fold singularities. After the collision, the one-loop closed orbits disappear. Notice that it agrees with the planar description in \cite{NTZ18} when restricted to the refractive case.

Hypothesis $(AC)$ is intrinsically related to the regularity of the transition map at $p$. We prove that, when $(AC)$ holds, the transition map is a homeomorphism onto its image which is not differentiable at the point $p_0$ in the transversal section $\widetilde{\s}$, where $p_0=\Gamma_0\cap\widetilde{\s}$ . For this reason, we do not work with the first return map. Instead, we construct the half return maps $\mathcal{H}_0^{\pm}$ induced by the flows of $X_0$ and $Y_0$ from $\s$ to $\s$, which are differentiable, and we analyze the closed orbits through the zeroes of the displacement map $\Delta_0=\mathcal{H}_0^+-\mathcal{H}_0^-$. These maps are characterized in the Fundamental Lemma (Lemma \ref{fundamental}), which is mainly based on the maps induced by the flow of $X_0$ and $Y_0$ near $p$ from the switching manifold $\s$ to transversal sections which are orthogonal to $\s$ and parallel to the curve $S_{Z_0}$. This choice avoids the singular coefficients that appear when sections parallel to $\s$ are used, and it provides a direct description of the first order of $\mathcal{H}_0^{\pm}$.

On the other hand, when $X_0(p)$ and $Y_0(p)$ are anti-collinear, the transition map is differentiable at $p_0$ with invertible derivative, and we construct a first return map near $\Gamma_0$ (Theorem \ref{notAC_thm}). Such map is the restriction of a diffeomorphism provided that the involutions of $\s$ induced by the folds of $X_0$ and $Y_0$ coincide, and we show that this condition can not be removed (see Remark \ref{counter_rem}). Since the anti-collinearity is not generic among locally refractive PSVFs, we analyze this case inside the class of locally $\varphi$-weakly reversible PSVFs, where it holds automatically. In this class, the transition map coincides with the restriction of $\varphi$, and we obtain the analogues of the previous results via the analysis of hyperbolic fixed points of the first return map (Theorems \ref{revss_thm} and \ref{revbif_thm}). Even though the conclusions are essentially the same, the proofs rely on completely different arguments that can not be unified.

All the results are illustrated by two explicit families in Subsection \ref{toymodelsec}, for which the displacement map and the first return map can be computed. The first one is a two-parameter family $Z_{\ag,\bg}$, for which the parameter $\ag$ measures the lack of anti-collinearity at the two-fold singularity, and $\bg$ breaks the $\s$-polycycle. For $\ag\neq 0$, we prove that a crossing limit cycle exists if, and only if, $\ag\bg>0$ and $\bg$ is small. For $\ag=0$, hypothesis $(AC)$ fails and, for $\bg=0$, $\Gamma_0$ is the boundary of a continuum of crossing periodic orbits, which shows that the conclusions of Theorems \ref{refractivess_thm} and \ref{refractivebif_thm} do not hold without $(AC)$. The second one is a family $\widetilde{Z}_{\bg}$ of locally $\varphi$-weakly reversible PSVFs which illustrates Theorems \ref{revss_thm} and \ref{revbif_thm}.

The paper is structured as follows. In Section \ref{prelimsec}, we introduce the basic definitions and properties of PSVFs, $\s$-singularities and polycycles. In Section \ref{mainresults}, we state the main results for locally refractive PSVFs (Subsection \ref{refsec}) and for locally $\varphi$-weakly reversible PSVFs (Subsection \ref{revsec}), and we present two illustrative examples in Subsection \ref{toymodelsec}. Finally, in Section \ref{proof_Sec}, we state and prove the Fundamental Lemma (Subsection \ref{fundamental_sec}) and we use it to prove the main results in the remaining subsections.

\section{Preliminaries} \label{prelimsec}

\subsection{Piecewise Smooth Vector Fields}

Let $M$ be an open bounded  connected set of $\rn{3}$ and let $f:M\rightarrow \rn{}$ be a smooth function having $0$ as a regular value. Therefore, $\s=f^{-1}(0)$ is an embedded codimension one submanifold of $M$ called \textbf{switching manifold} which splits it in the sets $M^{\pm}=\{p\in M; \pm f(p)>0\}$.

In order to analyze local and semi-local phenomena in this split space where the regions $M^+$ and $M^-$ present independent behavior, we make use of the germ language. More specifically, a \textbf{germ of piecewise smooth vector field} of class $\Cr$ at a compact set $\Lambda\subset M$ is an equivalence class  $\widetilde{Z}=(\widetilde{X},\widetilde{Y})$ of pairwise $\Cr$ vector fields defined as follows: $Z_{1}=(X_{1},Y_{1})$ and $Z_{2}=(X_{2},Y_{2})$ are in the same equivalence class if, and only if,
\begin{itemize}
	\item $X_{i}$ and $Y_{i}$ are defined in neighborhoods $U_{i}$ and $V_{i}$ of $\Lambda$ in $M$, respectively, $i=1,2$.
	\item There exist neighborhoods $U_{3}$ and $V_{3}$ of $\Lambda$ in $M$ such that $U_{3}\subset U_{1}\cap U_{2}$ and $V_{3}\subset V_{1}\cap V_{2}$.
	\item $X_{1}|_{U_{3}\cap \overline{M^{+}}}=X_{2}|_{U_{3}\cap\overline{M^{+}}}$ and $Y_{1}|_{V_{3}\cap \overline{M^{-}}}=Y_{2}|_{V_{3}\cap\overline{M^{-}}}$.
\end{itemize}
In this case,  if $Z=(X,Y)$ is an element of the equivalence class $\widetilde{Z}$, then $Z$ is said to be a representative of $\widetilde{Z}$.
The set of germs of piecewise smooth vector fields of class $\Cr$ at $\Lambda$ will be denoted by $\Or(\Lambda)$, or simply $\Or$.

We notice that the subspace $$\Xr=\{Z=(X,Y)\in\Or(\Lambda);\ X=Y\}$$
is the set of germs of vector fields of class $\Cr$ at $\Lambda$. For the sake of simplicity, a germ of vector field $Z=(X,X)$ will be referred simply by $X$. Throughout this paper, $\Or$ is endowed with the product $\mathcal{C}^{\infty}$ topology.

If $Z=(X,Y)\in\Or$ then a \textbf{piecewise smooth vector field} is defined in some neighborhood $V$ of $\Lambda$ in $M$ as
\begin{equation}\label{filippov}
	Z(p)=F_1(p)+\sgn(f(p)) F_2(p),
\end{equation}
where $F_1(p)=\frac{X(p)+Y(p)}{2}$ and $F_2(p)=\frac{X(p)-Y(p)}{2}$.%

The \textbf{Lie derivative} $Xf(p)$ of $f$ in the direction of the vector field $X\in \Xr$ at $p\in\Sigma$ is defined as $Xf(p)=\langle X(p), \nabla f(p)\rangle$ and captures the contact of $X$ with $\Sigma$. Consequently, the \textbf{tangency set} between $X$ and $\s$ is given by $$S_{X}=\{p\in\Sigma;\ Xf(p)=0\}.$$ The tangency set of $Z=(X,Y)$ will be called by $S_{Z}=S_{X}\cup S_{Y}$ and we refer a point of $S_Z$ as \textbf{$\s$-singularity}.

\begin{remark}
	Notice that the Lie derivative is well-defined for a germ $\widetilde{X}\in\Xr$ since all the elements in this class coincide in $\s$.
\end{remark}

We also define the higher order Lie derivatives of $f$ by the recurrence
$$X_{k}\cdots X_{1}f(p)=X_{k}(X_{k-1}\cdots X_{1}f)(p),$$
where $X_{1},\cdots, X_{k}\in \Xr$,i.e. $X_{k}\cdots X_{1}f(p)$ is the Lie derivative of the smooth function $X_{k-1}\cdots X_{1}f$ in the direction of the vector field $X_{k}$ at $p$. In particular, $X^{k}f(p)$ denotes $X_{k}\cdots X_{1}f(p)$, where $X_{i}=X$, for $i=1,\cdots,k$.

In this paper, we shall analyze a class of piecewise smooth vector fields $Z\in\Or$, named $\mathcal{S}^{\infty}$ , which satisfy that  if $p\in\s$, then either $p\in S_Z$ or $p\in\Sigma^{c}=\{q\in \Sigma;\ Xf(q)Yf(q)>0\}$ (which is referred as the \textbf{crossing region}).

In light of this, the definition of local trajectory of $Z=(X,Y)\in\mathcal{S}^{\infty}$ is relatively simple. In fact, if $p\in\s^c$, then the local orbit of $Z$ at $p$ is defined as the concatenation of the orbits of $X$ and $Y$ at $p$ and if $p\in S_Z$, then any oriented curve obtained by concatenations of orbits of $X$ and $Y$ passing through $p$ is considered as local orbit of $Z$ through $p$. In this setting, a local trajectory of $Z$ through $p\in\s$ is unique when $p\in\s^c$ and it can be multivalued when $p\in S_Z$.

\subsection{$\s$-Singularities}

Among all the $\s$-singularities that $Z\in\mathcal{S}^{\infty}$ can display, we devote special attention to the locally refractive ones.

\begin{definition}
	A piecewise smooth vector field $Z=(X,Y)$ is said to be \textbf{locally refractive} at $p\in\s$ if there exists a neighborhood $U$ of $p$ in $M$ such that $Xf(q)=Yf(q)$  for every $q\in\s\cap U$.
\end{definition}

Another kind of $\s$-singularity which shall be of our interest  are the locally reversible ones.

\begin{figure}[h!]
	\centering
	\includegraphics[width=0.55\linewidth]{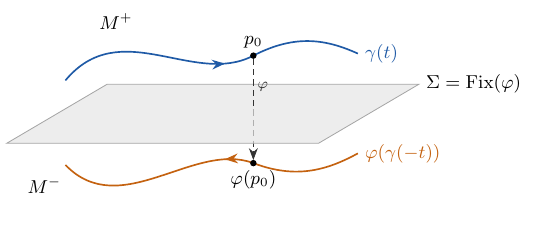}
	\caption{Trajectories $\gamma$ and $\varphi\circ\gamma$ of a locally $\varphi$-weakly reversible piecewise smooth vector field with $\varphi(x,y,z)=(x,y,-z)$.}
	\label{figrev}
\end{figure}

\begin{definition}
	A piecewise smooth vector field $Z=(X,Y)$ is \textbf{locally $\varphi$-weakly reversible} at $p\in\s$ if there exists a neighborhood $U$ of $p$ and a diffeomorphism $\varphi:U\rightarrow U$ such that $Y(\varphi(q))=-D\varphi(q)X(q)$ for every $q\in U$, $\varphi\circ\varphi=\textrm{Id}$, $\textrm{Fix}(\varphi)\subset \s$ and $\varphi(U\cap M^+)=U\cap M^{-}$.
\end{definition}
In this case, we notice that, if $\gamma(t)$ is a trajectory of $X$ passing through $p_0\in M^+$, then $\varphi(\gamma(-t))$ is a trajectory of $Y$ passing through $\varphi(p_0)\in M^-$ (see Figure \ref{figrev}).
\bigskip

In these classes of piecewise smooth vector fields $Z=(X,Y)$, we analyze those for which both vector fields $X$ and $Y$ have a quadratic contact with $\s$ at $p$, known as the so-called \textbf{two-fold singularities}, which are $\s$-singularities rigorously defined below.

\begin{figure}[h!]

		\centering
		\bigskip
		\includegraphics[width=\linewidth]{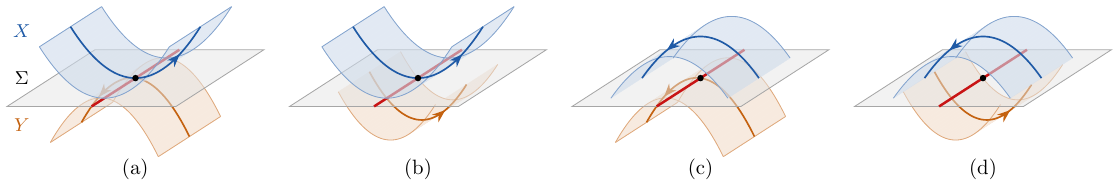}
			\bigskip
			\caption{Two-Fold Singularity: (a) Hyperbolic, (b,c) Parabolic and (d) Elliptic.}			\label{tftypes}
		\end{figure}

\begin{definition}
	A $\s$-singularity $p$ of $Z$ is said to be a \textbf{two-fold singularity} provided that $Xf(p)=Yf(p)= 0$, $X^{2}f(p)\neq0$ and $Y^{2}f(p)\neq 0$. It is said to be (see Figure \ref{tftypes}):
		\begin{itemize}
			\item  \textbf{hyperbolic,} if $X^{2}f(p)>0$ and $Y^{2}f(p)<0$;
			\item \textbf{parabolic,} if either $X^{2}f(p)<0$ and $Y^{2}f(p)<0$ or $X^{2}f(p)>0$ and $Y^{2}f(p)>0$;
			\item \textbf{elliptic,}  if $X^{2}f(p)<0$ and $Y^{2}f(p)>0$.
\end{itemize}
\end{definition}

The next result due to Vishik (see \cite{V}) is a useful tool to locally analyze two-fold singularities. We state below the extended version for $\mathcal{C}^{\infty}$ vector fields obtained in  \cite{matheus} which is mainly based on the classical Malgrange's Preparation Theorem.

\begin{theorem}[Vishik's Normal Form] \label{Vishik}
	Let $X\in\Xr$. If $p\in S_{X}$ satisfies that $X^2f(p)\neq0$,  then there exist a neighborhood $V(p)$ of $p$ in $M$ and a system of coordinates $(x_{1},x_{2},x_{3})$ at $p$ defined in $V(p)$ ($x_{i}(p)=0$, $i=1,2,3$) such that $X|_{V(p)}$ is a germ at $V(p)\cap \s$ of the vector field given by:
			\begin{equation}\label{foldV}
		\left\{ \begin{array}{l}
			\dot{x_{1}}=x_{2},\\
			\dot{x_{2}}=1,\\
			\dot{x_{3}}=0,\\
		\end{array}\right.
	\end{equation}
	and $\s$ is given by the equation $x_{1}=0$ in $V(p)$.
\end{theorem}

\subsection{Closed orbits}

Finally, we introduce in this subsection some terminology to refer to the closed orbits of a piecewise smooth vector field.

We say that $\gamma$ is a \textbf{regular orbit} of $Z=(X,Y)$ if it is a piecewise smooth curve such that $\gamma\cap M^{+}$ and $\gamma\cap M^{-}$ are unions of regular orbits of $X$ and $Y$, respectively, and  $\gamma\cap\s\subset\s^{c}$.

We refer a \textbf{cycle} as a closed regular orbit $\Gamma$ of $Z$. Moreover, if $\Gamma\cap \s\neq \emptyset$, then $\Gamma$ is called a \textbf{crossing cycle} of $Z$.

Following the concept of polycycle for planar piecewise smooth vector fields introduced in \cite{AGN19} we have that a closed curve $\Gamma$ is said to be a \textbf{polycycle} of $Z=(X,Y)\in\Or$ if it is composed by a finite number of points, $p_1,p_2,\ldots,p_n$ and a finite number of regular oriented orbits  of $Z$, $\gamma_1,\gamma_2,\ldots,\gamma_n$, such that for each $1\leq i\leq n$, $\gamma_{i}$ starts at $p_i$ and ends at $p_{i+1}$, where $p_{n+1}=p_1$. Moreover:
	\begin{enumerate}[i)]
		\item $\Gamma$ is a $S^{1}$-immersion and it is oriented by increasing time along the regular orbits;
		\item if $p_{i}\in\s$ then it is a $\s$-singularity;
		\item if $p_{i}\in M^{\pm}$ then it is an equilibrium of either $X\big|_{M^+}$ or $Y\big |_{M^{-}}$;
		\item there exists a first return map induced by the flow of $Z$ defined in a $2$-dimensional surface $\sigma$ (called section) where $\Gamma\cap\sigma=\{q\}$;
		\item  Either $q\in\textrm{int}(\sigma)$ or $q\in\partial\sigma$.
	\end{enumerate}
	In particular, if $p_{i}\in\s$, for all $1\leq i\leq n$, then $\Gamma$ is said to be a \textbf{$\s$-polycycle}. Moreover, a closed orbit of $Z$ contained in a small neighborhood of a $\s$-polycycle $\Gamma$ is said to be \textbf{one-loop} if it intersects the section $\sigma$ given in item iv) at a single point.

\section{Main Results}\label{mainresults}

In the following subsections we describe the main results concerning the structure of a homoclinic-like polycycle $\Gamma_0$ through a hyperbolic two-fold singularity $p$ of $Z_0$ as well as their bifurcations in one-parameter families when $Z_0$ is locally refractive or locally $\varphi$-weakly reversible at $p$.

In Subsection \ref{toymodelsec}, we present two families of piecewise smooth vector fields that illustrate the results described in Subsections \ref{refsec} and \ref{revsec} below.

\subsection{Homoclinic-like polycycles through a locally refractive hyperbolic two-fold singularity}\label{refsec}

Let $\mathcal{R}_p^{\infty}$ be the set of all $Z_0=(X_0,Y_0)\in\mathcal{S}^{\infty}$ satisfying the following conditions:

\begin{enumerate}[i)]
	\item $Z_0$ has a locally refractive hyperbolic two-fold singularity at $p$;
	\item There exist $T_0^-<0, T_0^+>0$ such that $q_-=\varphi_{Y_0}(p,T_0^-)\in\s$ and $q_+=\varphi_{X_0}(p,T_0^+)\in\s$;
	\item $f(\varphi_{Y_0}(p,t))<0$ for each $T_0^-<t<0$;
	\item $f(\varphi_{X_0}(p,t))>0$ for each $0<t<T_0^+$;
	\item $X_0$ is transverse to $\s$ at $q_+$  and $Y_0$ is transverse to $\s$ at $q_-$;
	\item $q_-=q_+:=q$.
\end{enumerate}

\begin{figure}[h!]
	\centering
	\bigskip
	\includegraphics[width=0.8\linewidth]{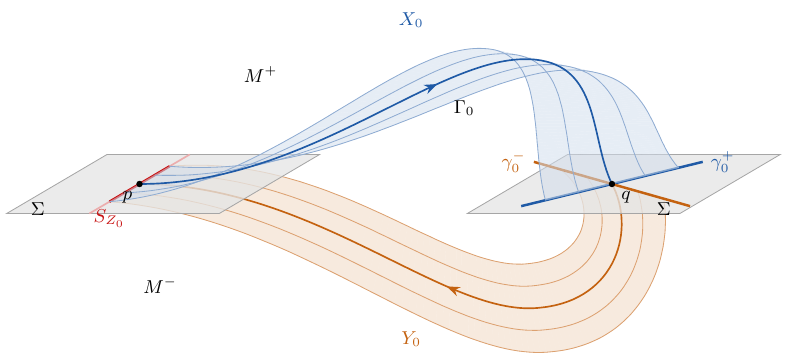}
		\bigskip
		\caption{A $\s$-polycycle $\Gamma_0$ passing through a locally refractive hyperbolic two-fold singularity at $p$. The curves $\gamma_0^+$ and $\gamma_0^-$ are the images of a segment of $S_{Z_0}$ through the flows of $X_0$ and $Y_0$, respectively.}	\label{gamma0_fig}
	\end{figure}

Every $Z_0\in\mathcal{R}_p^{\infty}$ presents a homoclinic-like $\s$-polycycle $\Gamma_0$ through $p$ (see Figure \ref{gamma0_fig}).

We notice that the tangency sets $S_{X_0}$ and $S_{Y_0}$ coincide in a neighborhood of $p$, which means that there exists a local curve $\gamma_0\subset S_{Z_0}\subset \s$ passing through $p$ which is composed by (locally refractive) hyperbolic two-fold singularities. Let $\gamma_{0}^+\subset\s$ and $\gamma_{0}^-\subset\s$ be the image of $\gamma_0$ through the flow of $X_0$ and $Y_0$, respectively. Therefore, from hypothesis $(vi)$, it follows that $q$ belongs to the intersection between $\gamma_{0}^+$ and $\gamma_{0}^-$.

Now, we consider the set $\mathcal{R}_p^{\infty}(0)\subset\mathcal{R}_p^{\infty}$ of all $Z_0=(X_0,Y_0)\in \mathcal{R}_p^{\infty}$ satisfying the following conditions:

\begin{enumerate}
	\item [\textbf{(T)}] $\gamma_{0}^+$ and $\gamma_{0}^-$ are transverse at $q$;
	\item [\textbf{(AC)}] $X_0(p)$ and $Y_0(p)$ are not anti-collinear.
\end{enumerate}

\begin{theorem}\label{refractivess_thm}
The following statements hold:
\begin{enumerate}
	\item $\mathcal{R}_p^{\infty}(0)$ is an open and dense subset of $\mathcal{R}_p^{\infty}$;
	\item If $Z_0\in \mathcal{R}_p^{\infty}(0)$ and $\Gamma_0$ denotes its $\s$-polycycle at $p$, then there exists a (cylindrical) neighborhood $\mathcal{V}_0$ of $\Gamma_0$ such that $\Gamma_0$ is the unique closed one-loop trajectory of $Z_0$ in $\mathcal{V}_0$.
\end{enumerate}

\end{theorem}

Let $Z_0\in\mathcal{R}_p^{\infty}(0)$, let $\Gamma_0$ be its homoclinic-like $\s$-polycycle through $p_0=p$, let $K\subset M$ be a compact neighborhood of $\Gamma_0$ and let $U\subset\s$ be a small neighborhood of $p_0$ contained in the interior of $K$. Given an integer $r\geq 2$, we denote by $\mathfrak{X}^r_{\mathcal{R}}(K)$ the set of pairs $Z=(X,Y)$ of vector fields of class $\mathcal{C}^r$ defined on $K$ such that $Xf=Yf$ on $U$, where $X$ acts on $K\cap M^+$ and $Y$ acts on $K\cap M^-$. We endow $\mathfrak{X}^r_{\mathcal{R}}(K)$ with the norm $\|Z\|=\|X\|_{\mathcal{C}^r(K)}+\|Y\|_{\mathcal{C}^r(K)}$.
	Since the condition $Xf=Yf$ on $U$ is linear and closed, it follows that $\left(\mathfrak{X}^r_{\mathcal{R}}(K),\|\cdot\|\right)$ is a Banach space. We notice that the restriction of $Z_0$ to $K$ belongs to $\mathfrak{X}^r_{\mathcal{R}}(K)$.

\begin{mainthm}\label{refractivebif_thm}
	Let $Z_0\in\mathcal{R}_p^{\infty}(0)$ and let $\Gamma_0$ be its homoclinic-like $\s$-polycycle through $p_0$. There exist a neighborhood $\mathcal{U}$ of $Z_0$ in $\mathfrak{X}^r_{\mathcal{R}}(K)$, a neighborhood $\mathcal{V}_0\subset K$ of $\Gamma_0$ and a $\mathcal{C}^1$ function $F_{\mathcal{R}}:(\mathcal{U},Z_0)\rightarrow(\mathbb{R},0)$ such that the following statements hold.
	\begin{enumerate}
		\item $DF_{\mathcal{R}}(Z_0)\neq 0$. In particular, $\Xi^1_{\mathcal{R}}=F_{\mathcal{R}}^{-1}(0)$ is a codimension one submanifold of $\mathcal{U}$.
		\item For every $Z\in\mathcal{U}$:
		\begin{enumerate}
			\item $F_{\mathcal{R}}(Z)=0$ if, and only if, $Z$ has a homoclinic-like $\s$-polycycle $\Gamma\subset\mathcal{V}_0$ through a hyperbolic two-fold singularity of $Z$ near $p_0$. In this case, $\Gamma$ is the unique one-loop closed trajectory of $Z$ in $\mathcal{V}_0$;
			\item if $F_{\mathcal{R}}(Z)>0$, then $Z$ has a unique one-loop closed orbit in $\mathcal{V}_0$, which is a crossing limit cycle;
			\item if $F_{\mathcal{R}}(Z)<0$, then $Z$ has no one-loop closed orbits in $\mathcal{V}_0$.
		\end{enumerate}
	\end{enumerate}
\end{mainthm}

Since $Z_0$ is of class $\Cr$ and the inclusion of the space of $\Cr$ pairs into $\mathfrak{X}^r_{\mathcal{R}}(K)$ is continuous, Theorem \ref{refractivebif_thm} holds, in particular, for $\Cr$ perturbations of $Z_0$, and the intersection of $\Xi^1_{\mathcal{R}}$ with the space of $\Cr$ pairs is also a codimension one submanifold of such space (see Subsection \ref{proof_refgerm}). Moreover, Theorem \ref{refractivebif_thm} does not depend on the choice of $K$.

Let $\mathcal{R}_p^{\infty}(1)$ be the set of all $\Cr$ one-parameter families $Z_\alpha=(X_\ag,Y_\ag)\in\mathcal{S}^{\infty}$ defined for $\ag\in I$, where $I=(-\ag_0,\ag_0)$, for some $\ag_0>0$, which satisfy the following conditions:

\begin{enumerate}
	\item $Z_{\alpha}$ is locally refractive at $p$ in a neighborhood $U$ of $p$ which does not depend on $\ag$, that is, $X_{\ag}f=Y_{\ag}f$ on $\s\cap U$ for every $\ag\in I$;
	\item $Z_0\in \mathcal{R}_p^{\infty}(0)$.
\end{enumerate}

\begin{prop}\label{refractivebif_prop}

	There exists an open and dense set $\Xi^1_p$ in $\mathcal{R}_p^{\infty}(1)$ such that, for every $Z_{\ag}\in \Xi^1_p$, there exists a neighborhood $\mathcal{V}_0$ of the homoclinic-like polycycle $\Gamma_0$ of $Z_0$ through $p$ such that, for $\ag$ sufficiently small, $Z_{\ag}$ has a unique (one-loop) crossing limit cycle inside $\mathcal{V}_0$ for $\ag>0$ and it has no one-loop closed orbits in $\mathcal{V}_0$ for $\ag<0$ (or vice-versa).

\end{prop}

Proposition \ref{refractivebif_prop} means that, in generic one-parameter families, a crossing limit cycle collides with the curve of two-fold singularities at $\ag=0$, giving rise to $\Gamma_0$, and the one-loop closed orbits disappear after the collision. Moreover, $\Xi^1_p$ is composed by the families which are transverse to $\Xi^1_{\mathcal{R}}$ at $Z_0$, that is, such that $\frac{d}{d\ag}F_{\mathcal{R}}(Z_{\ag})\big|_{\ag=0}\neq0$ (see Subsection \ref{proof_refgerm}).

We notice that in Theorems \ref{refractivess_thm} and \ref{refractivebif_thm}, the analysis of the presence of the closed orbits is done via displacement map. More specifically, we construct a map $\Delta:\s\rightarrow\rn{2}$ such that the orbit through a point $w\in\overline{\s^c}$ near $p$ is closed if and only if $\Delta(w)=(0,0)$, and we obtain a first order for this map in both unperturbed and perturbed case considered in Theorems \ref{refractivess_thm} and \ref{refractivebif_thm}, respectively. It is worth mentioning that Theorem \ref{refractivebif_thm} can be obtained due to the genericity of $\mathcal{R}_p^{\infty}(0)$ in $\mathcal{R}_p^{\infty}$, since the structure of the displacement map does not significantly change under small perturbations.

The detection of zeroes of the displacement map is done exclusively under the set of hypotheses $(T)$ and $(AC)$ that must be satisfied for vector fields in $\mathcal{R}_p^{\infty}$(0). In the lack of such hypotheses, the first order of $\Delta$ could not ensure the result.

More specifically, if $Z_0\in\mathcal{R}_p^{\infty}$, one can construct a transversal section $\s_{\e}$ to $\Gamma_0$ sufficiently near from $p$ (which in the coordinate system given by Proposition \ref{trans_lemma} below is the plane $x=\e$) which intersects both $M^+$ and $M^-$, and then construct a (local) map from a subset of $\s_{\e}\cap M^-$ to $\s_{\e}\cap M^+$ induced by crossing orbits of $Z_0$, which will be referred by transition map of $Z_0$ at $p$. Such map has an interesting property:

\begin{enumerate}
	\item If $Z_0$ satisfies $(AC)$, then the transition map of $Z_0$ at $p$ is a homeomorphism onto its image which is not differentiable at $p_0$, where $p_0$ is the point of $\s_\e\cap M^-$ which is in the orbit of $Y_0$ through $p$.
	\item If $Z_0$ does not satisfy $(AC)$, then the transition map of $Z_0$ at $p$ is differentiable at $p_0$ with invertible derivative. If, in addition, the involutions of $\s$ induced by the folds of $X_0$ and $Y_0$ at the curve of two-fold singularities coincide, then it is the restriction of a diffeomorphism.
\end{enumerate}

Such achievement prevents us to do a first order analysis of a first return map of $Z_0$ at $p$ to study the closed orbits of $Z_0$ when hypothesis $(AC)$ is satisfied. Nevertheless, considering partial maps induced by the flow of $X_0$ and $Y_0$ from $\s$ to $\s_{\e}$, one can see that such maps are differentiable homeomorphisms, which allow us to construct the referred displacement map $\Delta$ which is differentiable.

On the other hand, when $Z_0$ does not satisfy $(AC)$, which means that $X_0$ and $Y_0$ are anti-collinear at $p$, we obtain the following result:

\begin{mainthm}\label{notAC_thm}
		Let $Z_0=(X_0,Y_0)\in\mathcal{R}_p^{\infty}$ and assume that $Z_0$ does not satisfy $(AC)$, then there exist a local transverse section $\widetilde{\s}$ of $Y_0$ at some point $p_0\in\Gamma_0\setminus \s$, a subset $W$ of $\widetilde{\s}$ such that $p_0\in\partial W$ and a first return map $P:W\rightarrow \widetilde{\s}$ induced by crossing orbits of $Z_0$. The following properties hold:
\begin{enumerate}
	\item  $P$ is a homeomorphism onto its image which is differentiable at $p_0$ with $DP(p_0)$ invertible.
	\item If the involutions of $\s$ induced by the folds of $X_0$ and $Y_0$ at the curve of two-fold singularities coincide, then $P$ is the restriction of a diffeomorphism.
\end{enumerate}

\end{mainthm}

		\begin{remark}
			In the conditions of Theorem \ref{notAC_thm}, the $\s$-polycycle $\Gamma_0$ does not have to be isolated. In fact, $\Gamma_0$ may be contained in a cylinder-like surface of $\s$-polycycles (when $P$ has a curve of fixed points passing through $p_0$ contained in the image $\widetilde{S_{Z_0}}\subset \widetilde{\s}$ of $S_{Z_0}$ through the flow of $Z_0$) or it can also be contained in a continuum of periodic orbits which degenerate at a $\s$-polycycle cylinder-like surface (when $P$ has a curve of fixed points which intersects $\widetilde{S_{Z_0}}$ transversely at $p_0$).
		\end{remark}

\subsection{Homoclinic-like polycycles through a locally $\varphi$-weakly reversible hyperbolic two-fold singularity}\label{revsec}

When $Z_0=(X_0,Y_0)\in\mathcal{R}_p^{\infty}$ does not satisfy hypothesis $(AC)$, we can construct a first return map which is the restriction of a diffeomorphism provided that the involutions of $\s$ induced by the folds of $X_0$ and $Y_0$ at the curve of two-fold singularities coincide, as we have seen in Theorem \ref{notAC_thm}. Nevertheless, since anti-collinearity property is non-generic, it follows that a one-parameter unfolding $Z_{\alpha}=(X_\ag,Y_{\ag})$ of $Z_0$ generically loses the verification of the anti-collinearity of the vectors $X_{\ag}$ and $Y_{\ag}$ near $p$, which means that we are  not able to construct a first return map  $P_{\ag}$ of $Z_{\ag}$ with the same regularity of smoothness (in general, $P_{\ag}$ is a homeomorphism but it is not differentiable). It increases the complexity of the analysis of perturbations of  such kind of vector field in $\mathcal{R}_p^{\infty}\setminus \mathcal{R}_p^{\infty}(0)$.

In light of this, we analyze the bifurcating phenomena of the anti-collinear case in a specific scenario where the anti-collinearity is generic.

Throughout this subsection, $\varphi:U\rightarrow U$ denotes a fixed involution defined in a neighborhood $U$ of $p$ in $M$, and the local $\varphi$-weak reversibility of every piecewise smooth vector field is considered with respect to this involution.

Let $\mathcal{W}_p^{\infty}$ be the set of all $Z_0=(X_0,Y_0)\in\mathcal{S}^{\infty}$ satisfying conditions $(ii)$--$(vi)$ of the definition of $\mathcal{R}_p^{\infty}$ and the following conditions:

\begin{enumerate}[i)]
\item $Z_0$ is locally $\varphi$-weakly reversible at $p$;
	\item $Z_0$ has a hyperbolic two-fold singularity at $p$;
	\item  $\textrm{Fix}(\varphi)\subset\s$ is a two-dimensional manifold around $p$.
\end{enumerate}

Every $Z_0\in\mathcal{W}_p^{\infty}$ presents a homoclinic-like $\s$-polycycle $\Gamma_0$ through $p$.

Moreover, since $Z_0$ is locally $\varphi$-weakly reversible at $p$, it follows from item $(iii)$ that $X_0$ and $Y_0$ are anti-collinear at $p$. Although $Z_0$ may not be necessarily locally refractive at $p$, a similar construction used in Theorem \ref{notAC_thm} allows us to see that $Z_0$ admits a first return map $P_0: W\rightarrow \widetilde{\s}$, where
$\widetilde{\s}$ is a transverse section of $Y_0$ at a point $p_0$ of $\Gamma_0$ and $W\subset \widetilde{\s}$ has $p_0$ in its boundary. Also, $P_0$ is the restriction of a local diffeomorphism at $p_0$.

Now, let $\mathcal{W}_p^{\infty}(0)$ be the set of $Z_0\in \mathcal{W}_p^{\infty}$ such that $p_0$ is a hyperbolic fixed point of $P_0$.

\begin{theorem} \label{revss_thm}
The following statements hold:
\begin{enumerate}
	\item $\mathcal{W}_p^{\infty}(0)$ is an open and dense subset of $\mathcal{W}_p^{\infty}$;
	\item If $Z_0\in \mathcal{W}_p^{\infty}(0)$, then there exists a (cylindrical) neighborhood $\mathcal{V}_0$ of $\Gamma_0$ such that $\Gamma_0$ is the unique closed one-loop trajectory of $Z_0$ in $\mathcal{V}_0$.
	\end{enumerate}
\end{theorem}

Let $Z_0\in\mathcal{W}_p^{\infty}(0)$, let $\Gamma_0$ be its homoclinic-like $\s$-polycycle through $p_0=p$, let $\varphi:U\rightarrow U$ be the fixed involution of this subsection and let $K\subset M$ be a compact neighborhood of $\Gamma_0$ containing $U$ in its interior. Given an integer $r\geq 2$, we denote by $\mathfrak{X}^r_{\varphi}(K)$ the set of pairs $Z=(X,Y)$ of vector fields of class $\mathcal{C}^r$ defined on $K$ such that $Y(\varphi(q))=-D\varphi(q)X(q)$ for every $q\in U$. Endowed with the norm $\|Z\|=\|X\|_{\mathcal{C}^r(K)}+\|Y\|_{\mathcal{C}^r(K)}$, it is a Banach space, since this condition is linear and closed.

\begin{mainthm}\label{revbif_thm}
	Let $Z_0\in\mathcal{W}_p^{\infty}(0)$ and let $\Gamma_0$ be its homoclinic-like $\s$-polycycle through $p_0$. There exist a neighborhood $\mathcal{U}$ of $Z_0$ in $\mathfrak{X}^r_{\varphi}(K)$, a neighborhood $\mathcal{V}_0\subset K$ of $\Gamma_0$ and a $\mathcal{C}^1$ function $F_{\varphi}:(\mathcal{U},Z_0)\rightarrow(\mathbb{R},0)$ such that the following statements hold.
	\begin{enumerate}
		\item $DF_{\varphi}(Z_0)\neq 0$. In particular, $\Xi^1_{\varphi}=F_{\varphi}^{-1}(0)$ is a codimension one submanifold of $\mathcal{U}$.
		\item For every $Z\in\mathcal{U}$:
		\begin{enumerate}
			\item $F_{\varphi}(Z)=0$ if, and only if, $Z$ has a homoclinic-like $\s$-polycycle $\Gamma\subset\mathcal{V}_0$ through a hyperbolic two-fold singularity of $Z$ near $p_0$. In this case, $\Gamma$ is the unique one-loop closed trajectory of $Z$ in $\mathcal{V}_0$;
			\item if $F_{\varphi}(Z)>0$, then $Z$ has a unique one-loop closed orbit in $\mathcal{V}_0$, which is a hyperbolic crossing limit cycle;
			\item if $F_{\varphi}(Z)<0$, then $Z$ has no one-loop closed orbits in $\mathcal{V}_0$.
		\end{enumerate}
	\end{enumerate}
\end{mainthm}

As in the refractive case, Theorem \ref{revbif_thm} holds, in particular, for $\Cr$ perturbations of $Z_0$, and it does not depend on the choice of $K$.

Let $\mathcal{W}_p^{\infty}(1)$ be the set of all $\Cr$ one-parameter families $Z_\alpha=(X_\ag,Y_\ag)\in\mathcal{S}^{\infty}$ defined for $\ag\in I$, where $I=(-\ag_0,\ag_0)$, for some $\ag_0>0$, which satisfy the following conditions:

\begin{enumerate}
	\item $Z_{\alpha}$ is locally $\varphi$-weakly reversible at $p$, that is, $Y_{\ag}(\varphi(q))=-D\varphi(q)X_{\ag}(q)$ for every $q\in U$, for every $\ag\in I$;
	\item $Z_0\in \mathcal{W}_p^{\infty}(0)$.
\end{enumerate}

Inside $\mathcal{W}_p^{\infty}(1)$, one can construct first return maps $P_\ag$ of perturbations $Z_\ag$ of $Z_0$ which are restriction of diffeomorphisms, avoiding the previously mentioned complications. In this setting, we obtain the following characterization of the generic one-parameter families.

\begin{prop}\label{revbif_prop}

	There exists an open and dense set $\Lambda^1_p$ in $\mathcal{W}_p^{\infty}(1)$ such that, for every $Z_{\ag}\in \Lambda^1_p$, there exists a neighborhood $\mathcal{V}_0$ of the homoclinic-like polycycle $\Gamma_0$ of $Z_0$ through $p$ such that, for $\ag$ sufficiently small, $Z_{\ag}$ has a unique (one-loop) crossing limit cycle inside $\mathcal{V}_0$ for $\ag>0$ and it has no one-loop closed orbits in $\mathcal{V}_0$ for $\ag<0$ (or vice-versa).

\end{prop}

Moreover, $\Lambda^1_p$ is composed by the families which are transverse to $\Xi^1_{\varphi}$ at $Z_0$, that is, such that $\frac{d}{d\ag}F_{\varphi}(Z_{\ag})\big|_{\ag=0}\neq0$ (see Subsection \ref{proof_revgerm}).

	Theorem \ref{revbif_thm} above allows us to see that, in generic one-parameter families of locally $\varphi$-weakly reversible systems, a polycycle through a hyperbolic two-fold singularity unfolds into a unique crossing limit cycle. This result is analogous to Theorem \ref{refractivebif_thm} for a different class of systems where the hypothesis $(AC)$ is violated.

	It is worth mentioning that, even though the results are essentially the same, their proofs rely on completely different arguments that can not be unified. We conclude that polycycles through points where both vector fields are tangent may display a very complex analysis and require a meticulous approach.

\subsection{Illustrative examples}
\label{toymodelsec}

The purpose of this subsection is to illustrate the main results through two explicit examples, in which the reader can directly verify the conclusions predicted by Theorems \ref{refractivess_thm} and \ref{revss_thm} and by Theorems \ref{refractivebif_thm}, \ref{notAC_thm} and \ref{revbif_thm} in the generic setting. Moreover, in these examples, the transition maps, the half return maps, the displacement maps and the first return maps can be explicitly computed. In this way, they reveal, in a simple setting, the constructions which are performed in Section \ref{proof_Sec} for the general case, and they provide an intuitive proof of the main results for these particular cases, which may help the reader to follow the general arguments.

This subsection is organized as follows. In Subsection \ref{example1_sec}, we consider a two-parameter family $Z_{\ag,\bg}$ of locally refractive PSVFs, where the parameter $\ag$ controls hypothesis $(AC)$ and $\bg$ breaks the $\s$-polycycle. For $\ag\neq0$, this family illustrates Theorems \ref{refractivess_thm} and \ref{refractivebif_thm}, while for $\ag=0$ it illustrates Theorem \ref{notAC_thm} and shows that the conclusions of Theorems \ref{refractivess_thm} and \ref{refractivebif_thm} do not hold without $(AC)$. In Subsection \ref{example2_sec}, we modify the global part of $Z_{0,\bg}$ to obtain a family $\widetilde{Z}_{\bg}$ of locally $\varphi$-weakly reversible PSVFs, which illustrates Theorems \ref{revss_thm} and \ref{revbif_thm}.

\subsubsection{A locally refractive example}\label{example1_sec}

In order to illustrate the Theorems in Subsections \ref{refsec} and \ref{revsec}, we consider the following two-parameter family $Z_{\ag,\bg}$ given by

$$Z_{\ag,\bg}(x,y,z)=\left\{\begin{array}{lcl}
R_{\ag,\bg}(x,y,z) &\textrm{if} &x>1,\\
X_0(x,y,z)=(1,0,x) &\textrm{if} &z>0 \textrm{ and }x<1,\\
Y_\ag(x,y,z)=(-1,\ag,x) &\textrm{if} &z<0 \textrm{ and }x<1,\\
\end{array}\right.$$
which has a singular switching manifold $\s=\{(x,y,z);z=0\ \textrm{ and } x<1 \textrm{ or } x=1\}$ and $R_{\ag,\bg}(x,y,z)$ is given by
\begin{equation}
R_{\alpha,\beta}(x,y,z) = \begin{pmatrix} y + 4z + \frac{1}{2}\alpha + 2\beta \\ -\frac{1}{2}\alpha + \beta + \alpha \beta \\ -\frac{1}{2} + \beta \end{pmatrix}.
\label{eq:vf_example}
\end{equation}

\begin{remark}
	We notice that the switching manifold of $Z_{\ag,\bg}$ is given by $\{(x,y,z);\ z=0,\ x<1\}\cup\{(x,y,z);\ x=1\}$ which is not a smooth surface along the line $\{(x,y,z); x=1,\ z=0\}$. Nevertheless, we shall prove below that  there are three arcs of the vector fields $X_0$, $R_{\ag,0}$ and $Y_{\ag}$, respectively, which gives rise to a $\s$-polycycle $\Gamma_0$ (for $\bg=0$). Since $\Gamma_0$ does not meet  the line $\{(x,y,z); x=1,\ z=0\}$, we can restrict $Z_{\ag,\bg}$ in  the set $\mathcal{C}=\rn{3}\setminus \{(x,y,z);\ 1-\dg<x<1+\dg,-\dg<z<\dg\}$. Therefore $Z_{\ag,\bg}|_{\mathcal{C}}$ is a Filippov system with smooth switching manifold as usual and choosing $\dg>0$ sufficiently small, its analysis around $\Gamma_0$ remains valid.

\end{remark}

In what follows, we are going to compute the maps induced by the flows of $X_0$, $Y_{\ag}$ and $R_{\ag,\bg}$ between the plane $\s_0=\{z=0\}$ and the plane $x=1$, verify that $Z_{\ag,0}$ has a $\s$-polycycle through the origin satisfying the hypotheses of the main results, and construct the displacement map of $Z_{\ag,\bg}$, whose zeros correspond to the closed orbits near such $\s$-polycycle. These computations are divided into four steps.

\textbf{Step 1:} Notice that the flow of $X_0$ through a point $(x,y,0)$ of $\s$, with $x<1$, is given by

$$\varphi_{X_0}((x,y,0),t)=\left(t+x,y, tx+\dfrac{t^2}{2}\right).$$

Such trajectory reaches the plane $x=1$ for the flying time $t=1-x$, which means that the flow of $X_0$ induces a map $\Pi_0^+$ defined for $D_0=\{(x,y,z);\ 0\leq x<1, z=0\}$ into the plane $x=1$, which will be denoted by $\s_{1}$. Moreover $\Pi_0^+:D_0\rightarrow \s_{1}$ is given by
$$\Pi_0^+(x,y,0)=\left(1,y,\dfrac{1-x^2}{2}\right).$$

Similarly, the flow of $Y_{\ag}$ through a point $(x,y,0)$ of $\s$, with $x<1$, is given by

	$$\varphi_{Y_{\ag}}((x,y,0),t)=\left(-t+x,\ag t+y, \dfrac{-(-t+x)^2}{2}+\dfrac{x^2}{2}\right).$$

	In this case, such trajectory reaches the plane $x=1$ for the flying time $t=x-1$, which means that the flow of $Y_{\ag}$ induces a map $\Pi_\ag^-$ defined for $D_0$ into  $\s_{1}$. Moreover $\Pi_{\ag}^-:D_0\rightarrow \s_{1}$ is given by
$$\Pi_\ag^-(x,y,0)=\left(1,y+\ag(x-1),\dfrac{x^2-1}{2}\right).$$

We notice that the orbits of $X_0$ through points of $D_0$ reach $\s_1$ in positive time, but the orbits of $Y_{\ag}$ through points of $D_0$ reach $\s_1$ in negative time.

\textbf{Step 2:} Now, integrating $R_{\ag,\bg}$ we obtain that its flow through a point $(1,y,z)$ of $\s_1$, with $x>1$, is given by:

$$\varphi_{R_{\ag,\bg}}((1,y,z),t)=\begin{pmatrix} 1+\left(y+4z+\frac{1}{2}\ag +2\bg\right)t+\frac{1}{2}\left(5\bg-\frac{1}{2}\ag+\ag\bg-2\right)t^2 \\y+\left( \beta -\frac{1}{2}\alpha + \alpha \beta\right)t \\ z+ \left(\beta-\frac{1}{2}\right)t \end{pmatrix}.$$

Therefore, a trajectory of $R_{\ag,\bg}$ through a point $(1,y,z)\in\s_1$ reaches $\s_1$ if and only if

$$1+\left(y+4z+\frac{1}{2}\ag +2\bg\right)t+\frac{1}{2}\left(5\bg-\frac{1}{2}\ag+\ag\bg-2\right)t^2=1,$$
which has solutions $t=0$ and
$$T(y,z;\ag,\bg)=-\dfrac{4y+16z+2\ag +8\bg}{10\bg-\ag+2\ag\bg-4}.$$

We notice that the two-fold point $p=(0,0,0)$ of $Z_{\ag,\bg}$ reaches $\s_1$ at $q^+=(1,0,\frac{1}{2})$ in positive time through the flow of $X_0$ and it reaches $\s_1$ at $q_{\ag}^-=(1, -\ag, -\frac{1}{2})$ through the flow of $Y_{\ag}$ in negative time. Moreover, for $\ag=\bg=0$,
$$T_0=T\left(0,\frac{1}{2};0,0\right)=2,$$
and $\pi_1(\varphi_{R_{0,0}}(q^+,t))=1+2t-t^2>1$ for $0<t<2$. It means that, from the continuous dependence on parameters and initial conditions, for $(\ag,\bg)$ sufficiently small, the orbit of $R_{\ag,\bg}$ though a point $q\in\s_1$ near $q^+$ reaches $\s_1$ again in positive time, and the trajectory though $q$ for $0<t<T$ is contained in $x>1$.

Therefore, the flow of $R_{\ag,\bg}$ induces a map $D: \s_1\rightarrow \s_1$ given by

$$D(1,y,z)=\varphi_{R_{\ag,\bg}}((1,y,z), T(y,z;\ag,\bg)),$$
in such a way that the trajectory of $R_{\ag,\bg}$ from $(1,y,z)$ to $D(1,y,z)$ (in positive time) is contained in the region $x>1$.

Using the expressions previously obtained and rearranging the terms, we have that
$$D(1,y,z)=\begin{pmatrix} 1 \\y^*(\ag,\bg) + a_{11} (\ag,\bg)y+ a_{12} (\ag,\bg)\left(z-\frac{1}{2}\right)\\ z^*(\ag,\bg) + a_{21} (\ag,\bg)y+ a_{22} (\ag,\bg)\left(z-\frac{1}{2}\right)\end{pmatrix},$$
where

$$y^*(\alpha,\beta) = -\frac{(\alpha + 4\beta + 4)(2\alpha\beta - \alpha + 2\beta)}{2\alpha\beta - \alpha + 10\beta - 4}$$

$$z^*(\alpha,\beta) = \frac{1}{2} - \frac{(2\beta - 1)(\alpha + 4\beta + 4)}{2\alpha\beta - \alpha + 10\beta - 4}$$

$$a_{11}(\alpha,\beta) = \frac{-2\alpha\beta + \alpha + 6\beta - 4}{2\alpha\beta - \alpha + 10\beta - 4}$$

$$a_{12}(\alpha,\beta) = -\frac{8(2\alpha\beta - \alpha + 2\beta)}{2\alpha\beta - \alpha + 10\beta - 4}$$

$$a_{21}(\alpha,\beta) = \frac{2(1 - 2\beta)}{2\alpha\beta - \alpha + 10\beta - 4}$$

$$a_{22}(\alpha,\beta) = \frac{2\alpha\beta - \alpha - 6\beta + 4}{2\alpha\beta - \alpha + 10\beta - 4}$$

\textbf{Step 3:} Now, notice that the two-fold line $L_0=\{(0,y,0),y\in\mathbb{R}\}$ of $Z_{\ag,\bg}$ is mapped to $L^+(\ag,\bg)\subset \s_1$ through $D\circ\Pi_0^+$ and to $L^-(\ag,\bg)\subset\s_1$ through $\Pi_\ag^-$. In this case
$$L^+(\ag,\bg)= \{(1, y^*(\ag,\bg)+a_{11}(\ag,\bg)y, z^*(\ag,\bg)+a_{21}(\ag,\bg)y);\ y\in\mathbb{R}\} $$
and
$$L^-(\ag,\bg)=\left\{\left(1,y-\ag,-\frac{1}{2}\right);\ y\in\mathbb{R}\right\}.$$

\begin{figure}[h!]
	\centering
	\includegraphics[width=0.6\linewidth]{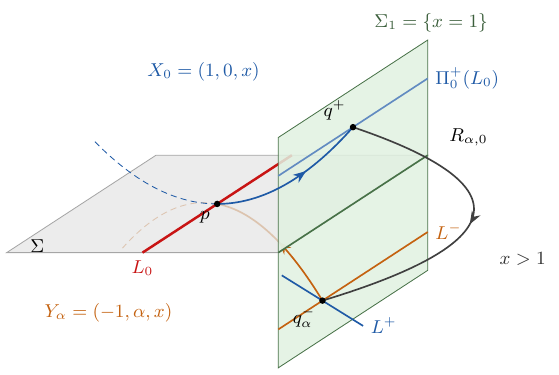}
	\caption{The family $Z_{\ag,0}$ presents a $\s$-polycycle $\Gamma_0$ which is composed by the orbit of $X_0$ from $p$ to $q^+$, the orbit of $R_{\ag,0}$ from $q^+$ to $q_\ag^-$ and the orbit of $Y_\ag$ from $q_\ag^-$ to $p$. The lines $L^+$ and $L^-$ are transverse at $q_\ag^-$.}
	\label{toymodel_fig}
\end{figure}

For $\bg=0$, we have that $y^*(\ag,0)=-\ag$ and $z^*(\ag,0)=-\frac{1}{2}$, which means that $$L^+(\ag,0)\cap L^-(\ag,0)= \left\{q_{\ag}^-\right\},$$
corresponding to a $\s$-polycycle passing through the origin, which is a locally refractive two-fold singularity of $Z_{\ag,0}$ (see Figure \ref{toymodel_fig}).

Moreover, we notice that $T_{q_{\ag}^-}L^+(\ag,0)=\left<(0,a_{11}(\ag,0),a_{21}(\ag,0))\right>$ and
$T_{q_{\ag}^-}L^-(\ag,0)=\left<(0,1,0)\right>$. Also, $$a_{21}(\ag,0)=-\frac{2}{4+\ag}$$
is nonzero for $\ag$ sufficiently small, which means that $L^+(\ag,0)$ and $L^-(\ag,0)$ are transverse at $q_{\ag}^-$ for $\ag$ sufficiently small.

Therefore $Z_{\ag,0}\in\mathcal{R}_p^{\infty}$, with $p=(0,0,0)$, and it satisfies hypothesis \textbf{(T)}.

Also $X_0(0,0,0)= (1,0,0)$ and $Y_{\ag}(0,0,0)=(-1,\ag, 0)$, which means that $Z_{\ag,0}$ satisfies hypothesis \textbf{(AC)} if and only if $\ag\neq 0$. Hence:

\begin{itemize}
	\item For $\ag\neq 0$ sufficiently small, $Z_{\ag,0}\in\mathcal{R}_p^{\infty}(0)$. Also, for each $\ag\neq 0$ fixed, the one-parameter family $Z_{\bg}=Z_{\ag,\bg}\in \mathcal{R}_p^{\infty}(1)$
	\item For $\ag=0$, $Z_{0,0}$ does not satisfy hypothesis $\textbf{(AC)}$. In this case $Z_{0,0}\in\mathcal{W}_p^{\infty}\setminus\mathcal{W}_p^{\infty}(0)$, as we shall see below.%
\end{itemize}

So, varying the parameters of this explicit example, we can exemplify all the results in Sections \ref{refsec} and \ref{revsec} and we can observe the obstructions previously raised.

 \textbf{Step 4:} In order to analyze it, we use the half-return maps $D$, $\Pi_0^+$ and $\Pi_{\ag}^-$ to construct the displacement map $\Delta_{\ag,\bg}:\s_0\rightarrow\mathbb{R}^3$, where $\s_0$ denotes the plane $z=0$, which is given by
$$\Delta_{\ag,\bg}(x,y)=D\circ \Pi_0^+(x,y,0)-\Pi_{\ag}^-(x,y,0),$$

Using the expressions of these maps, we have
$$\Delta_{\ag,\bg}(x,y,0)=\left(\begin{array}{c}
	1\\
	y^*(\ag,\bg) + a_{11}(\ag,\bg)y-a_{12}(\ag,\bg)\dfrac{x^2}{2}\\
	z^*(\ag,\bg) + a_{21}(\ag,\bg)y-a_{22}(\ag,\bg)\dfrac{x^2}{2}
\end{array}\right)-\left(\begin{array}{c}
	1\\
	y+\ag(x-1)\\
	\dfrac{x^2-1}{2}
\end{array}\right),$$
or equivalently

$$\Delta_{\ag,\bg}(x,y,0)=\left(\begin{array}{c}
	0\\
	\Delta_1(\ag,\bg)-\ag x + (a_{11}(\ag,\bg)-1)y-a_{12}(\ag,\bg)\dfrac{x^2}{2}\\
	\Delta_2(\ag,\bg) + a_{21}(\ag,\bg)y-(a_{22}+1)\dfrac{x^2}{2}
\end{array}\right),$$
where
$$\Delta_1(\ag,\bg)=y^*(\ag,\bg)+\ag \textrm{ and }\Delta_2(\ag,\bg)=z^*(\ag,\bg)+\frac{1}{2}.$$

Identifying $\s_0$ with the $xy$-plane, we have that
$$\Delta_{\ag,\bg}(x,y)=\left(\begin{array}{c}
	\Delta_1(\ag,\bg)\\
	\Delta_2(\ag,\bg)
\end{array}\right)+A(\ag,\bg)\left(\begin{array}{c}x\\ y
\end{array}\right)-\dfrac{x^2}{2}\left(\begin{array}{c}
	a_{12}(\ag,\bg)\\
	(a_{22}+1)
\end{array}\right),$$
where
$$A(\ag,\bg)=\left(\begin{array}{cc}
	-\ag & a_{11}(\ag,\bg) -1\\
	0 & a_{21}(\ag,\bg)
\end{array}\right).$$

Since $y^*(\ag,0)=-\ag$ and $z^*(\ag,0)=-\frac{1}{2}$, we have that

$$\Delta_1(\ag,\bg)=y^*(\ag,\bg)+\ag =-\frac{4(\alpha - 2)}{\alpha + 4}\bg +\er(\bg^2)$$
and
$$\Delta_2(\ag,\bg)=z^*(\ag,\bg)+\frac{1}{2} =-\frac{6}{\alpha + 4}\bg +\er(\bg^2).$$

Hence $\Delta_{\ag,0}(0,0)=(0,0)$ as expected, since $Z_{\ag,0}$ has a $\s$-polycycle $\Gamma_0$ passing through the origin.

In what follows, we use the maps obtained above to illustrate each one of the main results.

\textbf{Theorem \ref{refractivess_thm}:} For $\ag\neq 0$, $Z_{\ag,0}\in \mathcal{R}_p^{\infty}(0)$, and it verifies the hypothesis of item $2$ of such theorem. Now, we can see that
$$\Delta_{\ag,0}(0,0)=(0,0) \textrm{ and }\det(D\Delta_{\ag,0}(0,0))=\det(A(\ag,0))=-\ag a_{21}(\ag,0)=\frac{2\ag}{4+\ag}\neq 0,$$
for $\ag$ sufficiently small. Using the Inverse Function Theorem, we can see that the origin is the unique zero of $\Delta_{\ag,0}$ in a neighborhood $U$ of the origin. It is sufficient to take any cylindrical neighborhood $\mathcal{V}_0$ of $\Gamma_0$ such that $\mathcal{V}_0\cap \s_0=U$.

\textbf{Theorem \ref{refractivebif_thm} (Proposition \ref{refractivebif_prop}):} Take $\ag\neq 0$ fixed and sufficiently small. Using the Implicit Function Theorem, one obtain two neighborhoods of the origin $U\subset\mathbb{R}^2$ and $V\subset \mathbb{R}$ and a unique function $p^*_{\ag}:V\rightarrow U$ given by $p^*_{\ag}(\bg)=(x^*_{\ag}(\bg),y^*_{\ag}(\bg))$, in such a way that $\Delta_{\ag,\bg}(x,y)=(0,0)$, for $(x,y)\in U$ and $\bg\in V$ if and only if $x=x_{\ag}^*(\bg)$ and $y=y_{\ag}^*(\bg)$.

It means that the orbit through $(x,y,0)\in\s_0$ of $Z_{\ag,\bg}$ is closed, with $x,y$ near $0$ if and only if $x=x_{\ag}^*(\bg)$ and $y=y_{\ag}^*(\bg)$.

Now, we must investigate whether $p^*_{\ag}(\bg)\in D_0$, or equivalently, whether $x_{\ag}^*(\bg)\geq 0$. From the Implicit Function Theorem, we have that
$$x_{\ag}^*(\bg)=\frac{2}{\ag}\bg +\er(\bg^2).$$

For $\ag>0$ (resp. $\ag<0$):
\begin{itemize}
	\item $p_{\ag}^*(\bg)\in \textrm{int}(D_0)$ for $\bg>0$ (resp. $\bg<0$), corresponding to a unique crossing limit cycle of $Z_{\ag,\bg}$
	\item $p_{\ag}^*(\bg)\in \partial(D_0)$ for $\bg=0$ corresponding to a $\s$-polycycle $\Gamma_0$ of $Z_{\ag,0}$.
	\item $p_{\ag}^*(\bg)\notin D_0$ for $\bg<0$ (resp. $\bg>0$) and $Z_{\ag,\bg}$ has no closed orbits near the origin.
\end{itemize}

\begin{figure}[h!]
	\centering
	\includegraphics[width=0.85\linewidth]{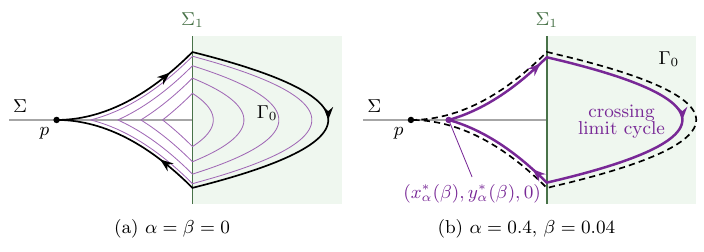}
	\caption{(a) For $\ag=\bg=0$, the orbit through $(x,0,0)$ is a crossing closed orbit for every $0<x<1$, and these orbits accumulate on $\Gamma_0$. (b) For $\ag=0.4$ and $\bg=0.04$, the figure illustrates the projection onto the $xz$-plane of the unique crossing limit cycle, which crosses $\s$ at $(x^*_\ag(\bg),y^*_\ag(\bg),0)$, with $x^*_\ag(\bg)=\frac{5}{18}$. The dashed curve is $\Gamma_0$ of $Z_{\ag,0}$.}
	\label{ciclos_fig}
\end{figure}

In this model, zeroes of the displacement map can be explicitly computed. In fact, solving $\Delta_{\ag,\bg}(x,y)=(0,0)$ we obtain that the unique zero of $\Delta_{\ag,\bg}$ near the origin has first coordinate given by
$$x_{\ag}^*(\bg)=\dfrac{2\bg}{\ag-2\bg-2\ag\bg}.$$
Hence, for $\ag>0$ fixed, the crossing limit cycle of $Z_{\ag,\bg}$ (see Figure \ref{ciclos_fig}(b)) exists for $0<\bg<\frac{\ag}{4+2\ag}$, it collapses to the $\s$-polycycle $\Gamma_0$ when $\bg\rightarrow 0^+$ and it reaches the plane $x=1$ when $\bg\rightarrow \frac{\ag}{4+2\ag}$, where the local analysis is no longer valid. For $\ag<0$ the same happens for $\frac{\ag}{4+2\ag}<\bg<0$. We notice that the interval of parameters $\bg$ for which the limit cycle exists shrinks to the empty set when $\ag\rightarrow 0$. It indicates that the bifurcation described in Theorem \ref{refractivebif_thm} is not uniform with respect to hypothesis \textbf{(AC)}, and that the case $\ag=0$ must be treated separately, as we do below.

\textbf{Theorem \ref{notAC_thm}:} In this model, the plane $\s_1$ plays the role of the transversal section near the two-fold singularity. Recall that $\Pi_{\ag}^-$ sends $D_0$ onto the set
$$W=\left\{(1,v,w);\ -\frac{1}{2}\leq w<0\right\}\subset\s_1,$$
and that it is invertible in $D_0$, with inverse given by
$$(\Pi_\ag^-)^{-1}(1,v,w)=\left(\sqrt{1+2w},v-\ag\left(\sqrt{1+2w} -1\right),0\right).$$
Notice that $(\Pi_\ag^-)^{-1}$ is not differentiable at the points of the line $\widetilde{S}=\left\{(1,v,-\frac{1}{2});\ v\in\mathbb{R}\right\}=\partial W$, which is the image of the two-fold line $L_0$ through the flow of $Y_{\ag}$.

\begin{figure}[h!]
	\centering
	\includegraphics[width=0.95\linewidth]{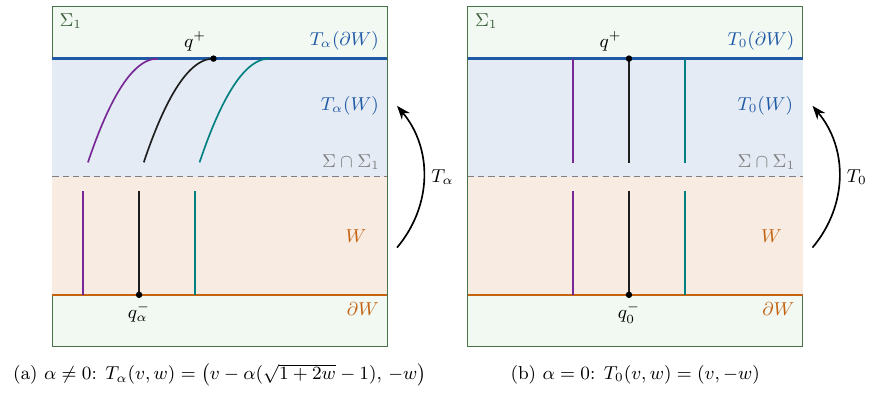}
	\caption{Transition map $T_\ag=\Pi_0^+\circ(\Pi_\ag^-)^{-1}$ of the example $Z_{\ag,\bg}$ in the section $\s_1$, in the coordinates $(v,w)$, where $\partial W=\Pi_\ag^-(L_0)$ and $T_\ag(\partial W)=\Pi_0^+(L_0)$. Notice that $T_\ag$ is not differentiable at the points of $\partial W$ for $\ag\neq 0$.} %
	\label{transicao_fig}
\end{figure}

The transition map $T_{\ag}=\Pi_0^+\circ (\Pi_\ag^-)^{-1}:W\rightarrow \s_1$ of $Z_{\ag,\bg}$ at $p$ (see Figure \ref{transicao_fig}) is given by
$$T_{\ag}(1,v,w)=\left(1, v-\ag\left(\sqrt{1+2w} -1\right), -w\right).$$
In this case, $T_{\ag}(q_{\ag}^-)= q^+$ and, for $\ag\neq 0$, $T_{\ag}$ is a homeomorphism onto its image which is not differentiable at the points of $\widetilde{S}$, as we expect when hypothesis \textbf{(AC)} is satisfied. Nevertheless, for $\ag=0$ the problematic term disappears and we have that
$$T_{0}(1,v,w)=\left(1, v, -w\right)$$
is the restriction to $W$ of a (linear) diffeomorphism of $\s_1$.

Therefore, for $\ag=0$, the first return map $P_{\bg}=D\circ T_0:W\rightarrow \s_1$ of $Z_{0,\bg}$ is given by
$$P_\bg(1,v,w)= \left(\begin{array}{c}
	1\\
	y^*(0,\bg) + a_{11}(0,\bg)v-a_{12}(0,\bg)\left(w+\frac{1}{2}\right)\vspace{0.1cm}\\
	z^*(0,\bg) + a_{21}(0,\bg)v-a_{22}(0,\bg)\left(w+\frac{1}{2}\right)
\end{array}\right),$$
which is the restriction to $W$ of a diffeomorphism of $\s_1$, and $p_0=q_0^-=\left(1,0,-\frac{1}{2}\right)\in\partial W$ is a fixed point of $P_0$ corresponding to the $\s$-polycycle $\Gamma_0$. It illustrates Theorem \ref{notAC_thm}.

Moreover, since $y^*(0,0)=0$, $z^*(0,0)=-\frac{1}{2}$, $a_{11}(0,0)=1$, $a_{12}(0,0)=0$, $a_{21}(0,0)=-\frac{1}{2}$ and $a_{22}(0,0)=-1$, we have that
$$P_0(1,v,w)=\left(1,v,w-\frac{v}{2}\right).$$
Hence, the fixed points of $P_0$ are the points of the segment $\left\{(1,0,w);\ -\frac{1}{2}\leq w<0\right\}$, which intersects $\widetilde{S}$ transversely at $p_0$. It means that the orbit of $Z_{0,0}$ through $(x,0,0)$ is a crossing cycle for every $0<x<1$ (see Figure \ref{ciclos_fig}(a)), and these periodic orbits degenerate at $\Gamma_0$ when $x\rightarrow 0$. In this case, $\Gamma_0$ is not isolated and $Z_{0,0}$ satisfies the additional hypothesis of item $(2)$ of Theorem \ref{notAC_thm}.%

\textbf{Theorems \ref{revss_thm} and \ref{revbif_thm}:} For $\ag=0$, the vector fields $X_0(x,y,z)=(1,0,x)$ and $Y_0(x,y,z)=(-1,0,x)$ satisfy $Y_0(\varphi(q))=-D\varphi(q)X_0(q)$ for $\varphi(x,y,z)=(x,y,-z)$, and $\textrm{Fix}(\varphi)$ is the plane $z=0$. It means that $Z_{0,\bg}$ is locally $\varphi$-weakly reversible at every point of the two-fold line $L_0$, for every $\bg$, and $Z_{0,0}\in\mathcal{W}_p^{\infty}$.

Nevertheless, from the expression of $P_0$ above we obtain that
$$DP_0(p_0)=\left(\begin{array}{cc}
	1 & 0\\
	-\frac{1}{2} & 1
\end{array}\right),$$
which has $1$ as a double eigenvalue. Therefore $p_0$ is not a hyperbolic fixed point of $P_0$, which means that $Z_{0,0}\in\mathcal{W}_p^{\infty}\setminus\mathcal{W}_p^{\infty}(0)$, and Theorems \ref{revss_thm} and \ref{revbif_thm} can not be applied to $Z_{0,0}$ and to the family $Z_{0,\bg}$. It agrees with Theorem \ref{revss_thm}, since we have seen that $\Gamma_0$ is not isolated for $\ag=\bg=0$, and it shows that the hyperbolicity of $p_0$ can not be removed from the hypotheses of such theorem.

The behavior of the family $Z_{0,\bg}$ is also different from the one described in Theorem \ref{revbif_thm}. In fact, for $\bg\neq 0$ we have that
$$DP_{\bg}=\dfrac{1}{5\bg-2}\left(\begin{array}{cc}
	3\bg-2 & 8\bg\\
	1-2\bg & 3\bg-2
\end{array}\right)\quad \textrm{and}\quad \det(DP_{\bg}-I)=\dfrac{4\bg}{5\bg-2}\neq 0,$$
which means that the extension of $P_{\bg}$ has a unique fixed point. A direct computation shows that it is given by $(1,-2\bg,0)$, which does not belong to $W$ and does not approach $p_0$ when $\bg\rightarrow 0$. Hence, for $\ag=0$ and $\bg\neq 0$ sufficiently small, $Z_{0,\bg}$ has no closed orbits near $\Gamma_0$. It means that all the crossing cycles of $Z_{0,0}$ and the $\s$-polycycle $\Gamma_0$ are destroyed simultaneously, for both signs of $\bg$.

\textbf{Conclusion:} In the study of this example, one can see that:
\begin{enumerate}
	\item For $\ag\neq 0$, $Z_{\ag,0}\in \mathcal{R}_p^{\infty}(0)$ and, for each fixed $\ag\neq 0$, $Z_{\ag,\bg}\in \mathcal{R}_p^{\infty}(1)$. The $\s$-polycycle $\Gamma_0$ is isolated (Theorem \ref{refractivess_thm}) and it bifurcates into a unique crossing limit cycle for $\ag\bg>0$, while all the cycles disappear for $\ag\bg<0$ (Theorem \ref{refractivebif_thm}). The analysis is done via displacement map, since the transition map $T_{\ag}$ is not differentiable.
	\item For $\ag=0$, hypothesis \textbf{(AC)} is violated, the transition map $T_0$ is a diffeomorphism and the analysis is done via first return map (Theorem \ref{notAC_thm}). In this case $Z_{0,0}\in\mathcal{W}_p^{\infty}\setminus\mathcal{W}_p^{\infty}(0)$, the $\s$-polycycle $\Gamma_0$ is the boundary of a continuum of crossing periodic orbits and it does not unfold into a crossing limit cycle.
\end{enumerate}

It is worthwhile mentioning that the value $\ag=0$ organizes the bifurcation diagram of $Z_{\ag,\bg}$ in the $(\ag,\bg)$-plane (see Figure \ref{bifurcacao_fig}(a)). In fact, the crossing limit cycle exists in the region between the line $\bg=0$ and the curve $\bg=\frac{\ag}{4+2\ag}$, which are transverse at the origin, and the side of the line $\bg=0$ where the limit cycle bifurcates changes when $\ag$ changes sign. It illustrates the importance of the hypothesis \textbf{(AC)} as well as the construction of the first return map predicted by Theorem \ref{notAC_thm}.

We conclude that, generically, a $\s$-polycycle passing through a refractive hyperbolic two-fold singularity displays a border collision bifurcation. It means that it generically appears as the collision of a crossing limit cycle with a curve of two-fold singularities, and the limit cycle disappears after such collision.

\subsubsection{A locally $\varphi$-weakly reversible example}\label{example2_sec}

Now, in order to illustrate Theorems \ref{revss_thm} and \ref{revbif_thm}, we keep $X_0(x,y,z)=(1,0,x)$ and $Y_0(x,y,z)=(-1,0,x)$ in the region $x<1$, and we replace $R_{0,\bg}$ by a family $\widetilde{R}_{\bg}$ of vector fields defined in $x>1$ which is described below.

In what follows, we are going to construct the family $\widetilde{R}_{\bg}$ from a prescribed transition map between two regions of the plane $x=1$, and then compute the first return map of the resulting family $\widetilde{Z}_{\bg}$. These computations are divided into two steps.

\textbf{Step 1:} Consider the map
$$\widetilde{D}_{\bg}(1,y,z)=\left(1,\ 2y,\ -\frac{1}{2}-3\left(z-\frac{1}{2}\right)+\bg\right).$$
Since $\widetilde{D}_\bg\left(1,0,\frac12\right)=\left(1,0,-\frac12+\bg\right)$ and $\det (D\widetilde{D}_{\bg})=-6<0$, it follows from the Tubular Flow Theorem that there exists a smooth family $\widetilde{R}_{\bg}$ of vector fields defined in $x>1$, transverse to $\s_1$ near $q^{\pm}=\left(1,0,\pm\frac{1}{2}\right)$, such that the orbit of $\widetilde{R}_{\bg}$ through each point $(1,y,z)$ near $q^+$ remains in $x>1$ until it reaches $\s_1$ at $\widetilde{D}_{\bg}(1,y,z)$. We notice that the negative sign of $\det D\widetilde{D}_{\bg}$ is necessary, since the orbits of $\widetilde{R}_{\bg}$ leave $\s_1$ near $q^+$ and it reaches $\s_1$ near $q^-$ from opposite sides (for the map $D$ of $Z_{0,0}$ we have $\det DD(q^+)=-1$).

\textbf{Step 2:} Let $\widetilde{Z}_{\bg}$ be the piecewise smooth vector field given by $X_0$, $Y_0$ and $\widetilde{R}_{\bg}$, as in the definition of $Z_{\ag,\bg}$. As in the case $\ag=0$ above, $\widetilde{Z}_{\bg}$ is locally $\varphi$-weakly reversible at every point of the two-fold line $L_0$, with $\varphi(x,y,z)=(x,y,-z)$, for every $\bg$, and $\widetilde{Z}_0$ has a $\s$-polycycle $\Gamma_0$ passing through $p=(0,0,0)$, $q^+$ and $q^-$. The transition map is $T_0(1,v,w)=(1,v,-w)$, defined in $W=\left\{(1,v,w);\ -\frac12\leq w<0\right\}$. Thus, the first return map of $\widetilde{Z}_{\bg}$ is the restriction to $W$ of the diffeomorphism
$$\widetilde{P}_{\bg}(1,v,w)=\widetilde{D}_{\bg}(1,v,-w)=\left(1,\ 2v,\ 1+3w+\bg\right).$$

In what follows, we use the first return map $\widetilde{P}_{\bg}$ to illustrate Theorems \ref{revss_thm} and \ref{revbif_thm}.

\textbf{Theorem \ref{revss_thm}:} For $\bg=0$, $p_0=\left(1,0,-\frac{1}{2}\right)$ is a fixed point of $\widetilde{P}_0$ and $D\widetilde{P}_0(p_0)=\begin{pmatrix}
	2&0\\
	0&3
\end{pmatrix}$
 has no eigenvalues of modulus $1$. Hence $p_0$ is a hyperbolic fixed point of $\widetilde{P}_0$. It follows that $\widetilde{Z}_0\in\mathcal{W}_p^{\infty}(0)$ and, since $p_0$ is the unique fixed point of $\widetilde{P}_0$, $\Gamma_0$ is the unique one-loop closed orbit of $\widetilde{Z}_0$ in a neighborhood of $\Gamma_0$.

\begin{figure}[h!]
	\centering
	\includegraphics[width=0.95\linewidth]{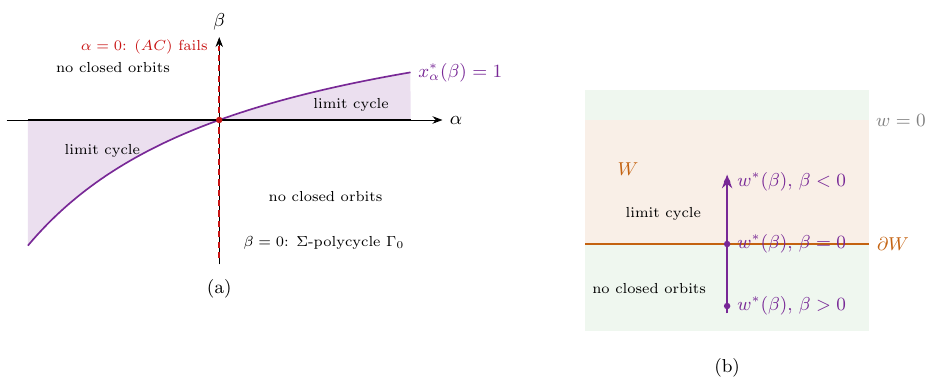}
	\caption{(a) Bifurcation diagram of $Z_{\ag,\bg}$ near $\Gamma_0$: the crossing limit cycle exists in the shaded region, between the line $\bg=0$ and the curve $\bg=\frac{\ag}{4+2\ag}$, where $x^*_\ag(\bg)=1$. In the line $\ag=0$, hypothesis $(AC)$ fails. (b) the fixed point $w^*(\bg)$ of $\widetilde{P}_{\bg}$ crosses $\partial W$ transversely at $\bg=0$.}
	\label{bifurcacao_fig}
\end{figure}

\textbf{Theorem \ref{revbif_thm} (Proposition \ref{revbif_prop}):} The family $\widetilde{Z}_{\bg}$ belongs to $\mathcal{W}_p^{\infty}(1)$. The unique fixed point of $\widetilde{P}_{\bg}$ is
$$w^*(\bg)=\left(1,0,-\frac{1}{2}-\frac{\bg}{2}\right),$$
and $W$ does not depend on $\bg$. Moreover,
$$W=\{(1,v,w); h(\bg,(1,v,w))\geq 0\}\quad\textrm{and}\quad \partial W= \{(1,v,w); h(\bg,(1,v,w))=0\},$$
where $h(\bg,(1,v,w))=w+\frac{1}{2}$. In order to analyze the position of the fixed point $w^*(\bg)$  we consider
$$\rho(\bg)=h(\bg,w^*(\bg))=-\frac{\bg}{2}.$$
Therefore (see Figure \ref{bifurcacao_fig}(b)):
\begin{itemize}
	\item for $\bg<0$, $w^*(\bg)\in \textrm{int}(W)$ and $\widetilde{Z}_{\bg}$ has a unique crossing limit cycle near $\Gamma_0$, which crosses $\s$ at the point $(\sqrt{-\bg},0,0)$ and is repelling, since the eigenvalues of $D\widetilde{P}_{\bg}$ are $2$ and $3$;
	\item for $\bg=0$, $w^*(0)=p_0\in\partial W$, corresponding to the $\s$-polycycle $\Gamma_0$;
	\item for $\bg>0$, $w^*(\bg)\notin W$ and $\widetilde{Z}_{\bg}$ has no one-loop closed orbits near $\Gamma_0$.
\end{itemize}

It is worthwhile mentioning that $\rho'(0)=-\frac12\neq 0$, and  we shall see (in equation \eqref{rho_eq}) that this is the condition which characterizes the set $\Lambda_p^1$, thus $\widetilde{Z}_{\bg}\in\Lambda_p^1$.

It illustrates Theorems \ref{revss_thm} and \ref{revbif_thm}.

\section{Proof of the Main Results} \label{proof_Sec}

\subsection{Fundamental Lemma}\label{fundamental_sec}

To prove the results of Subsections \ref{refsec} and \ref{revsec}, we make use of an appropriate local coordinate system provenient from Theorem \ref{Vishik} and we construct some local maps at a hyperbolic two-fold singularity of a piecewise smooth vector field that allow us to capture the local dynamics around such point. In this subsection we characterize such maps. In the remaining subsections we prove the main results by using the key results described here.

\begin{figure}[h!]
	\centering
	\includegraphics[width=0.62\linewidth]{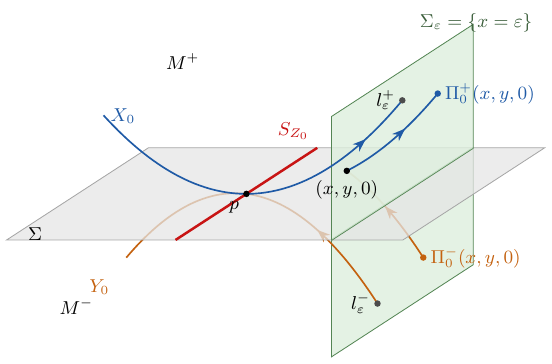}
	\caption{Local coordinates of Proposition \ref{trans_lemma} at a locally refractive hyperbolic two-fold singularity $p$ and the vertical transversal section $\s_{\e}=\{x=\e\}$. The orbits of $X_0$ (in $M^+$) and $Y_0$ (in $M^-$) through $(x,y,0)$, with $x\geq0$, define the maps $\Pi_0^+$ and $\Pi_0^-$.}
	\label{secao_fig}
\end{figure}

\begin{prop}\label{trans_lemma}
	Let $Z_0=(X_0,Y_0)$ be a piecewise smooth vector field having a locally refractive hyperbolic two-fold singularity at $p$. There exists a local coordinate system $(x,y,z)$ at $p$ ($x(p)=y(p)=z(p)=0$) such that $\s$ is given by the plane $z=0$ and $Z_0$ is given by:
	\begin{equation} \label{normalform1}
	Z_0(x,y,z)=\left\{
	\begin{array}{lcl}
		(1,0,x),  & \textrm{if }z>0, \\
		(C_1(x,y,z),C_2(x,y,z),x+zg(x,y,z)),  & \textrm{if }z<0,
	\end{array}
	\right.
\end{equation}
where $c_1=C_1(0,0,0)<0$.
Moreover, the following statements hold.
\begin{enumerate}
	\item For $\e>0$ sufficiently small, the flow of $X_0$ and $Y_0$ induce germs of $\Cr$ maps at the origin $$\Pi_0^+:\s\rightarrow\s_{\e}\textrm{ and }\Pi_0^-:\s\rightarrow\s_{\e},$$ respectively, where $\s_{\e}=\{(\e,y,z);\ y,z\in\mathbb{R}\}$ (see Figure \ref{secao_fig}).
	\item In this local coordinate system, $\Pi_0^{\pm}$ are given by
	\begin{equation}\label{transXmap}
		\Pi_0^+(x,y,0)=\left(
			\begin{array}{c}\e\\ y\\ \dfrac{\e^2-x^2}{2}\end{array}\right)
	\end{equation}
	and
	\begin{equation}\label{transYmap}
		\Pi_0^-(x,y,0)=\left(\begin{array}{c}
	\e\\
	l_{2}^-(\e)+\nu_{11}(\e)x+\nu_{12}(\e)y+\er(|(x,y)|^2)\\
	l_{3}^-(\e)+\nu_{21}(\e)x+\nu_{22}(\e)y+ \nu_{23}(\e)x^2+\er(|(xy,y^2,x^3,x^2y)|)
		\end{array}\right)
	\end{equation}
	where
	\begin{enumerate}
		\item $\nu_{11}(\e)=-\dfrac{c_2}{c_1}+\er(\e)$, with $c_2=C_2(0,0,0)$;
		\item $\nu_{12}(\e)=1+\er(\e)$;
		\item $\nu_{21}(\e)=\er(\e)$;
		\item $\nu_{22}(\e)=\er(\e^2)$;
		 \item $\nu_{23}(\e)=-\dfrac{1}{2c_1}+\er(\e).$
	\end{enumerate}
Moreover, $$l_\e^-=(\e,l_{2}^-(\e), l_{3}^-(\e))=\left(\e, \dfrac{c_2}{c_1}\e+\er(\e^2), \dfrac{1}{2c_1}\e^2+\er(\e^3)\right).$$
\item The maps $\Pi_0^{\pm}$ are defined in a neighborhood of the origin in $\s$.
\item If $ 0\leq x< \e$, then the points $(x,y,0)$ and $\Pi_0^+(x,y,0)$ (resp. $\Pi_0^-(x,y,0)$) are connected by an orbit of $X_0$ (resp. $Y_0$) contained in $M^+$ (resp. $M^-$).
\end{enumerate}

\end{prop}

\begin{proof}

Let $Z_0=(X_0,Y_0)\in\Or$ satisfying the hypotheses of this proposition.

\textbf{Step 1:} Since $Z_0$ is locally refractive at the hyperbolic two-fold singularity $p\in\s$, we have that $X_0f(q)=Y_0f(q)$ for every $q$ in a neighborhood $U$ of $p$ in $\s$, it follows that $p\in S_{Z_0}$.

Applying Vishik's Normal Form Theorem \ref{Vishik}, we obtain that there exists a change of coordinates $\Theta: \widetilde{U}\rightarrow V$, where $\widetilde{U}\subset U$ is a neighborhood of the $p$ in $M$ and $V$ is a neighborhood of the origin in $\rn{3}$, such that $\Theta(\widetilde{U}\cap\s)=V\cap\{(x,y,z); z=0\}$
and $\Theta_*X_0(x,y,z)=(1,0,x)$. Since $Z_0$ is locally refractive at $p$ and $\widetilde{U}\subset U$, it follows that, in this local coordinate system (at $p$), $Z_0$ is given by:
\begin{equation} \label{normalform}
	Z_0(x,y,z)=\left\{
	\begin{array}{lcl}
		(1,0,x),  & \textrm{if }z>0, \\
		(C_{1}(x,y,z),C_{2}(x,y,z),x+zg(x,y,z)),  & \textrm{if }z<0.
	\end{array}
	\right.
\end{equation}

Also, since $Y_0^2f(0,0,0)=C_1(0,0,0)=c_1$ and $(0,0,0)$ is a hyperbolic two-fold singularity, it follows that $c_1<0$. In this case, $X_0(0,0,0)$ and $Y_0(0,0,0)$ point to opposite sides of the fold line $x=0$.

\textbf{Step 2:} Let $\e>0$ be sufficiently small and consider the section $\s_{\e}=\{(x,y,z)\in V;\ x=\e\}$. Now, we use the normal form given by \eqref{normalform} to construct germs of transition maps at the origin $\Pi_0^+:\s\rightarrow\s_{\e}$ and $\Pi_0^-:\s\rightarrow\s_{\e}$ induced by the flows of $X_0$ and $Y_0$, respectively. More specifically, we analyze them in the semi-plane $\s_+=\{(x,y,0);\ x>0\}\subset\s$. In this case, the flying time must be positive for $\Pi_0^+$ and negative for $\Pi_0^-$.

Computing the flow of $X_0$ and obtaining the positive flying time from $\s_+$ to $\s_{\e}$, we have that
$$\Pi_0^+(x,y,0)=\left(\e,y,\dfrac{\e^2-x^2}{2}\right).$$

Notice that, since $X_0$ is defined in a neighborhood of $\overline{\s^+}$, then $\Pi_0^+$ is defined in a neighborhood of the origin and $(x,y,0)$ and $\Pi_0^+(x,y,0)$ are connected by an orbit of $X_0$ contained in $\s^+$ for every $0\leq x<\e$. It finishes the proof of items $1-4$ for $\Pi_0^+$.

\textbf{Step 3:} Now, we construct the map $\Pi_0^-$ and obtain an asymptotic expression for it.  Recall  that $$Y_0(x,y,z)=(C_1(x,y,z),C_2(x,y,z),x+zg(x,y,z)),$$ where $C_1(0,0,0)<0$ and $g$ is a smooth function. Let $\varphi_{Y_0}$ be the flow of $Y_0$ and expand $\varphi_{Y_0}((x,y,0);t)$ around $t=0$ to obtain
\begin{equation}\label{flowY}\varphi_{Y_0}((x,y,0),t)= \left(\begin{array}{c}
	x  \\
	y \\
	0
\end{array}\right)+ t \left(\begin{array}{c}
	C_1(x,y,0)  \\
	C_2(x,y,0) \\
	x
\end{array}\right) + \dfrac{t^2}{2}\left(\begin{array}{c}
	\left(\dfrac{\partial C_1}{\partial x}C_1+ \dfrac{\partial C_1}{\partial y}C_2+ x\dfrac{\partial C_1}{\partial z}\right)(x,y,0)  \vspace{0.2cm}\\
	\left(\dfrac{\partial C_2}{\partial x}C_1+ \dfrac{\partial C_2}{\partial y}C_2+ x\dfrac{\partial C_2}{\partial z} \right)(x,y,0)  \\
	C_1(x,y,0) +xg(x,y,0)
\end{array}\right) +\er(t^3).\end{equation}

Consider $\mathcal{F}: \s \times \mathbb{R}\times (-\e_0,\e_0)\rightarrow \mathbb{R}$, such that $\mathcal{F}(x,y,t,\e)=\pi_1\circ\varphi_{Y_0}((x,y,0);t)-\e$ and notice that
\begin{equation}\label{F_exp}
	\mathcal{F}(x,y,t,\e)=-\e+x+C_1(x,y,0)t +\er(t^2)
\end{equation}
satisfies
$$\mathcal{F}(0,0,0,0)=0\ \textrm{ and } \dfrac{\partial \mathcal{F}}{\partial t}(0,0,0,0)=C_1(0,0,0)<0.$$

Therefore, from the Implicit Function Theorem, we obtain a unique flying time $T_*(x,y,\e)$ such that, in a small neighborhood of $\vec{0}\in\rn{4}$:

$$\mathcal{F}(x,y,t,\e)=0\textrm{ if, and only if, }t=T_*(x,y,\e).$$

Moreover, $T_*$ is a $\Cr$ function and $T_*(0,0,0)=0$. Replacing $t=T_*(x,y,\e)$ in \eqref{F_exp} and solving for $T_*$, we obtain that
$$T_*(x,y,\e)=(x-\e)\left(-\dfrac{1}{c_1}+R(x,y,\e)\right)$$
where $c_1=C_1(0,0,0)<0$ and $R$ is a $\Cr$-function such that $R(x,y,\e)=\er(|(x,y,\e)|)$. Consequently, $T_*(x,y,\e)=\er(|x-\e|)$. Notice that, for $0\leq x<\e,\e>0$ and $y$ sufficiently small, we have that $T_*(x,y,\e)<0$ as expected. Since $Y_0$ is defined in a neighborhood of $\overline{\s^+}$, then $T_*$ is defined in a neighborhood of the origin and for $0\leq x<\e,\e>0$ and $y$ sufficiently small, we have that $T_*(x,y,\e)<0$. It means that we can define the map
$$\Pi_0^-(x,y,0)=\varphi_{Y_0}((x,y,0), T_*(x,y,\e))$$
in a neighborhood of the origin.

Also, since $Y_0f(x,y,0)=x>0$, for $x>0$, we have that for $0\leq x<\e$ the orbit of $Y_0$ connecting $(x,y,0)$ and $\Pi_0^-(x,y,0)$ is contained in $\s^-$ for $y$ small and $0\leq x<\e$. It proves items $3$ and $4$ for $\Pi_0^-$.

\textbf{Step 4:} Now, notice that

$$(T_*(x,y,\e))^2=(x^2-2x\e+\e^2)\left(-\dfrac{1}{c_1}+R(x,y,\e)\right)^2= \dfrac{1}{c_1^2}x^2+ R_1(x,y,\e),$$
where $R_1$ is a $\Cr$-function such that $R_1(x,y,\e)=x^2R_{11}(x,y,\e)+R_{12}(x,y,\e)$ with $R_{11}(x,y,\e)=\er(|(x,y,\e)|)$ and $R_{12}(x,y,\e)=\er(\e|(x,\e)|)$. It follows that $(T_*(x,y,\e))^2=\er(|(x,\e)|^2)$.

Therefore, the map $\Pi_0^-$ is given by
$$\Pi_0^-(x,y,0)=\left(\e,\Pi_{02}^-(x,y),\Pi_{03}^-(x,y) \right),$$
where
$$\Pi_{02}^-(x,y)=y+C_2(x,y,0)(x-\e)\left(-\dfrac{1}{c_1}+R(x,y,\e)\right)+R_2(x,y,\e)$$
and
$$\Pi_{03}^-(x,y)=x(x-\e)\left(-\dfrac{1}{c_1}+R(x,y,\e)\right)+ \dfrac{1}{2}\left(C_1(x,y,0)+xg(x,y,0)\right)\left(\dfrac{1}{c_1^2}x^2+ R_1(x,y,\e)\right)+R_3(x,y,\e),$$
where $R_2(x,y,\e)=\er(|(x,\e)|^2)$ and $R_3(x,y,\e)=\er(|(x,\e)|^3)$.

From the expressions above, computing the derivatives of $\Pi_{02}^-$ and $\Pi_{03}^-$ at the origin (which are $\e$-dependent), we obtain

$$\Pi_{02}^-(x,y)=l_{2}^-(\e)+\nu_{11}(\e)x+\nu_{12}(\e)y+\er(|(x,y)|^2)$$
and
$$\Pi_{03}^-(x,y)=l_{3}^-(\e)+\nu_{21}(\e)x+\nu_{22}(\e)y+ \nu_{23}(\e)x^2+\er(|(xy,y^2,x^3,x^2y)|),$$
where
$$\nu_{11}(\e)=-\dfrac{c_2}{c_1}+\er(\e),\ \nu_{12}(\e)=1+\er(\e),$$
with $c_2=C_2(0,0,0)$, $\nu_{21}(\e)=\er(\e),\nu_{22}(\e)=\er(\e^2)$, and
$$\nu_{23}(\e)=-\dfrac{1}{2c_1}+\er(\e).$$

Since $T_*(0,0,\e)=\dfrac{1}{c_1}\e+\er(\e^2)$, which means that
$$l_{\e}^-=(\e,l_{2}^-(\e), l_{3}^-(\e))=\varphi_{Y_0}((0,0,0),T_*(0,0,\e))=\left(\e, \dfrac{c_2}{c_1}\e+\er(\e^2), \dfrac{1}{2c_1}\e^2+\er(\e^3)\right).$$

It finishes the proof of items $1$ and $2$ for $\Pi_0^-$.
\end{proof}

\begin{figure}[h!]
	\centering
	\includegraphics[width=0.85\linewidth]{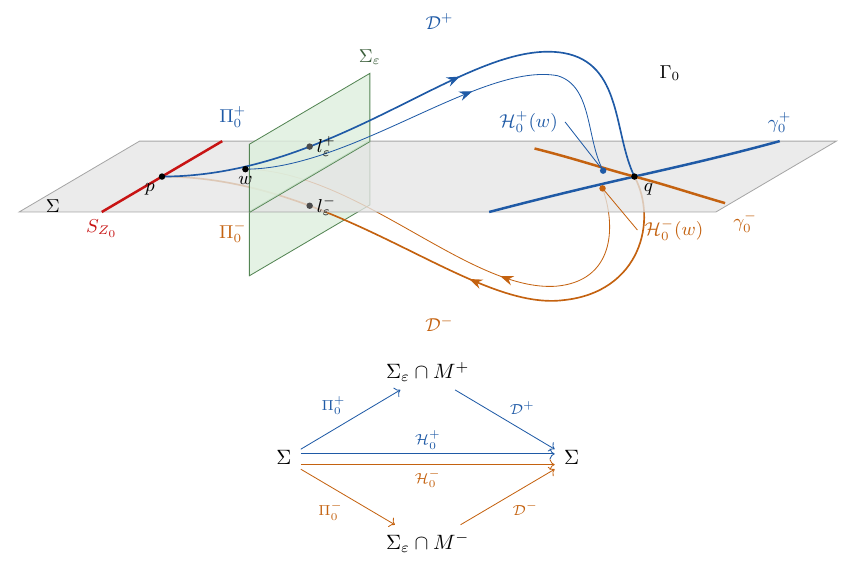}
	\caption{The half return maps $\mathcal{H}_0^{\pm}=\mathcal{D}^{\pm}\circ\Pi_0^{\pm}$ along the $\s$-polycycle $\Gamma_0$. The curves $\gamma_0^{\pm}$ are the images of the curve of two-fold singularities $S_{Z_0}$ through the flows of $X_0$ and $Y_0$, respectively.}
	\label{composicoes_fig}
\end{figure}

\begin{lemma}[Fundamental Lemma]\label{fundamental}
	Let $Z_0=(X_0,Y_0)$ be a piecewise smooth vector field satisfying conditions $(i)$--$(v)$ of the definition of $\mathcal{R}_p^{\infty}$.

 There exists a coordinate system $(x,y,z)$ defined in a neighborhood $\mathcal{V}$ of  $$\Gamma_0=\{\varphi_{X_0}(t,p);0\leq t\leq T_0^+\}\cup\{\varphi_{Y_0}(t,p);T_0^-\leq t\leq 0\}$$ such that $\mathcal{V}\cap\s$ is contained in the plane $z=0$ and $x(p)=y(p)=z(p)=0$. Moreover, in this coordinate system, the flows of $X_0$ and $Y_0$ induce germs of $\Cr$-half return maps at the origin (see Figure \ref{composicoes_fig})
 $$\mathcal{H}_0^+:\s\rightarrow\s\textrm{ and }\mathcal{H}_0^-:\s\rightarrow\s,$$ satisfying
 \begin{enumerate}
	\item $\mathcal{H}_0^{\pm}(0,0,0)=(q_{1,\pm},q_{2,\pm},0)$ where $q_{\pm}=(q_{1,\pm},q_{2,\pm},0)$ in this coordinate system;
	\item $\mathcal{H}_0^{\pm}(x,y,0)=\left(\overline{\mathcal{H}_0^{\pm}}(x,y),0\right)$ with
	\begin{equation}\label{Hplus_eq}
\overline{\mathcal{H}_0^+}(x,y)= \left(\begin{array}{c}
q_{1,+}\\
q_{2,+}
\end{array}\right)+\begin{pmatrix}
	0&a_1^+\vspace{0.2cm}\\
0& a_2^+
\end{pmatrix}\left(\begin{array}{c}
x\\
y
\end{array}\right) +\er(|(x,y)|^2)
\end{equation}
and
	\begin{equation}\label{Hminus_eq}
\overline{\mathcal{H}_0^-}(x,y)= \left(\begin{array}{c}
q_{1,-}\\
q_{2,-}
\end{array}\right)+\begin{pmatrix}
	-\dfrac{c_2}{c_1}a_1^-&a_1^-\vspace{0.2cm}\\
-\dfrac{c_2}{c_1}a_2^-& a_2^-
\end{pmatrix}\left(\begin{array}{c}
x\\
y
\end{array}\right) +\er(|(x,y)|^2)
\end{equation}
where $C_i=\pi_i\circ Y_0$, $E_i=\pi_i\circ X_0$, $i=1,2,3$, $c_1=C_1(0,0,0)$, $c_2=C_2(0,0,0)$,
$$a_1^+=\dfrac{\partial \pi_1\circ \varphi_{X_0}}{\partial y}((0,0,0),T_0^+)-\dfrac{E_1(q_+)}{E_3(q_+)}\dfrac{\partial \pi_3\circ \varphi_{X_0}}{\partial y}((0,0,0),T_0^+),$$
$$a_2^+=\dfrac{\partial \pi_2\circ \varphi_{X_0}}{\partial y}((0,0,0),T_0^+)-\dfrac{E_2(q_+)}{E_3(q_+)}\dfrac{\partial \pi_3\circ \varphi_{X_0}}{\partial y}((0,0,0),T_0^+),$$
$$a_1^-=\dfrac{\partial \pi_1\circ \varphi_{Y_0}}{\partial y}((0,0,0),T_0^-)-\dfrac{C_1(q_-)}{C_3(q_-)}\dfrac{\partial \pi_3\circ \varphi_{Y_0}}{\partial y}((0,0,0),T_0^-)$$ and
$$a_2^-=\dfrac{\partial \pi_2\circ \varphi_{Y_0}}{\partial y}((0,0,0),T_0^-)-\dfrac{C_2(q_-)}{C_3(q_-)}\dfrac{\partial \pi_3\circ \varphi_{Y_0}}{\partial y}((0,0,0),T_0^-).$$
 \end{enumerate}
 \end{lemma}

\begin{proof} Let $(x,y,z)$ be the coordinate system at $p$ given by Proposition \ref{trans_lemma} and consider the maps $\Pi_0^{\pm}$ given by the same proposition.

Consider the function $\mathcal{G}(x,y,z,t)=\pi_3\circ\varphi_{Y_0}((x,y,z),t)$, and notice that from hypothesis, we have that $\mathcal{G}(0,0,0,T_0^-)=0$ and $$\dfrac{\partial \mathcal{G}}{\partial t}(0,0,0,T_0^-)=C_3(\varphi_{Y_0}((0,0,0), T_0^-))=C_3(q_-)\neq 0,$$
since $Y_0$ is transverse to $\s$ at $q_-$. Hence, from the Implicit Function Theorem, there exist  a small neighborhood $V$ of the origin and a smooth function $\mathcal{T}_-:V\rightarrow\rn{}$ such that $\pi_3\circ\varphi_{Y_0}((x,y,z),\mathcal{T}_-(x,y,z))=0$. Moreover, $\mathcal{T}_-(0,0,0)=T_0^-$ and $$\mathcal{T}_-(x,y,z)=T_0^--\dfrac{1}{C_3(q_-)}\nabla(\pi_3\circ\varphi_{Y_0}((0,0,0),T_0^-))\cdot (x,\ y,\ z)+\er(|(x,y,z)|^2),$$
where $Y_0=(C_1,C_2,C_3)$ and $\nabla=\left(\dfrac{\partial}{\partial x},\dfrac{\partial}{\partial y}, \dfrac{\partial}{\partial z}\right)$. Therefore $\mathcal{T}_-(x,y,z)$ is the flying time where the orbit of $Y_0$ through $(x,y,z)$ (near the origin) reaches $\s$ near $q_-$.

Notice that $\Pi_0^-(0,0,0)=l_\e^-$ and $|l_\e^-|=\er(\e)$, therefore, taking $\e_0>0$ sufficiently small, we can see that $\Pi_0^-(0,0,0)\in V$ for every $0\leq\e\leq \e_0$. Moreover, there exists a small neighborhood $U_{0}\subset \s$ of the origin  such that $\Pi_0^-(U_0)\subset V$.

Based on that, we can construct a germ $\mathcal{D}:(\s_{\e},l_\e^-)\rightarrow(\s,q_-)$ induced by the flow of $Y_0$ which is given by $$\mathcal{D}(\e,y,z)=\varphi_{Y_0}((\e,y,z),\mathcal{T}_-(\e,y,z)).$$

Clearly, $\mathcal{D}$ is a $\Cr$-map and we intend to expand it around the point $l_\e^-$.

\textbf{Step 1:} Since

$$\mathcal{T}_-(\e,y,z)=T_0^--\dfrac{1}{C_3(q_-)}\nabla(\pi_3\circ\varphi_{Y_0}((0,0,0),T_0^-))\cdot (\e,\ y,\ z)+\er(|(\e,y,z)|^2),$$
we have that
$$\bg_1(\e)=\dfrac{\partial \mathcal{T}_-}{\partial y}(l_\e^-)=-\dfrac{1}{C_3(q_-)}\dfrac{\partial \pi_3\circ\varphi_{Y_0}}{\partial y}((0,0,0),T_0^-)+\er(\e),$$
$$\bg_2(\e)=\dfrac{\partial \mathcal{T}_-}{\partial z}(l_\e^-)=-\dfrac{1}{C_3(q_-)}\dfrac{\partial \pi_3\circ\varphi_{Y_0}}{\partial z}((0,0,0),T_0^-)+\er(\e),$$
and
$$\mathcal{T}_-(l_\e^-)=T_0^-+\er(\e).$$

Therefore

$$\mathcal{T}_-(\e,y,z)= \mathcal{T}_-(l_\e^-)+\bg_1(\e)(y-l_2^-(\e))+\bg_2(\e)(z-l_3^-(\e))+\er(|(y-l_2^-(\e),z-l_3^-(\e))|^2).$$

\textbf{Step 2:} Let $T_\e=\mathcal{T}_-(l_\e^-)$. Expanding $\varphi_{Y_0}((x,y,z),t)$ around $(l_\e^-,T_\e)$ and using that $l_\e^-=\er(\e)$ and $T_\e=T_0^-+\er(\e)$, we have that $D\varphi_{Y_0}(l_\e^-,T_\e)=D\varphi_{Y_0}((0,0,0),T_0^-)+\er(\e)$ and $Y_0(\varphi_{Y_0}((\e,y,z),T_\e))=Y_0(q_-)+\er(|(y-l_2^-(\e),z-l_3^-(\e))|)$.

\textbf{Step 3:} Combining these expansions with the expression of $\mathcal{T}_-(\e,y,z)-T_\e$ obtained in Step 1,
we obtain that
$$\mathcal{D}(\e,y,z)=q_-+H(\e)\left(\begin{array}{c}
0\\
y-l_2^-(\e)\\
z- l_3^-(\e)
\end{array}\right) +\er(|(y-l_2^-(\e), z-l_3^-(\e))|^2),$$
where
$$H(\e)=D\varphi_{Y_0}((0,0,0),T_0^-)+ Y_0(q_-)\begin{pmatrix} 0 & \bg_1(\e) & \bg_2(\e) \end{pmatrix}+\er(\e).$$

Now, from construction, $\pi_3\circ\mathcal{D}(\e, y, z)\equiv 0$. Therefore, writing $q_-=(q_{1,-},q_{2,-},0)$, we have that

$$\mathcal{D}(\e,y,z)=(\overline{\mathcal{D}_\e}(y,z),0),$$

where

$$\overline{\mathcal{D}_\e}(y,z)=\left(\begin{array}{c}
q_{1,-}\\
q_{2,-}
\end{array}\right)+\begin{pmatrix}
	a_{11}^-(\e)&a_{12}^-(\e)\\
a_{21}^-(\e)& a_{22}^-(\e)
\end{pmatrix}\left(\begin{array}{c}
y-l_2^-(\e)\\
z- l_3^-(\e)
\end{array}\right) +\er(|(y-l_2^-(\e), z-l_3^-(\e))|^2)$$
with
$$a_{i1}^-(\e)= \dfrac{\partial \pi_i\circ \varphi_{Y_0}}{\partial y}((0,0,0),T_0^-)-\dfrac{C_i(q_-)}{C_3(q_-)}\dfrac{\partial \pi_3\circ \varphi_{Y_0}}{\partial y}((0,0,0),T_0^-)+\er(\e),\ i=1,2,$$
and
$$a_{i2}^-(\e)= \dfrac{\partial \pi_i\circ \varphi_{Y_0}}{\partial z}((0,0,0),T_0^-)-\dfrac{C_i(q_-)}{C_3(q_-)}\dfrac{\partial \pi_3\circ \varphi_{Y_0}}{\partial z}((0,0,0),T_0^-)+\er(\e),\ i=1,2.$$

Also, we notice that $Y_0$ is transverse to $\s_{\e}$ at $l_\e^-$ for every $\e\in(-\e_0,\e_0)$. Therefore, $\overline{\mathcal{D}_\e}$ is a local diffeomorphism at $l_\e^-$ for every $\e\in(-\e_0,\e_0)$.

\textbf{Step 4:} Now, for $\e>0$, we analyze the composition $\mathcal{D}\circ\Pi_0^-(x,y,0)$. In fact, using the asymptotic expressions of these maps, we obtain that
$$\mathcal{D}\circ\Pi_0^-(x,y,0)= ( \mathcal{H}_0^-(x,y),0),$$
where
$$\mathcal{H}_0^-(x,y)= \left(\begin{array}{c}
q_{1,-}\\
q_{2,-}
\end{array}\right)+\begin{pmatrix}
	a_{11}^-(\e)&a_{12}^-(\e)\\
a_{21}^-(\e)& a_{22}^-(\e)
\end{pmatrix}\left(\begin{array}{c}
\nu_{11}(\e)x+\nu_{12}(\e)y+\er(|(x,y)|^2)\\
\nu_{21}(\e)x+\nu_{22}(\e)y+\er(|(x,y)|^2)
\end{array}\right) +\er(|(x,y)|^2)$$

Using that $\nu_{21}(\e)=\er(\e)$ and $\nu_{22}(\e)=\er(\e^2)$, we obtain that

$$\mathcal{H}_0^-(x,y)= \left(\begin{array}{c}
q_{1,-}\\
q_{2,-}
\end{array}\right)+\begin{pmatrix}
	b_{11}^-(\e)&b_{12}^-(\e)\\
b_{21}^-(\e)& b_{22}^-(\e)
\end{pmatrix}\left(\begin{array}{c}
x\\
y
\end{array}\right) +\er(|(x,y)|^2)$$
where
\begin{itemize}
	\item $b_{11}^-(\e)= a_{11}^-(\e)\nu_{11}(\e)+\er(\e)=-\dfrac{c_2}{c_1}a_{11}^-(0)+\er(\e)$;
	\item $b_{12}^-(\e)= a_{11}^-(0)+\er(\e)$;
	\item $b_{21}^-(\e)= -\dfrac{c_2}{c_1}a_{21}^-(0)+\er(\e)$;
	\item $b_{22}^-(\e)= a_{21}^-(0)+\er(\e)$.
\end{itemize}

Notice that the composition $\mathcal{D}\circ\Pi_0^-$ represents the transition map along orbits of $Y_0$ from $\s$ to $\s$. Therefore, although the auxiliary maps $\Pi_0^-$ and $\mathcal{D}$ depend on the choice of the transversal section $\s_\e$, the composition $\mathcal{D}\circ\Pi_0^-$ is independent of $\e$. Consequently, its linear part at the origin is $\e$-independent, which means that the coefficients $b_{i,j}$, $1\leq i,j\leq 2$, are constants. Finally, taking $\e\rightarrow 0^+$, we obtain that

$$\mathcal{H}_0^-(x,y)= \left(\begin{array}{c}
q_{1,-}\\
q_{2,-}
\end{array}\right)+\begin{pmatrix}
	-\dfrac{c_2}{c_1}a_1^-&a_1^-\vspace{0.2cm}\\
-\dfrac{c_2}{c_1}a_2^-& a_2^-
\end{pmatrix}\left(\begin{array}{c}
x\\
y
\end{array}\right) +\er(|(x,y)|^2),$$
where $$a_1^-=\dfrac{\partial \pi_1\circ \varphi_{Y_0}}{\partial y}((0,0,0),T_0^-)-\dfrac{C_1(q_-)}{C_3(q_-)}\dfrac{\partial \pi_3\circ \varphi_{Y_0}}{\partial y}((0,0,0),T_0^-)$$ and
$$a_2^-=\dfrac{\partial \pi_2\circ \varphi_{Y_0}}{\partial y}((0,0,0),T_0^-)-\dfrac{C_2(q_-)}{C_3(q_-)}\dfrac{\partial \pi_3\circ \varphi_{Y_0}}{\partial y}((0,0,0),T_0^-).$$

 The expression of $\overline{\mathcal{H}_0^+}$ follows from the same procedure applied to $X_0$, and its first column vanishes since $\frac{\partial \Pi_0^+}{\partial x}(0,y,0)=(0,0,0)$ (see also Lemma \ref{kernel_rem} below).
\end{proof}

The next lemma describes the geometric meaning of the first columns of the linear parts of $\overline{\mathcal{H}_0^{\pm}}$ and of $\Pi_0^-$, which is given by the fact that the derivatives of these maps vanish in the direction of the vector field at the two-fold singularity.

\begin{lemma}\label{kernel_rem}
In the coordinate systems of Proposition \ref{trans_lemma} and Lemma \ref{fundamental}, the following relations hold:
$$c_1\dfrac{\partial \overline{\mathcal{H}_0^-}}{\partial x}(0,0)+c_2\dfrac{\partial \overline{\mathcal{H}_0^-}}{\partial y}(0,0)=0\quad\textrm{and}\quad \dfrac{\partial \overline{\mathcal{H}_0^+}}{\partial x}(0,0)=0,$$
$c_1\nu_{11}(\e)+c_2\nu_{12}(\e)=0$ and $c_1\nu_{21}(\e)+c_2\nu_{22}(\e)=0$ for every $\e>0$ sufficiently small. Moreover, these relations remain valid when $Z_0$ is replaced by a smooth family $Z_{\ag}$ written in the normal form \eqref{normalform1}.
\end{lemma}
\begin{proof}
Consider $\psi^-(x,y,z)=\varphi_{Y_0}\left((x,y,z),\mathcal{T}_-(x,y,z)\right)$, where $\mathcal{T}_-$ is given in the proof of Lemma \ref{fundamental}. From the uniqueness of $\mathcal{T}_-$, we have that $\mathcal{T}_-(\varphi_{Y_0}((x,y,z),t))=\mathcal{T}_-(x,y,z)-t$, thus $\psi^-$ is constant along the orbits of $Y_0$ and $D\psi^-(x,y,z)\,Y_0(x,y,z)=0$ near the origin.

Since $\mathcal{H}_0^-=\psi^-|_{\s}$ and $Y_0(0,0,0)=(c_1,c_2,0)$ is tangent to $\s$, this identity at the origin gives the first relation. The same argument applied to $X_0$, with $X_0(0,0,0)=(1,0,0)$, gives $\frac{\partial \overline{\mathcal{H}_0^+}}{\partial x}(0,0)=0$.

Analogously, extending the flying time $T_*$ of Proposition \ref{trans_lemma} to points outside $\s$ through the Implicit Function Theorem, the map $\psi_{\e}(x,y,z)=\varphi_{Y_0}((x,y,z),T_*(x,y,z,\e))$ is constant along the orbits of $Y_0$ and satisfies $\psi_{\e}|_{\s}=\Pi_0^-$. Hence $c_1\frac{\partial \Pi_0^-}{\partial x}(0,0,0)+c_2\frac{\partial \Pi_0^-}{\partial y}(0,0,0)=0$, and, from \eqref{transYmap}, the second and third coordinates of this equality give the remaining relations.

These arguments only use that the maps are induced by the flow of a smooth vector field which is tangent to $\s$ at the two-fold singularity, thus they also hold for a smooth family $Z_{\ag}$ written in the normal form \eqref{normalform1}, with $c_i$ replaced by $c_i(\ag)=C_i(0,0,0;\ag)$, $i=1,2$.
\end{proof}

\subsection{Proof of Theorem \ref{refractivess_thm}}

The proof of Theorem \ref{refractivess_thm} is divided in the proof of items $1$ and $2$.

\subsubsection{Proof of item $1$}

Let $Z_0=(X_0,Y_0)\in \mathcal{R}_p^{\infty}(0)$. From \cite{V}, given a small neighborhood $U$ of $p$ in $\s$, there exist neighborhoods $\mathcal{U}_1$ of $X_0$ and $\mathcal{U}_2$ of $Y_0$ in $\Xr$ such that every $X\in \mathcal{U}_1$ (resp. $Y\in \mathcal{U}_2$) has a curve of tangency points $S_X$ (resp. $S_Y$) with $\s$ composed by visible fold points. Therefore, if $Z=(X,Y)\in \mathcal{U}_1\times\mathcal{U}_2$ and $Z$ is locally refractive in $U$, then $Z$ has a curve of hyperbolic two-fold singularities $\gamma_Z$.

From conditions $(ii)$--$(v)$ of the definition of $\mathcal{R}_p^{\infty}$, it follows that the flow of $X$ (resp. $Y$) carry $\gamma_Z$ onto a curve $\gamma_Z^+$ (resp. $\gamma_Z^-$) in $\s$ through orbits contained in $M^+$ (resp. $M^-$).

Using the continuous dependence of initial conditions and parameters and that $\gamma_{Z_0}^+$ and $\gamma_{Z_0}^-$ intersect transversally at $q_{Z_0}$, since $Z_0$ satisfies condition $(T)$ it follows that $\gamma_Z^+$ and $\gamma_Z^-$ intersect transversally at $q_Z$ near $q_{Z_0}$.

Hence, if $Z\in \mathcal{U}_1\times\mathcal{U}_2\cap \mathcal{R}_p^{\infty}$, it follows that $q_Z$ is in the $\s$-polycycle $\Gamma_Z$ of $Z$ through $p$. Therefore $Z$ also satisfies $(T)$.

Since $Z_0$ satisfies $(AC)$, $X_0(p)$ and $Y_0(p)$ are linearly independent. Again, from the continuous dependence of initial conditions and parameters, it follows that $X(p)$ and $Y(p)$ are linearly independent for every $Z\in \mathcal{U}_1\times\mathcal{U}_2\cap \mathcal{R}_p^{\infty}$. It means that $Z$ satisfies $(AC)$ in this case. If $\mathcal{U}=\mathcal{U}_1\times \mathcal{U}_2\cap \mathcal{R}_p^{\infty}$, then $\mathcal{U}$ is open in $\mathcal{R}_p^{\infty}$ and $Z_0\in\mathcal{U}\subset \mathcal{R}_p^{\infty}(0)$.

It proves that $\mathcal{R}_p^{\infty}(0)$ is open in $\mathcal{R}_p^{\infty}$.

Now, let $Z_0\in \mathcal{R}_p^{\infty}\setminus \mathcal{R}_p^{\infty}(0)$. It means that either $X_0(p)$ and $Y_0(p)$ are anti-collinear or $\gamma_{Z_0}^+$ and $\gamma_{Z_0}^-$ are tangent at $q_{Z_0}$.

We construct piecewise smooth vector fields in $\mathcal{R}_p^{\infty}(0)$ arbitrarily close to $Z_0$ through three local modifications of $Z_0$, each of them preserving the $\s$-polycycle $\Gamma_0$. If $Z_0$ already satisfies $(AC)$, Steps 1 and 2 are not necessary, and if $Z_0$ already satisfies $(T)$, Step 3 is not necessary.

\textbf{Step 1: } Using Proposition \ref{trans_lemma}, there exist a small neighborhood $V$ of $p$, which does not contain $q$, and a change of coordinates $\Psi: (V,p)\rightarrow (W,\vec{0})$ such that
$$\Psi_*Z_0(x,y,z)=\left\{
\begin{array}{lcl}
	(1,0,x) &\textrm{ if}& z>0,\\
	(c_1+A_1(x,y,z),A_2(x,y,z), x+zA_3(x,y,z))&\textrm{ if}& z<0,
\end{array}
\right.$$
where $c_1<0$ and $A_1,A_2,A_3=\er(|(x,y,z)|)$. Using bump functions, we construct $Z^1_{\ag}=(X_0,Y^1_{\ag})$ such that $Z^1_{\ag}=Z_0$ outside $V$ and
$$\Psi_*Z^1_{\ag}(x,y,z)=\left\{
\begin{array}{lcl}
(1,0,x) &\textrm{ if}& z>0,\\
	(c_1+A_1(x,y,z),\ag+A_2(x,y,z), x+zA_3(x,y,z))&\textrm{ if}& z<0,
\end{array}
\right.$$
in a neighborhood of the origin. Since the third coordinate of $Y_0$ was not modified, $Z^1_{\ag}$ is locally refractive at $p$, and $p$ is a hyperbolic two-fold singularity of $Z^1_{\ag}$. Moreover, $X_0(p)$ and $Y^1_{\ag}(p)$ are given by $(1,0,0)$ and $(c_1,\ag,0)$ in the coordinates $(x,y,z)$, thus they are not anti-collinear for $\ag\neq0$.

\textbf{Step 2: } Since $X_0$ was not modified, the orbit of $X_0$ through $p$ still reaches $\s$ at $q$. On the other hand, the orbit of $Y_0$ through $p$ crosses $V$, thus the orbit of $Y^1_{\ag}$ through $p$, in negative time, may reach $\s$ at a point different from $q$. In order to correct it, we use the Tubular Flow Theorem  to construct a tubular flow box $B$ of $Y_0$ around a point of $\Gamma_0\cap M^-$, contained in $M^-$ and disjoint from $V$, with coordinates $(s,u)\in(-1,1)\times\rn{2}$ in which $Y_0=(1,0)$, $\Gamma_0\cap B=\{u=0\}$, and the transverse section $s=1$ is the one closer to $p$ along $\Gamma_0$. From the continuous dependence on parameters, the orbit of $Y^1_{\ag}$ through $p$ crosses the section $s=1$, in negative time, at a point $(1,u_{\ag})$, with $u_{\ag}\rightarrow0$ as $\ag\rightarrow0$. Let $\chi:\rn{}\rightarrow[0,1]$ be a $\Cr$ function such that $\chi(s)=0$ for $s\leq-\frac{1}{2}$ and $\chi(s)=1$ for $s\geq\frac{1}{2}$, and let $Y_{\ag}$ be the vector field which coincides with $Y^1_{\ag}$ outside $B$ and is given by $(1,u_{\ag}\chi'(s))$ in $B$. The orbit of $Y_{\ag}$ in $B$ through a point $(-1,u_0)$ of the section $s=-1$ is given by $u(s)= u_0+u_{\ag}\chi(s)$, thus the orbit through $(-1,0)\in\Gamma_0$ reaches the section $s=1$ at $(1,u_{\ag})$. Therefore, the orbit of $Y_{\ag}$ through $p$, in negative time, follows $\Gamma_0$ outside $V\cup B$ and reaches $\s$ exactly at $q$. Since $B$ does not intersect $\s$ nor $V$, $Z_{\ag}=(X_0,Y_{\ag})$ coincides with $Z^1_{\ag}$ near $p$. Hence $Z_{\ag}\in\mathcal{R}_p^{\infty}$, $Z_{\ag}$ satisfies $(AC)$ for $\ag\neq0$, and $Z_{\ag}\rightarrow Z_0$ as $\ag\rightarrow 0$.

\textbf{Step 3:} Let $B'$ be a tubular flow box of $X_0$ around a point of $\Gamma_0\cap M^+$, disjoint from $\s$, $V$ and $B$, with coordinates $(s,u)\in(-1,1)\times\rn{2}$ in which $X_0=(1,0)$ and $\Gamma_0\cap B'=\{u=0\}$. Given $\bg\in\rn{}$, let $X_{\bg}$ be the vector field which coincides with $X_0$ outside $B'$ and is given by $(1,\bg\chi'(s)Ju)$ in $B'$, where $J$ is the rotation by $\pi/2$ in $\rn{2}$. The orbit in $B'$ through a point $(-1,u_0)$ in the section $s=-1$ is given by $u(s)=\exp(\bg\chi(s)J)u_0$, thus the map induced by $X_{\bg}$ from the section $s=-1$ to the section $s=1$ is the rotation by the angle $\bg$, which fixes $u=0$. Hence the orbit of $X_{\bg}$ through $p$ still reaches $\s$ at $q$, and $Z_{\ag,\bg}=(X_{\bg},Y_{\ag})\in\mathcal{R}_p^{\infty}$. Moreover, the tangent line of $\gamma^+_{Z_{\ag,\bg}}$ at $q$ is the image of the tangent line of $\gamma^+_{Z_{\ag}}$ through a linear isomorphism composed with a rotation by $\bg$, while $\gamma^-_{Z_{\ag,\bg}}=\gamma^-_{Z_{\ag}}$. Therefore, if $\gamma^{\pm}_{Z_{\ag}}$ are tangent at $q$, they become transverse for $\bg\neq0$ small, and since $B'$ does not intersect $V$, $Z_{\ag,\bg}$ still satisfies $(AC)$.

Consequently, $Z_{\ag,\bg}\in\mathcal{R}_p^{\infty}(0)$ for $\ag\neq0$ and $\bg\neq0$ small (or $\ag=0$, or $\bg=0$, when the corresponding condition already holds for $Z_0$), and $Z_{\ag,\bg}\rightarrow Z_0$ as $(\ag,\bg)\rightarrow(0,0)$. It proves that $\mathcal{R}_p^{\infty}(0)$ is dense in $\mathcal{R}_p^{\infty}$.

\subsubsection{Proof of item $2$}

Let $Z_0=(X_0,Y_0)\in \mathcal{R}_p^{\infty}(0)$ and consider that $\Gamma_0$ is the $\s$-polycycle of $Z_0$ passing through $p$. From Fundamental Lemma \ref{fundamental}, there exists a coordinate system $(x,y,z)$ defined in a neighborhood $\mathcal{V}$ of $\Gamma_0$ such that $\mathcal{V}\cap\s$ is the plane $z=0$ and $x(p)=y(p)=z(p)=0$ where the half return maps $\mathcal{H}_0^{\pm}:\s\rightarrow\s$ induced by the flow of $X_0$ and $Y_0$, respectively, are given by $\mathcal{H}_0^{\pm}(x,y,0)=(\overline{\mathcal{H}_0^{\pm}}(x,y),0)$, with $\overline{\mathcal{H}_0^{+}}$ and $\overline{\mathcal{H}_0^{-}}$ given by \eqref{Hplus_eq} and \eqref{Hminus_eq},
where $q_{\pm}=(q_{1,\pm},q_{2,\pm},0)\in\s$ are the image of the origin through $X_0$ and $Y_0$, respectively, $c_1\neq 0$, $a_1^{\pm}$, and $a_2^{\pm}$ are constants given by $Z_0$. It is worthwhile to mention that, in this coordinate system, the tangency set of $Z_0$ is given by $x=0$, $X_0(0,0,0)=(1,0,0)$ and $Y_0(0,0,0)=(c_1,c_2,0)$.

Since $Z_0\in \mathcal{R}_p^{\infty}(0)$, we have that $q_-=q_+:=q=(q_1,q_2,0)$, and $c_2\neq 0$ by $(AC)$, since $(1,0,0)$ and $(c_1,c_2,0)$ are not anti-collinear, and that the curves $\gamma_0^{\pm}$, parameterized by $r_{\pm}(s)=\mathcal{H}_0^{\pm}(0,s,0)$, are transverse at $q$ by $(T)$.

\begin{figure}[h!]
	\centering
	\includegraphics[width=0.85\linewidth]{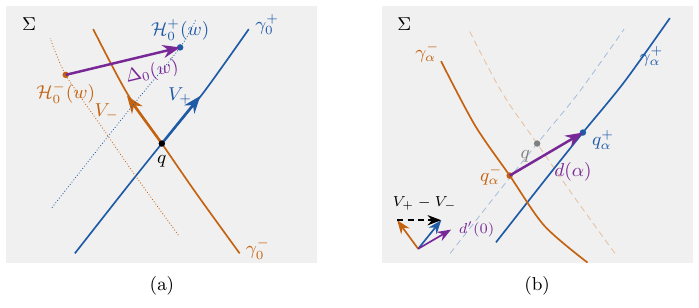}
	\caption{(a) The displacement map $\Delta_0=\overline{\mathcal{H}_0^+}-\overline{\mathcal{H}_0^-}$ near $q$, for $w=(x,y,0)$ with $x>0$. (b) Splitting $d(\ag)=q_\ag^+-q_\ag^-$ of the $\s$-polycycle in a family $Z_\ag\in\mathcal{R}_p^{\infty}(1)$. Condition $(S)$ means that $d'(0)$ and $V_+-V_-$ are linearly independent.}
	\label{deslocamento_fig}
\end{figure}

Notice that, an orbit of $Z$ through $(x,y,0)$ near the origin is a one-loop closed orbit if and only if $\mathcal{H}_0^{+}(x,y,0)=\mathcal{H}_0^{-}(x,y,0)$ and $x>0$. Equivalently, it holds if, and only if $(x,y)$ is a zero of the displacement map
$$\Delta_0(x,y)=\overline{\mathcal{H}_0^{+}}(x,y)-\overline{\mathcal{H}_0^{-}}(x,y)$$
such that $x>0$ (see Figure \ref{deslocamento_fig}(a)).

Now,
$$\Delta_0(x,y)=M_0\left(\begin{array}{c}
x\\
y
\end{array}\right) +\er(|(x,y)|^2),$$
where $$M_0=\begin{pmatrix}
	\dfrac{c_2}{c_1}a_1^-&a_1^+-a_1^-\vspace{0.2cm}\\
\dfrac{c_2}{c_1}a_2^-&a_2^+ -a_2^-
\end{pmatrix}.$$

Notice that $r_{\pm}'(0)=(a_1^{\pm},a_2^{\pm},0)$, which are linearly independent
 since $\gamma_0^+$ and $\gamma_0^-$ are transverse at $q$. Therefore $a_1^-a_2^+-a_1^+a_2^-\neq 0$. Since $c_2\neq 0$, it follows that
$$\det(M_0)=\dfrac{c_2}{c_1}\left(a_1^-a_2^+-a_1^+a_2^-\right)\neq 0.$$

Therefore, in a neighborhood of the origin $\Delta_0(x,y)=(0,0)$ if and only if $x=y=0$, which corresponds to the $\s$-polycycle $\Gamma_0$. It finishes the proof of item $2$.

\subsection{Proof of Theorem \ref{refractivebif_thm}}\label{proof_refbif}

We first prove Proposition \ref{refractivebif_prop} and then we prove Theorem \ref{refractivebif_thm} in Subsection \ref{proof_refgerm}.

In order to prove Proposition \ref{refractivebif_prop}, we construct the displacement map of a family in $\mathcal{R}_p^{\infty}(1)$ and we use the characterization of this map to define the set  $\Xi^1_p$ and prove that it is open and dense in $\mathcal{R}_p^{\infty}(1)$, which allows us to conclude the proof.

\subsubsection{The displacement map of a family in $\mathcal{R}_p^{\infty}(1)$}

Let $Z_{\ag}=(X_{\ag},Y_{\ag})\in\mathcal{R}_p^{\infty}(1)$. Since $X_0$ has a visible fold singularity at $p$, it follows from the structural stability of a vector field at a quadratic contact point that, for $\ag$ sufficiently small, $X_{\ag}$ has a curve of visible fold points $S_{X_{\ag}}$ near $p$ which depends smoothly on $\ag$. Since $Z_{\ag}$ is locally refractive at $p$, we have that $S_{Y_{\ag}}=S_{X_{\ag}}$ near $p$ and this curve is composed by hyperbolic two-fold singularities of $Z_{\ag}$. Let $p_{\ag}$ be a point of this curve depending smoothly on $\ag$ such that $p_0=p$.

Since $X_{\ag}$ is of class $\Cr$ on $\ag$ and the methods used by Vishik in \cite{V} consist mainly on the application of Malgrange's Preparation Theorem, it follows that the change of coordinates given by Theorem \ref{Vishik} is of class $\Cr$ on $\ag$. Hence, as in the proof of Proposition \ref{trans_lemma}, for $\ag$ sufficiently small there exists a coordinate system $(x,y,z)$ around $p_{\ag}$, depending smoothly on $\ag$, such that $x(p_{\ag})=y(p_{\ag})=z(p_{\ag})=0$, $\s$ is given by the plane $z=0$ and
\begin{equation} \label{normalform_alpha}
	Z_{\ag}(x,y,z)=\left\{
	\begin{array}{lcl}
		(1,0,x),  & \textrm{if }z>0, \\
		(C_{1}(x,y,z;\ag),C_{2}(x,y,z;\ag),x+zg(x,y,z;\ag)),  & \textrm{if }z<0,
	\end{array}
	\right.
\end{equation}
where $c_1(\ag)=C_1(0,0,0;\ag)<0$. In this coordinate system the curve of two-fold singularities of $Z_{\ag}$ is given by $x=0$, and the orbits of $Z_{\ag}$ cross $\s$ from $M^-$ to $M^+$ at the points with $x>0$. Also, we consider a coordinate system around $q$ which does not depend on $\ag$ and brings $\s$ into the plane $z=0$, and we extend these local coordinates to a tubular region around $\Gamma_0$, as in Lemma \ref{fundamental}.

From the generality of the constructions in the proofs of Proposition \ref{trans_lemma} and Lemma \ref{fundamental}, which rely only on the normal form \eqref{normalform_alpha}, on the transversality of $X_0$ and $Y_0$ with $\s$ at $q$ and on the Implicit Function Theorem, it follows that the flows of $X_{\ag}$ and $Y_{\ag}$ induce half return maps $\mathcal{H}_{\ag}^{\pm}:\s\rightarrow\s$ which are of class $\Cr$ on $(x,y,\ag)$ and are given by $\mathcal{H}_{\ag}^{\pm}(x,y,0)=\left(\overline{\mathcal{H}_{\ag}^{\pm}}(x,y),0\right)$, with
$$\overline{\mathcal{H}_{\ag}^+}(x,y)= q_{\ag}^++\begin{pmatrix}
	0&\kappa_1^+(\ag)\vspace{0.2cm}\\
0& \kappa_2^+(\ag)
\end{pmatrix}\left(\begin{array}{c}
x\\
y
\end{array}\right) +\er(|(x,y)|^2)$$
and
$$\overline{\mathcal{H}_{\ag}^-}(x,y)=q_{\ag}^-+\begin{pmatrix}
	-\dfrac{c_2(\ag)}{c_1(\ag)}\kappa_1^-(\ag)&\kappa_1^-(\ag)\vspace{0.2cm}\\
-\dfrac{c_2(\ag)}{c_1(\ag)}\kappa_2^-(\ag)& \kappa_2^-(\ag)
\end{pmatrix}\left(\begin{array}{c}
x\\
y
\end{array}\right) +\er(|(x,y)|^2),$$
where $c_2(\ag)=C_2(0,0,0;\ag)$, $\kappa_i^{\pm}$ are smooth functions such that $\kappa_i^{\pm}(0)=a_i^{\pm}$ are the constants given by Lemma \ref{fundamental} for $Z_0$, $i=1,2$, and $q_{\ag}^+$ (resp. $q_{\ag}^-$) is the point where the orbit of $X_{\ag}$ (resp. $Y_{\ag}$) through $p_{\ag}$ reaches $\s$ near $q$. We notice that the form of the first columns of these matrices follows from Lemma \ref{kernel_rem}.

As in the proof of Theorem \ref{refractivess_thm}, an orbit of $Z_{\ag}$ through $(x,y,0)$ near the origin is a one-loop closed orbit if and only if $(x,y)$ is a zero of the displacement map
$$\Delta_{\ag}(x,y)=\overline{\mathcal{H}_{\ag}^{+}}(x,y)-\overline{\mathcal{H}_{\ag}^{-}}(x,y)$$
such that $x>0$. A zero of $\Delta_{\ag}$ with $x=0$ corresponds to a $\s$-polycycle of $Z_{\ag}$ through a two-fold singularity.

Consider the function $d(\ag)=q_{\ag}^+-q_{\ag}^-$, which measures the splitting of the $\s$-polycycle $\Gamma_0$. Since $Z_0\in \mathcal{R}_p^{\infty}(0)$, we have that $q_0^+=q_0^-=q$, thus $d(0)=(0,0)$ and
$$d(\ag)=d'(0)\ag+\er(\ag^2),$$
where $d'(0)=(d_1,d_2)$. Therefore
$$\Delta_{\ag}(x,y)=d'(0)\ag+M_0\left(\begin{array}{c}
x\\
y
\end{array}\right) +\er(|(x,y,\ag)|^2),$$
where $$M_0=\begin{pmatrix}
	\dfrac{c_2}{c_1}a_1^-&a_1^+-a_1^-\vspace{0.2cm}\\
\dfrac{c_2}{c_1}a_2^-&a_2^+ -a_2^-
\end{pmatrix}$$
is the matrix obtained in the proof of Theorem \ref{refractivess_thm}, with $c_i=c_i(0)$, $i=1,2$.

Since $Z_0\in\mathcal{R}_p^{\infty}(0)$, we have seen that
$$\det(M_0)=\dfrac{c_2}{c_1}\left(a_1^-a_2^+-a_1^+a_2^-\right)\neq 0.$$

Applying the Implicit Function Theorem to $\mathcal{D}(x,y,\ag)=\Delta_{\ag}(x,y)$, which satisfies $\mathcal{D}(0,0,0)=(0,0)$ and $\det\left(\dfrac{\partial \mathcal{D}}{\partial (x,y)}(0,0,0)\right)=\det(M_0)\neq 0$, we obtain $\ag_0>0$, a neighborhood $U$ of the origin of $\rn{2}$ and unique smooth functions $x^*,y^*:(-\ag_0,\ag_0)\rightarrow \rn{}$ such that, for $(x,y)\in U$ and $|\ag|<\ag_0$, $\Delta_{\ag}(x,y)=(0,0)$ if and only if $x=x^*(\ag)$ and $y=y^*(\ag)$. Moreover, $(x^*(\ag),y^*(\ag))=-M_0^{-1}d'(0)\ag+\er(\ag^2)$. Computing the first coordinate of $M_0^{-1}d'(0)$,
we obtain that
\begin{equation}\label{xstar_eq}
	x^*(\ag)=K_0\ag+\er(\ag^2),\quad \textrm{where}\quad K_0=-\dfrac{d_1(a_2^+-a_2^-)+d_2(a_1^--a_1^+)}{\det(M_0)}.
\end{equation}

\subsubsection{The set $\Xi^1_p$}

Recall from the proof of Theorem \ref{refractivess_thm} that $V_{\pm}=(a_1^{\pm},a_2^{\pm})$ are the tangent vectors at $q$ of the curves $\gamma_0^{\pm}$ parameterized by $r_{\pm}(s)=\mathcal{H}_0^{\pm}(0,s,0)$. Hence
$$d_1(a_2^+-a_2^-)+d_2(a_1^--a_1^+)=\det\left(d'(0),\ V_+-V_-\right).$$

Let $\Xi^1_p$ be the set of all $Z_{\ag}\in \mathcal{R}_p^{\infty}(1)$ satisfying the following condition:
\begin{enumerate}
	\item [\textbf{(S)}] the vectors $d'(0)$ and $V_+-V_-$ are linearly independent (see Figure \ref{deslocamento_fig}(b)).
\end{enumerate}
We notice that condition $(S)$ does not depend on the coordinate system around $q$ and on the parameterization of the curve of two-fold singularities $\gamma_0$, as long as the same parameterization is used for $\gamma_0^+$ and $\gamma_0^-$. It means that the $\s$-polycycle is broken, at first order, in a direction which is transverse to the relative velocity of the curves $\gamma_0^+$ and $\gamma_0^-$ at $q$.

Now, we prove that $\Xi^1_p$ is open and dense in $\mathcal{R}_p^{\infty}(1)$. From Theorem \ref{refractivess_thm}, the set $\mathcal{R}_p^{\infty}(0)$ is open in $\mathcal{R}_p^{\infty}$. From the continuous dependence of initial conditions and parameters, the vectors $d'(0)$, $V_+$ and $V_-$ depend continuously on the family $Z_{\ag}$. Since $(S)$ is given by the non-vanishing of a determinant, it follows that $\Xi^1_p$ is open in $\mathcal{R}_p^{\infty}(1)$.

Let $Z_{\ag}\in \mathcal{R}_p^{\infty}(1)\setminus \Xi^1_p$ and let $\xi$ be a vector tangent to $\s$ at $q$ such that $\xi$ and $V_+-V_-$ are linearly independent. Notice that $V_+-V_-\neq 0$, since $Z_0$ satisfies $(T)$.

As in Step 2 of the proof of item $1$ of Theorem \ref{refractivess_thm}, using a tubular flow box of $Y_0$ around a point of $\Gamma_0\cap M^-$ near $q$, contained in $M^-$, we construct, for each $\dg$ small, a family $Z_{\ag}^{\dg}=(X_{\ag},Y_{\ag}^{\dg})$ such that $Y_{\ag}^{\dg}=Y_{\ag}$ outside this flow box, $Y_{0}^{\dg}=Y_0$, and the point where the orbit of $Y_{\ag}^{\dg}$ through $p_{\ag}$ reaches $\s$ is given by $q_{\ag}^--\dg\ag\xi+\er(\ag^2)$. In fact, it is enough to add to $Y_{\ag}$ the vector field $(0,\ag\dg\tilde{\xi}\chi'(s))$ in the flow box, where $\tilde{\xi}$ is the vector of the section $s=-1$ which is mapped onto $\xi$ by the derivative of the map induced by $Y_0$ from this section to $\s$.

In this case $Z_{\ag}^{\dg}\in\mathcal{R}_p^{\infty}(1)$, the vectors $V_{\pm}$ are preserved and $d'(0)$ is replaced by $d'(0)+\dg\xi$. Since $d'(0)$ is a multiple of $V_+-V_-$, it follows that $Z_{\ag}^{\dg}$ satisfies $(S)$ for every $\dg\neq0$, and $Z_{\ag}^{\dg}\rightarrow Z_{\ag}$ as $\dg\rightarrow 0$. It proves that $\Xi^1_p$ is dense in $\mathcal{R}_p^{\infty}(1)$.

\subsubsection{Conclusion of the proof}

Let $Z_{\ag}\in\Xi^1_p$. From condition $(S)$ and \eqref{xstar_eq}, we have that $K_0\neq 0$. Hence, reducing $\ag_0$ if necessary, $x^*(\ag)>0$ if, and only if, $K_0\ag>0$. Let $\mathcal{V}_0$ be a cylindrical neighborhood of $\Gamma_0$ such that $\mathcal{V}_0\cap\s$ is contained in $U$ near $p$. We conclude that:
\begin{itemize}
	\item If $K_0\ag>0$, then $(x^*(\ag),y^*(\ag),0)$ is a crossing point and the orbit of $Z_{\ag}$ through it is the unique one-loop closed orbit of $Z_{\ag}$ in $\mathcal{V}_0$, which is a crossing limit cycle.
	\item If $\ag=0$, then $x^*(0)=y^*(0)=0$, corresponding to the $\s$-polycycle $\Gamma_0$.
	\item If $K_0\ag<0$, then $x^*(\ag)<0$ and $Z_{\ag}$ has no one-loop closed orbits in $\mathcal{V}_0$.
\end{itemize}
It finishes the proof of Proposition \ref{refractivebif_prop}.

\begin{remark}
	In the example of Subsection \ref{example1_sec}, with $\ag\neq 0$ fixed and $\bg$ as the bifurcation parameter, we have that $V_+=(a_{11}(\ag,0),a_{21}(\ag,0))$, $V_-=(1,0)$ and $d'(0)=\left(-\frac{4(\ag-2)}{\ag+4},-\frac{6}{\ag+4}\right)$. Thus $\det\left(d'(0), V_+-V_-\right)=-\frac{4}{\ag+4}\neq0$, $\det(M_0)=\frac{2\ag}{\ag+4}$ and $K_0=\frac{2}{\ag}$, which agrees with the computations of Subsection \ref{toymodelsec}.
\end{remark}

\subsubsection{Proof of Theorem \ref{refractivebif_thm}}\label{proof_refgerm}

Throughout this proof, we use the coordinate system $(x,y,z)$ around $p_0$ given by Proposition \ref{trans_lemma} for $Z_0$ and the coordinate system around $q$ used in Lemma \ref{fundamental}, in which $\s$ is given by $z=0$ and $M^+$ by $z>0$. These coordinate systems are fixed, that is, they do not depend on $Z$. In particular, Vishik's normal form is applied only to $Z_0$, which is of class $\Cr$. We identify a point $(x,y,0)\in\s$ with $(x,y)$. Since $\s$, which does not depend on $Z$, is given by $z=0$ and $M^+$ is given by $z>0$ in this coordinate system, we may assume without loss of generality that $f(x,y,z)=z$ near $p_0$. Hence $X_0f(x,y,0)=x$.

\textbf{Step 1: the half return maps of $Z$.} Given $Z=(X,Y)\in\mathfrak{X}^r_{\mathcal{R}}(K)$, we denote by $\varphi_X(w,t)$ and $\varphi_Y(w,t)$ the flows of $X$ and $Y$, which are defined on $K$ regardless of the regions $M^{\pm}$. The map $(Z,w)\mapsto (X(w),Y(w))$ is linear in $Z$ and of class $\mathcal{C}^r$ in $w$, thus it is of class $\mathcal{C}^1$, since $r\geq 1$. From the differentiable dependence of the solutions of ordinary differential equations on parameters, now lying in the Banach space $\mathfrak{X}^r_{\mathcal{R}}(K)$, the maps $(Z,w,t)\mapsto\varphi_X(w,t)$ and $(Z,w,t)\mapsto\varphi_Y(w,t)$ are of class $\mathcal{C}^1$ while the orbits remain in the interior of $K$, which holds for $Z$ near $Z_0$, $w$ near $p_0$ and $t$ near $[T_0^-,T_0^+]$. Since $X_0$ and $Y_0$ are transverse to $\s$ at $q$, the Implicit Function Theorem applied to the equations $\pi_3\circ\varphi_X(w,t)=0$ and $\pi_3\circ\varphi_Y(w,t)=0$ near $(Z_0,p_0,T_0^+)$ and $(Z_0,p_0,T_0^-)$, respectively, provides $\mathcal{C}^1$ functions $\tau^{\pm}(Z,w)$ such that $\tau^{\pm}(Z_0,p_0)=T_0^{\pm}$. We define
$$\mathcal{H}^{+}_Z(w)=\varphi_{X}\left(w,\tau^+(Z,w)\right)\quad\textrm{and}\quad\mathcal{H}^{-}_Z(w)=\varphi_{Y}\left(w,\tau^-(Z,w)\right),$$
which are points of $\s$ near $q$, and we write $\mathcal{H}^{\pm}_Z(x,y,0)=\left(\overline{\mathcal{H}^{\pm}_Z}(x,y),0\right)$. Hence the maps $(Z,x,y)\mapsto\overline{\mathcal{H}^{\pm}_Z}(x,y)$ are of class $\mathcal{C}^1$ in a neighborhood of $(Z_0,0,0)$.

\textbf{Step 2: dynamics of $Z$.} Since $p_0$ is a hyperbolic two-fold singularity of $Z_0$ and $r\geq 2$, reducing the neighborhoods if necessary, we have that $X^2f>0$ and $Y^2f<0$ in a neighborhood of $p_0$, for every $Z$ near $Z_0$. Let $w\in\s$ near $p_0$ such that $Xf(w)\geq 0$. The function $g(t)=f(\varphi_X(w,t))$ satisfies $g(0)=0$, $g'(0)=Xf(w)\geq 0$ and $g''(t)=X^2f(\varphi_X(w,t))>0$ for $t\geq 0$ small, thus $g(t)>0$ for $t>0$ small. Since $f(\varphi_{X_0}(p_0,t))>0$ for $0<t<T_0^+$ and the orbit of $X_0$ through $p_0$ reaches $\s$ transversally at $q$, it follows from the continuous dependence on $(Z,w)$ that the orbit of $X$ through $w$ remains in $M^+$ until it reaches $\s$ at $\mathcal{H}^+_Z(w)$. Analogously, since $Yf(w)=Xf(w)\geq 0$ and $Y^2f<0$ near $p_0$, the orbit of $Y$ through $w$ remains in $M^-$ for negative times until it reaches $\s$ at $\mathcal{H}^-_Z(w)$. Therefore, on the closure $\{Xf\geq 0\}$ of the crossing region $\{Xf>0\}$ of $Z$ near $p_0$, the maps $\mathcal{H}^{\pm}_Z$ are the half return maps of $Z$, and, as in the proof of Theorem \ref{refractivess_thm}, the orbit of $Z$ through a point $w$ with $Xf(w)>0$ is a one-loop closed orbit near $\Gamma_0$ if, and only if, $\mathcal{H}^{+}_Z(w)=\mathcal{H}^{-}_Z(w)$, while a point $w$ with $Xf(w)=0$ satisfying this equality corresponds to a homoclinic-like $\s$-polycycle through the hyperbolic two-fold singularity $w$ of $Z$.

\textbf{Step 3: the function $F_{\mathcal{R}}$.} Consider the map $\Delta_Z(x,y)=\overline{\mathcal{H}^{+}_Z}(x,y)-\overline{\mathcal{H}^{-}_Z}(x,y)$. For $Z=Z_0$ and $x\geq 0$, the maps $\mathcal{H}^{\pm}_{Z_0}$ coincide with the half return maps $\mathcal{H}_0^{\pm}$ of Lemma \ref{fundamental}. Since both are of class $\mathcal{C}^1$ in a neighborhood of the origin, their derivatives coincide at the points of $\{x\geq 0\}$, in particular at the origin. Hence, it follows from the proof of Theorem \ref{refractivess_thm} that $\Delta_{Z_0}(0,0)=(0,0)$ and $\dfrac{\partial}{\partial(x,y)}\Delta_{Z_0}(0,0)=M_0$, which is invertible since $Z_0$ satisfies $(T)$ and $(AC)$. From the Implicit Function Theorem in the Banach space $\mathfrak{X}^r_{\mathcal{R}}(K)$, there exist a neighborhood $\mathcal{U}$ of $Z_0$, a neighborhood $U'$ of the origin and a unique $\mathcal{C}^1$ map $Z\mapsto w^*(Z)=(x^*(Z),y^*(Z))$ such that $w^*(Z_0)=(0,0)$ and, for $Z\in\mathcal{U}$ and $(x,y)\in U'$, $\Delta_Z(x,y)=(0,0)$ if, and only if, $(x,y)=w^*(Z)$. We define
$$F_{\mathcal{R}}(Z)=(Xf)(w^*(Z)),$$
which is of class $\mathcal{C}^1$, since $(Z,w)\mapsto Xf(w)$ is of class $\mathcal{C}^1$. We notice that $w^*(Z)$ is the unique point $w\in U'$ such that $\mathcal{H}^{+}_Z(w)=\mathcal{H}^{-}_Z(w)$, which does not depend on the coordinate systems, thus $F_{\mathcal{R}}$ does not depend on them either. Finally, we take a cylindrical neighborhood $\mathcal{V}_0\subset K$ of $\Gamma_0$ such that $\mathcal{V}_0\cap\s$ is contained in $U'$ near $p_0$.

\textbf{Step 4: proof of item 2.} From Step 2 and the uniqueness of $w^*(Z)$ in $U'$, we conclude that: $F_{\mathcal{R}}(Z)=0$ if, and only if, $w^*(Z)$ is a two-fold singularity of $Z$ and $Z$ has a homoclinic-like $\s$-polycycle through it (conversely, if $Z$ has such a $\s$-polycycle in $\mathcal{V}_0$ through a two-fold singularity $w$ near $p_0$, then $\mathcal{H}^{+}_Z(w)=\mathcal{H}^{-}_Z(w)$, thus $w=w^*(Z)$ and $F_{\mathcal{R}}(Z)=0$).  If $F_{\mathcal{R}}(Z)>0$, then $w^*(Z)$ is a crossing point and the orbit through it is the unique one-loop closed orbit of $Z$ in $\mathcal{V}_0$, which is a crossing limit cycle. If $F_{\mathcal{R}}(Z)<0$, then no point of $\{Xf\geq 0\}\cap U'$ satisfies $\mathcal{H}^{+}_Z(w)=\mathcal{H}^{-}_Z(w)$, thus $Z$ has no one-loop closed orbits in $\mathcal{V}_0$.

\textbf{Step 5: proof of item 1.} Following the proof of the density of $\Xi_p^1$, applied to the constant family $Z_{\ag}\equiv Z_0$, we consider $W=(0,B)$, where $B$ is a $\Cr$ vector field supported in a small neighborhood of a point of $\Gamma_0\cap M^-$ near $q$, which does not intersect $\s$, chosen in such a way that the family $Z_0+\ag W$ satisfies condition $(S)$. Then $Z_0+\ag W\in\mathfrak{X}^r_{\mathcal{R}}(K)\cap\mathcal{R}_p^{\infty}(1)$ and $Z_0+\ag W=Z_0$ near $p_0$. Hence, in the proof of Proposition \ref{refractivebif_prop}, we may take $p_{\ag}=p_0$ and the fixed coordinate system above, and the half return maps $\mathcal{H}^{\pm}_{\ag}$ obtained there, which are also induced by the flows of the vector fields, coincide with $\mathcal{H}^{\pm}_{Z_0+\ag W}$ for $x\geq 0$. As in Step 3, the derivatives of the corresponding displacement maps with respect to $(x,y,\ag)$ coincide at the origin, and the implicit differentiation of $\Delta=0$ shows that $w^*(Z_0+\ag W)$ and the zero $(x^*(\ag),y^*(\ag))$ of Proposition \ref{refractivebif_prop} have the same derivative at $\ag=0$. Since $Z_0+\ag W$ has the same vector field $X_0$ and $X_0f(x,y,0)=x$ near $p_0$, we have that $F_{\mathcal{R}}(Z_0+\ag W)$ is the first coordinate of $w^*(Z_0+\ag W)$, and it follows from \eqref{xstar_eq} that
$$DF_{\mathcal{R}}(Z_0)W=\dfrac{d}{d\ag}F_{\mathcal{R}}(Z_0+\ag W)\Big|_{\ag=0}=K_0\neq 0,$$
since $K_0\neq 0$ by condition $(S)$. Therefore $DF_{\mathcal{R}}(Z_0)\neq 0$ and, from the Implicit Function Theorem, $\Xi^1_{\mathcal{R}}=F_{\mathcal{R}}^{-1}(0)$ is a codimension one submanifold of $\mathcal{U}$, which is locally the graph of a $\mathcal{C}^1$ function defined on $\ker DF_{\mathcal{R}}(Z_0)$ in the direction of $W$.

Since $W$ is of class $\Cr$ and the inclusion of the space of $\Cr$ pairs into $\mathfrak{X}^r_{\mathcal{R}}(K)$ is continuous, the intersection of $\Xi^1_{\mathcal{R}}$ with the space of $\Cr$ pairs is the graph of the same function restricted to the $\Cr$ elements of $\ker DF_{\mathcal{R}}(Z_0)$, thus it is a codimension one submanifold of such space.

Moreover, if $Z_{\ag}\in\mathcal{R}_p^{\infty}(1)$ is contained in $\mathcal{U}$, the same argument in the coordinate systems of the proof of Proposition \ref{refractivebif_prop}, which depend smoothly on $\ag$ and coincide with the fixed coordinate system for $\ag=0$, shows that $\frac{d}{d\ag}F_{\mathcal{R}}(Z_{\ag})\big|_{\ag=0}=K_0$. 
Hence $Z_{\ag}$ satisfies condition $(S)$ if, and only if, it is transverse to $\Xi^1_{\mathcal{R}}$ at $Z_0$, which means that $\Xi_p^1$ is composed by the families which are transverse to $\Xi^1_{\mathcal{R}}$ at $Z_0$.

\subsection{Proof of Theorem \ref{notAC_thm}}\label{proof_notAC}

In order to prove Theorem \ref{notAC_thm}, we construct the first return map through the construction of a transition map near the two-fold singularity. Thus, we analyze the regularity of such transition map to prove item $1$ and with an additional hypothesis we prove that these transition map can be written as the restriction of a diffeomorphism to prove item $2$.

\subsubsection{Construction of the first return map}

Let $Z_0=(X_0,Y_0)\in\mathcal{R}_p^{\infty}$ and consider the coordinate system $(x,y,z)$ given by Proposition \ref{trans_lemma} and Lemma \ref{fundamental}. In this coordinate system $X_0(0,0,0)=(1,0,0)$ and $Y_0(0,0,0)=(c_1,c_2,0)$, with $c_1<0$. Hence $X_0(p)$ and $Y_0(p)$ are anti-collinear if, and only if, $c_2=0$.

Let $\e>0$ be sufficiently small and consider the maps $\Pi_0^{\pm}:\s\rightarrow\s_{\e}$ given by Proposition \ref{trans_lemma}, where $\s_{\e}$ is the plane $x=\e$. We identify $\s_{\e}$ with the $(v,w)$-plane through $(\e,v,w)\mapsto (v,w)$. Recall that the orbit of $Z_0$ through $(x,y,0)$ crosses $\s$ from $M^-$ to $M^+$ when $x>0$, and consider the points
$$l_{\e}^+=\Pi_0^+(0,0,0)=\left(\e,0,\frac{\e^2}{2}\right)\in M^+\quad\textrm{and}\quad l_{\e}^-=\Pi_0^-(0,0,0)\in M^-,$$
which belong to $\Gamma_0$.

From the proof of Lemma \ref{fundamental}, the flow of $Y_0$ induces a germ of diffeomorphism $\mathcal{D}^-:(\s_{\e},l_\e^-)\rightarrow(\s,q_-)$. Analogously, since $X_0$ is transverse to $\s_{\e}$ at $l_{\e}^+$ and to $\s$ at $q_+$, the flow of $X_0$ induces a germ of diffeomorphism $\mathcal{D}^+:(\s_{\e},l_\e^+)\rightarrow(\s,q_+)$. Since $Z_0\in \mathcal{R}_p^{\infty}$, we have that $q_+=q_-$, thus
$$\Theta=(\mathcal{D}^-)^{-1}\circ\mathcal{D}^+:(\s_{\e},l_\e^+)\rightarrow(\s_{\e},l_\e^-)$$
is a germ of $\Cr$ diffeomorphism induced by crossing orbits of $Z_0$.

Let $U_0$ be a small neighborhood of the origin in $\s$, consider $U_0^+=\{(x,y,0)\in U_0;\ x\geq 0\}$ and let
$$W=\Pi_0^-(U_0^+)\subset \s_{\e}.$$
From item $4$ of Proposition \ref{trans_lemma}, each point of $W$ is connected to a point of $U_0^+$ through an orbit of $Y_0$ contained in $M^-$, and two different points of $U_0^+$ can not be connected by such an orbit. It means that $\Pi_0^-|_{U_0^+}$ is injective and, since $U_0^+$ can be taken compact, it is a homeomorphism onto $W$. The same holds for $\Pi_0^+|_{U_0^+}$. Therefore, the transition map of $Z_0$ at $p$
$$T=\Pi_0^+\circ\left(\Pi_0^-|_{U_0^+}\right)^{-1}:W\rightarrow \s_{\e}$$
is a homeomorphism onto its image, it is induced by crossing orbits of $Z_0$ and $T(l_{\e}^-)=l_{\e}^+$. Notice that $\partial W$ contains the curve $\Pi_0^-(\{(0,y,0)\})$, which is the image of the curve of two-fold singularities through the flow of $Y_0$, thus $l_{\e}^-\in\partial W$.

We conclude that
$$P=\Theta\circ T:W\rightarrow\s_{\e}$$
is a first return map of $Z_0$ defined in $W$, which is a homeomorphism onto its image and satisfies $P(l_{\e}^-)=l_{\e}^-$. We take $\widetilde{\s}$ as a neighborhood of $l_{\e}^-$ in $\s_{\e}$ and $p_0=l_{\e}^-$. Notice that this construction does not depend on the anti-collinearity of $X_0(p)$ and $Y_0(p)$. Since $\Theta$ is a diffeomorphism, the regularity of $P$ is given by the regularity of the transition map $T$.

\subsubsection{Proof of item $1$: Regularity of the transition map}

From Proposition \ref{trans_lemma}, we have that $\Pi_0^+(x,y,0)=\left(\e,y,\frac{\e^2-x^2}{2}\right)$ and $\Pi_0^-(x,y,0)=(\e,\Pi_{02}^-(x,y),\Pi_{03}^-(x,y))$, where
$$\begin{array}{lcl}
	\Pi_{02}^-(x,y)&=&l_{2}^-(\e)+\nu_{11}(\e)x+\nu_{12}(\e)y+\eta(\e)x^2+\er(|(xy,y^2,x^3)|),\vspace{0.2cm}\\
	\Pi_{03}^-(x,y)&=&l_{3}^-(\e)+\nu_{21}(\e)x+\nu_{22}(\e)y+ \nu_{23}(\e)x^2+\er(|(xy,y^2,x^3)|),
\end{array}$$
for some constant $\eta(\e)$. From Lemma \ref{kernel_rem}, we have that $c_1\nu_{11}(\e)+c_2\nu_{12}(\e)=0$ and $c_1\nu_{21}(\e)+c_2\nu_{22}(\e)=0$.

Assume that $c_2\neq 0$. In this case $\nu_{11}(\e)=-\frac{c_2}{c_1}\nu_{12}(\e)=-\frac{c_2}{c_1}(1+\er(\e))\neq 0$ for $\e$ small.

Notice that the point $(\e,v,w)$ near $l_{\e}^-$ belongs to $W$, if and only if, the point $(x,y,0)=(\Pi_0^-|_{U_0^+})^{-1}(\e,v,w)$ satisfies $x\geq 0$ and
\begin{equation}\label{eqv}
	v=\Pi_{02}^-(x,y)=l_{2}^-(\e)+\nu_{11}(\e)x+\nu_{12}(\e)y+\er(|(x,y)|^2)
\end{equation}
and
\begin{equation}\label{eqw}
	w=\Pi_{03}^-(x,y)=l_{3}^-(\e)+\nu_{21}(\e)x+\nu_{22}(\e)y+ \nu_{23}(\e)x^2+a(\e)xy+b(\e)y^2+\er(|(x,y)|^3).
\end{equation}

We notice that $a(\e)=\er(\e)$ and $b(\e)=\er(\e)$. In fact, in the proof of Proposition \ref{trans_lemma}, for $\e=0$, the flying time satisfies  $T_*(x,y,0)=x\tau(x,y)$ with $\tau(0,0)=-\frac{1}{c_1}$. Since $\pi_3\circ\varphi_{Y_0}((x,y,0),t)=tx+t^2h(x,y,t)$ with $h(0,0,0)=\frac{c_1}{2}$, we obtain that $\Pi_{03}^-(x,y)=x^2k(x,y)$ for $\e=0$, where $k(0,0)=-\frac{1}{2c_1}$. Hence the coefficients of $xy$ and $y^2$ vanish at $\e=0$, and the claim follows from the smooth dependence on $\e$.

Consider $G(x,y,v)=\Pi_{02}^-(x,y)-v$. Since $G(0,0,l_2^-(\e))=0$ and $\dfrac{\partial G}{\partial y}(0,0,l_2^-(\e))=\nu_{12}(\e)\neq 0$, it follows from the Implicit Function Theorem that there exists a unique $\Cr$ function $y=\mathcal{Y}(x,v)$, defined for $(x,v)$ near $(0,l_2^-(\e))$, such that \eqref{eqv} holds if and only if $y=\mathcal{Y}(x,v)$. Moreover, $\mathcal{Y}(0,l_2^-(\e))=0$ and
$$\dfrac{\partial \mathcal{Y}}{\partial x}(0,l_2^-(\e))=-\dfrac{\nu_{11}(\e)}{\nu_{12}(\e)}=\dfrac{c_2}{c_1},$$
which means that
\begin{equation}\label{Yexp}
	\mathcal{Y}(x,l_2^-(\e))=\dfrac{c_2}{c_1}x+\er(x^2).
\end{equation}

Now, replacing $y=\mathcal{Y}(x,v)$ in \eqref{eqw}, we obtain that $w=\Omega(x,v)$, where $\Omega(x,v)=\Pi_{03}^-(x,\mathcal{Y}(x,v))$ is a $\Cr$ function. Using \eqref{Yexp} and the relation $c_1\nu_{21}(\e)+c_2\nu_{22}(\e)=0$, we have that
$$\Omega(x,l_2^-(\e))=l_3^-(\e)+\left(\nu_{21}(\e)+\dfrac{c_2}{c_1}\nu_{22}(\e)\right)x+\mu(\e)x^2+\er(x^3)=l_3^-(\e)+\mu(\e)x^2+\er(x^3),$$
where
$$\mu(\e)=\nu_{23}(\e)+\er(\e)=-\dfrac{1}{2c_1}+\er(\e)>0,$$
for $\e$ sufficiently small, since $\nu_{22}(\e)$, $a(\e)$ and $b(\e)$ are $\er(\e)$.

It means that the points $(\e,l_2^-(\e),w_x)$, with $w_x=\Omega(x,l_2^-(\e))$ and $x\geq 0$ small, belong to $W$ and satisfy
$$\dfrac{w_x-l_3^-(\e)}{\mu(\e)}=x^2\left(1+\er(x)\right).$$
Hence $s=\sqrt{\dfrac{w_x-l_3^-(\e)}{\mu(\e)}}$ is given by $s=x\,m(x)$, where $m$ is a $\Cr$ function with $m(0)=1$. Applying the Implicit Function Theorem to $s-x\,m(x)=0$, we obtain that $x=\xi(s)$, where $\xi$ is a $\Cr$ function such that $\xi(0)=0$ and $\xi'(0)=1$.

Now, we use these expressions to compute $T$ along the segment $v=l_2^-(\e)$. Since $\mu(\e)>0$, the function $x\mapsto\Omega(x,l_2^-(\e))$ is strictly increasing for $x\geq 0$ small. Therefore, for each $w\geq l_3^-(\e)$ sufficiently near $l_3^-(\e)$, there exists a unique $x\geq 0$ small such that $\Omega(x,l_2^-(\e))=w$, which is given by
$$x=\xi(s),\quad \textrm{where}\quad s=\sqrt{\dfrac{w-l_3^-(\e)}{\mu(\e)}}.$$
From the construction of $\mathcal{Y}$ and $\Omega$, the point $(x,y,0)$ with $x=\xi(s)$ and $y=\mathcal{Y}(\xi(s),l_2^-(\e))$ satisfies \eqref{eqv} and \eqref{eqw} for $v=l_2^-(\e)$. It means that $(\e,l_2^-(\e),w)\in W$ and
$$\left(\Pi_0^-|_{U_0^+}\right)^{-1}(\e,l_2^-(\e),w)=\left(\xi(s),\mathcal{Y}(\xi(s),l_2^-(\e)),0\right).$$

Since $T=\Pi_0^+\circ\left(\Pi_0^-|_{U_0^+}\right)^{-1}$ and $\Pi_0^+(x,y,0)=\left(\e,y,\frac{\e^2-x^2}{2}\right)$, the second coordinate $T_2$ of $T$ is given by
$$T_2(\e,l_2^-(\e),w)=\mathcal{Y}(\xi(s),l_2^-(\e)).$$
In particular, $T_2(l_{\e}^-)=\mathcal{Y}(0,l_2^-(\e))=0$, since $w=l_3^-(\e)$ corresponds to $s=0$.

Using \eqref{Yexp} and $\xi(s)=s+\er(s^2)$, we have that
$$\mathcal{Y}(\xi(s),l_2^-(\e))=\dfrac{c_2}{c_1}\xi(s)+\er(\xi(s)^2)=\dfrac{c_2}{c_1}s+\er(s^2).$$
Since $s^2=\dfrac{w-l_3^-(\e)}{\mu(\e)}$, we conclude that, for $w>l_3^-(\e)$ sufficiently near $l_3^-(\e)$,
$$T_2(\e,l_2^-(\e),w)-T_2(l_{\e}^-)=\dfrac{c_2}{c_1}\sqrt{\dfrac{w-l_3^-(\e)}{\mu(\e)}}+\er(|w-l_3^-(\e)|).$$
Therefore
$$\dfrac{\left|T_2(\e,l_2^-(\e),w)-T_2(l_{\e}^-)\right|}{|w-l_3^-(\e)|}=\dfrac{|c_2|}{|c_1|\sqrt{\mu(\e)}}\dfrac{1}{\sqrt{w-l_3^-(\e)}}+\er(1),$$
and since $c_2\neq 0$, this quotient goes to $+\infty$ when $w\rightarrow l_3^-(\e)^+$.

Hence $T$ is not differentiable (and it is not even Lipschitz) at $l_{\e}^-$, as we have seen in the example of Subsection \ref{example1_sec} for $\ag\neq 0$.

Now, assume that $X_0(p)$ and $Y_0(p)$ are anti-collinear. In this case $c_2=0$, which means that $\nu_{11}(\e)=\nu_{21}(\e)=0$ (Lemma \ref{kernel_rem}). Consider
$$L_{\e}=\left(\begin{array}{cc}
	\nu_{12}(\e) & \eta(\e)\\
	\nu_{22}(\e) & \nu_{23}(\e)
\end{array}\right),$$
and notice that $\det(L_{\e})=-\dfrac{1}{2c_1}+\er(\e)\neq 0$ for $\e$ sufficiently small, since $\nu_{12}(\e)=1+\er(\e)$, $\nu_{22}(\e)=\er(\e^2)$ and $\nu_{23}(\e)=-\frac{1}{2c_1}+\er(\e)$. If $(\e,v,w)=\Pi_0^-(x,y,0)$ with $x\geq 0$ and $\mathbf{u}=(v-l_2^-(\e),w-l_3^-(\e))$, then
$$\mathbf{u}=L_{\e}\left(\begin{array}{c}
	y\\
	x^2
\end{array}\right)+R_{\e}(x,y),$$
where $R_{\e}(x,y)=\er(|(xy,y^2,x^3)|)$. Now, $|xy|\leq|x|(|y|+x^2)$, $y^2\leq|y|(|y|+x^2)$, $|x|^3\leq|x|(|y|+x^2)$, which means that $$R_{\e}(x,y)\leq C(2|x|+|y|)(|y|+x^2),$$
for some constant $C$ independent of $\e,x,y$.

Hence,

$$|y|+x^2\leq C_1|L_{\e}^{-1}\left(\mathbf{u}-R_{\e}(x,y)\right)|\leq C_2|\mathbf{u}|+C_3(2|x|+|y|)(|y|+x^2).$$

When $\mathbf{u}\rightarrow 0$, from continuity, we have that $(x,y)\rightarrow 0$, thus we can choose $x,y$ sufficiently small such that:
$$|y|+x^2\leq C_2|\mathbf{u}|+\dfrac{1}{2}(|y|+x^2),$$
which means that $|y|+x^2=\er(|\mathbf{u}|)$. Thus $|x|=\er(|\mathbf{u}|^{1/2})$ and $|(xy,y^2,x^3)|=\er(|\mathbf{u}|^{3/2})$. Therefore
$$\left(\begin{array}{c}
	y\\
	x^2
\end{array}\right)=L_{\e}^{-1}\mathbf{u}+\er(|\mathbf{u}|^{3/2}),$$
and since $T(\e,v,w)=\left(\e,y,\frac{\e^2-x^2}{2}\right)$, we obtain that
$$T(v,w)=\left(\begin{array}{c}
	0\\
	\frac{\e^2}{2}
\end{array}\right)+\left(\begin{array}{cc}
	1 & 0\\
	0 & -\frac{1}{2}
\end{array}\right)\left(\begin{array}{c}
	y\\
	x^2
\end{array}\right)$$
which gives us
$$T(v,w)=\left(\begin{array}{c}
	0\\
	\frac{\e^2}{2}
\end{array}\right)+\left(\begin{array}{cc}
	1 & 0\\
	0 & -\frac{1}{2}
\end{array}\right)L_{\e}^{-1}\left(\begin{array}{c}
	v-l_2^-(\e)\\
	w-l_3^-(\e)
\end{array}\right)+\er\left(|(v-l_2^-(\e),w-l_3^-(\e))|^{3/2}\right).$$

We conclude that, when $X_0(p)$ and $Y_0(p)$ are anti-collinear, the transition map $T$ is differentiable at $l_{\e}^-$ and its derivative at this point is an invertible matrix. Consequently, $P=\Theta\circ T$ is differentiable at $p_0=l_{\e}^-$ and $DP(p_0)=D\Theta(l_{\e}^+)DT(l_{\e}^-)$ is invertible.

\subsubsection{Proof of item $2$: The first return map as the restriction of a diffeomorphism}

Recall that $X_0$ and $Y_0$ are smooth vector fields defined in a neighborhood of $p$ in $M$. In the coordinate system of Proposition \ref{trans_lemma}, the flow of $X_0$ is given by
$$\varphi_{X_0}((x,y,0),t)=\left(x+t,y, tx+\dfrac{t^2}{2}\right),$$
and its third coordinate vanishes only for $t=0$ and $t=-2x$. It means that the orbit of $X_0$ through $(x,y,0)$ intersects $\s$ exactly at the points $(x,y,0)$ and $(-x,y,0)$. Hence the fold of $X_0$ induces the involution $\mathcal{I}_{X_0}(x,y)=(-x,y)$ in $\s$, whose set of fixed points is the curve of two-fold singularities $x=0$. We notice that, for $x>0$, the segment of orbit connecting these two points is contained in $M^-$, thus it is not a trajectory of $Z_0$.

Analogously, the orbit of $Y_0$ through $(x,y,0)$ intersects $\s$ at another point $\mathcal{I}_{Y_0}(x,y)$ near the origin, where
$$\mathcal{I}_{Y_0}(x,y)=\left(-x,y-2\dfrac{c_2}{c_1}x\right)+\er(|(x,y)|^2).$$

Since we are assuming that the involutions of $\s$ induced by the folds of $X_0$ and $Y_0$ at the curve of two-fold singularities coincide, we have that the following property holds:
\begin{enumerate}
	\item [\textbf{(R)}] for $(x,y)$ sufficiently small, the orbit of $Y_0$ through $(x,y,0)$ reaches $\s$ again at the point $(-x,y,0)$.
\end{enumerate}

Notice that condition $(R)$ implies that $c_2=0$ and $\mathcal{I}_{X_0}(x,y)=\mathcal{I}_{Y_0}(x,y)=(-x,y)$

Under this hypothesis on $Z_0$ and since $\Pi_0^-$ is defined in a neighborhood of the origin and it is constant along the orbits of $Y_0$, we obtain that $\Pi_0^-(-x,y,0)=\Pi_0^-(x,y,0)$. It means that $\Pi_{02}^-$ and $\Pi_{03}^-$ are even functions of $x$, hence there exists a $\Cr$ map $\Phi^-$ defined in a neighborhood of the origin of $\rn{2}$ such that
$$(\Pi_{02}^-(x,y),\Pi_{03}^-(x,y))=\Phi^-(y,x^2).$$
Moreover, $D\Phi^-(0,0)=L_{\e}$ is invertible, which means that $\Phi^-$ is a local diffeomorphism at the origin. Analogously, $\Pi_0^+(x,y,0)=(\e,\Phi^+(y,x^2))$, where $\Phi^+(y,s)=\left(y,\frac{\e^2-s}{2}\right)$. Therefore
$$T=\Phi^+\circ(\Phi^-)^{-1}\big|_{W},$$
which means that $T$ is the restriction of a $\Cr$ diffeomorphism defined in a neighborhood of $l_{\e}^-$ in $\s_{\e}$. Hence $P=\Theta\circ T$ is the restriction of a diffeomorphism defined in a neighborhood of $p_0$ in $\widetilde{\s}$, which finishes the proof.

\begin{remark}\label{counter_rem}
We notice that condition $(R)$ can not be removed. In fact, if $X_0(x,y,z)=(1,0,x)$ and $Y_0(x,y,z)=(-1,\kappa y, x)$ near the origin, with $\kappa\neq 0$, then $Z_0=(X_0,Y_0)$ is locally refractive, the origin is a hyperbolic two-fold singularity and $X_0(0,0,0)$ and $Y_0(0,0,0)$ are anti-collinear. In this case, $\Pi_0^-(x,y,0)=\left(\e,ye^{\kappa(x-\e)},\frac{x^2-\e^2}{2}\right)$ and the transition map is given by
	$$T(\e,v,w)=\left(\e,ve^{-\kappa\left(\sqrt{\e^2+2w}-\e\right)},-w\right).$$
	Notice that $T$ is differentiable at $l_{\e}^-=\left(\e,0,-\frac{\e^2}{2}\right)$, nevertheless $\frac{\partial T}{\partial w}$ is unbounded near the points $\left(\e,v,-\frac{\e^2}{2}\right)$ with $v\neq 0$. It means that $T$ (and consequently $P$) is not the restriction of a diffeomorphism defined in a neighborhood of $l_{\e}^-$. We notice that $X_0$ and $Y_0$ are anti-collinear only at the origin and not along the curve of two-fold singularities.
\end{remark}

\begin{remark}
	If $Z_0$ is locally $\varphi$-weakly reversible at $p$ and $\textrm{Fix}(\varphi)=\s$ near $p$, then condition $(R)$ is satisfied in any coordinate system for which the involution induced by the fold of $X_0$ is given by $(x,y)\mapsto(-x,y)$. In fact, if an orbit of $X_0$ connects two points $q_1,q_2\in\s$, then its image through $\varphi$ is an orbit of $Y_0$ connecting $\varphi(q_1)=q_1$ and $\varphi(q_2)=q_2$. In this case, the transition map coincides with the restriction of $\varphi$, as we shall see in Section \ref{proof_revss}.
\end{remark}

\subsection{Proof of Theorem \ref{revss_thm}}\label{proof_revss}

In order to prove Theorem \ref{revss_thm}, we construct the first return map using the $\varphi$-weakly reversibility condition and then we prove items $1$ and $2$.

\subsubsection{The first return map of $Z_0\in\mathcal{W}_p^{\infty}$}\label{returnrev_sec}

Let $Z_0=(X_0,Y_0)\in\mathcal{W}_p^{\infty}$. Without loss of generality, we assume that $p=(0,0,0)$ and that $f$ is locally given by $f(x,y,z)=z$ at $p$. Since $\textrm{Fix}(\varphi)$ is a $2$-dimensional manifold contained in $\s$, it follows that $\textrm{Fix}(\varphi)=\s$ in a neighborhood of $p$.

\begin{claim}\label{claim_phi}
	 In this coordinate system, $\varphi$ is given by
	\begin{equation}\label{phi_exp}
		\varphi(x,y,z)=(x+zR_1(x,y,z),y+zR_2(x,y,z),-z+zM(x,y)+z^2R_3(x,y,z)),
	\end{equation}
where $R_i$ is a $\Cr$ function, $i=1,2,3$, and $M(x,y)=\er(|(x,y)|)$.
\end{claim}
\begin{proof}
	In fact, since $\textrm{Fix}(\varphi)=\{(x,y,0),\ x,y \textrm{ small}\}$, it follows that $\varphi(x,y,0)=(x,y,0)$. Now, expanding $\varphi(x,y,z)$ around $z=0$, we have that
	$$\varphi(x,y,z)=(x,y,0)+\dfrac{\partial \varphi}{\partial z}(x,y,0)z+\er(z^2).$$

	Now, $$\dfrac{\partial \varphi}{\partial z}(x,y,0)=(a_1,a_2,a_3)+\er(|(x,y)|),$$
	which means that
	$$\varphi(x,y,z)=(x+zR_1(x,y,z),y+zR_2(x,y,z),a_3z+ zM(x,y)+z^2R_3(x,y,z)),$$
where $M(x,y)=\er(|(x,y)|)$.

	Since $\varphi^2=\textrm{Id}$, it follows that
	$$\pi_3\circ\varphi (\varphi(x,y,z))=z,$$
	which is equivalent to
	$$a_3^2z+z\er(|(x,y)|)+z^2\er(|(x,y,z)|)=z.$$
	Differentiating the equation above with respect to $z$ and evaluating it at $0$, we obtain that $a_3^2=1$. Since $\varphi(U\cap M^+)=U\cap M^{-}$, it follows that $a_3=-1$, which finishes the proof of the claim.
\end{proof}

Since $p$ is a two-fold singularity, it follows that $X_0(p)=(x_1,x_2,0)$ and $Y_0(p)=(y_1,y_2,0)$. Using that $Y_0(\varphi(q))=-D\varphi(q)X_0(q)$, for every $q\in\s$ near $p$, we obtain from \eqref{phi_exp} that
$$Y_0(p)=-\begin{pmatrix}
	1&0&a_1\\
	0&1&a_2\\
	0&0&-1
\end{pmatrix}\begin{pmatrix}
x_1\\
x_2\\
0
\end{pmatrix}=-\begin{pmatrix}
x_1\\
x_2\\
0
\end{pmatrix},$$
which means that $Y_0(p)=-X_0(p)$, and the vector fields $X_0$ and $Y_0$ are anti-collinear at $p$. Moreover, if $q=(q_1,q_2,0)\in\s$, then
$$Y_0f(q)=-D\varphi(q)X_0(q)\cdot (0,0,1)=-\nabla \varphi_3(q)\cdot X_0(q).$$
We notice that $\nabla\varphi_3(q_1,q_2,0)=(0,0,-1+M(q_1,q_2))$, which allows to obtain:
$$Y_0f(q)=(1-M(q_1,q_2))X_{0,3}(q),$$
where $X_{0}(q)=(X_{0,1}(q),X_{0,2}(q),X_{0,3}(q))$.

Since $X_0f(q)=X_{0,3}(q)$ and $M(q_1,q_2)=\er(|q|)$, it follows that $X_0f(q)=0$ if, and only if, $Y_0f(q)=0$. Therefore, since $p$ is a two-fold singularity,  the tangency curves $S_{X_0}$ and $S_{Y_0}$ coincide. Moreover,
$$X_0f(q)Y_0f(q)=(X_{0,3}(q))^2(1+\er(|q|)),$$
implies that, for $q$ sufficiently small, $X_0f(q)Y_0f(q)\geq 0$ and either $q\in\s^c$ or $q\in S_{X_0}=S_{Y_0}:=S_0$. Thus $S_0$ splits a neighborhood $V\subset\s$ of $p$ into two subsets $\s^{c}_+$ and $\s^c_-$, where the orbits passing through $\s^c_+$ cross $\s$ from $M^-$ to $M^+$ and the orbits passing through $\s^c_-$ cross $\s$ from $M^+$ to $M^-$.

Consider the sections $\s_{\e}=f^{-1}(\e)$ and $\s_{-\e}=\varphi(\s_\e)$, for $\e>0$ sufficiently small. Based on the local description around a fold singularity provided by Theorem \ref{Vishik}, one can see that the flow of $X_0$ carries $S_0$ onto a curve $S_{0,\e}$ in $\s_\e$ and each orbit through $q\in\overline{\s^c_+}$ reaches $\s_\e$ transversally at a point $T_+(q)$. It gives rise to a map $$T_+:\overline{\s^c_+}\rightarrow \s_\e,$$
which is a homeomorphism onto its image.

\begin{figure}[h!]
	\centering
	\includegraphics[width=0.7\linewidth]{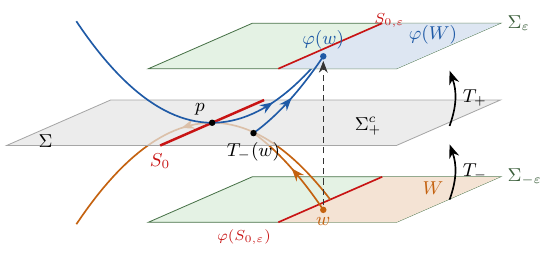}
	\caption{Transition map $T_0=T_+\circ T_-$ of a locally $\varphi$-weakly reversible piecewise smooth vector field at a hyperbolic two-fold singularity $p$.}
\label{transmapfig}
\end{figure}

Now, from the $\varphi$-weakly reversibility of $Z_0$, we have that $\varphi(S_{0,\e})$ is a curve in $\s_{-\e}$ such that the orbit of $Y_0$ through a point of $\varphi(S_{0,\e})$ reaches $S_0$, and if $w$ is a point of $W=\varphi(T_+(\overline{\s^c_+}))$, then the orbit of $Y_0$ through $w$ reaches $\overline{\s^c_+}$, and we can construct a map $T_-:W\rightarrow \s$ induced by the orbits of $Y_0$ given by $T_-(\varphi(w))=(T_+)^{-1}(w)$, for $w\in T_+(\overline{\s^c_+})$ (see Figure \ref{transmapfig}). Thus, we have that $T_0=T_+\circ T_-: W\rightarrow \varphi(W) $ is a map induced by the orbits of $Z_0$ given by $T_0(\varphi(w))=w$, or equivalently,
$$T_0=\varphi^{-1}|_{W}=\varphi|_{W}.$$
We refer $T_0$ as the transition map of $Z_0$ around $p$. Notice that $T_0$ is the restriction of a diffeomorphism and that $\partial W=\varphi(S_{0,\e})$ near $\varphi(T_+(p))$.

Since $Z_0$ has a $\s$-polycycle $\Gamma_0$ passing through $p=(0,0,0)$, we have that there exists a crossing orbit of $Z_0$ which begins at the point $p_+=T_+(p)$ and finishes at the point $p_-=\varphi(p_+)$. It allows us to construct a germ of diffeomorphism $D_0:(\s_\e,p_+)\rightarrow(\s_{-\e},p_-)$, induced by the flows of $X_0$ and $Y_0$,  such that each point $w$ of $\s_\e$ near $p_+$ is connected to the point $D_0(w)\in\s_{-\e}$ near $p_-$ through a crossing orbit of $Z_0$.

Therefore, we can construct a first return map $P_0:W\subset\s_{-\e}\rightarrow\s_{-\e}$  which is the restriction of the diffeomorphism $\Pi_0:\s_{-\e}\rightarrow \s_{-\e}$ given by $$\Pi_0(w)=D_0(\varphi(w)),$$
which satisfies $\Pi_0(p_-)=p_-$. We take $\widetilde{\s}=\s_{-\e}$ and $p_0=p_-\in\partial W$.

\begin{remark}
	Notice that, if $\varphi(x,y,z)=(x,y,-z)$, then $\Pi_0(x,y,-\e)=D_0(x,y,\e)$. It means that the whole dynamics around $\Gamma_0$ is controlled by the global properties of $Z_0$. So, depending on $D_0$, we may have surfaces foliated by polycycles, or even, a neighborhood of $p$ where every orbit is either a polycycle or a crossing limit cycle, as it happens in the example of Subsection \ref{example1_sec} for $\ag=\bg=0$.
\end{remark}

\subsubsection{Proof of item $2$}

Let $Z_0\in\mathcal{W}_p^{\infty}(0)$. An orbit of $Z_0$ through a point $w\in\s_{-\e}$ near $p_0$ is a one-loop closed orbit if, and only if, $w\in W$ and $P_0(w)=w$. Since $p_0$ is a hyperbolic fixed point of the diffeomorphism $\Pi_0$, we have that $1$ is not an eigenvalue of $D\Pi_0(p_0)$. From the Inverse Function Theorem applied to $w\mapsto\Pi_0(w)-w$, there exists a neighborhood $U$ of $p_0$ in $\s_{-\e}$ such that $p_0$ is the unique fixed point of $\Pi_0$ in $U$. Since $P_0=\Pi_0|_{W}$, it is sufficient to take any cylindrical neighborhood $\mathcal{V}_0$ of $\Gamma_0$ such that $\mathcal{V}_0\cap \s_{-\e}=U$. It finishes the proof of item $2$.

\subsubsection{Proof of item $1$}

Let $Z_0\in\mathcal{W}_p^{\infty}(0)$. From the continuous dependence of initial conditions and parameters, if $Z\in \mathcal{W}_p^{\infty}$ is sufficiently near $Z_0$, then the $\s$-polycycle $\Gamma_Z$ of $Z$ is near $\Gamma_0$, the corresponding diffeomorphism $\Pi_Z=D_Z\circ\varphi$ is near $\Pi_0$ in the $\mathcal{C}^1$-topology and its fixed point $p_0(Z)$ is near $p_0$. Since the eigenvalues of $D\Pi_Z(p_0(Z))$ depend continuously on $Z$, it follows that $p_0(Z)$ is a hyperbolic fixed point of $\Pi_Z$. It proves that $\mathcal{W}_p^{\infty}(0)$ is open in $\mathcal{W}_p^{\infty}$.

Now, let $Z_0\in \mathcal{W}_p^{\infty}\setminus \mathcal{W}_p^{\infty}(0)$. It means that $D\Pi_0(p_0)$ has an eigenvalue of modulus $1$. Let $r_0$ be a point of $\Gamma_0\cap M^+$ between $p_+$ and $q$, and consider a tubular flow box of $X_0$ around $r_0$ which does not intersect $\s$, with coordinates $(s,u_1,u_2)$ such that $X_0=(1,0,0)$ and $\Gamma_0$ is given by $u_1=u_2=0$. We can use bump functions to construct a vector field $X_{\dg}$ such that $X_{\dg}=X_0$ outside this flow box, $\Gamma_0$ is still an orbit of $X_{\dg}$ and the map induced by the flow of $X_{\dg}$ between the two faces of the flow box which are transverse to $X_0$ is given by $(u_1,u_2)\mapsto e^{\dg}(u_1,u_2)$ near the origin. If $Z_{\dg}=(X_{\dg},Y_0)$, then $Z_{\dg}\in\mathcal{W}_p^{\infty}$, it has the same $\s$-polycycle $\Gamma_0$ and the derivative of its first return map at $p_0$ is given by $e^{\dg}D\Pi_0(p_0)$. Since $D\Pi_0(p_0)$ has at most two eigenvalues, it follows that $e^{\dg}D\Pi_0(p_0)$ has no eigenvalues of modulus $1$ for every $\dg\neq 0$ sufficiently small, since  $|e^{\dg}\mu|=1$ only if $\dg=-\ln|\mu|$, where $\mu$ is an eigenvalue of $D\Pi_0(p_0)$. In this case, $Z_{\dg}\in \mathcal{W}_p^{\infty}(0)$ and $Z_{\dg}\rightarrow Z_0$ as $\dg\rightarrow 0$. It proves that $\mathcal{W}_p^{\infty}(0)$ is dense in $\mathcal{W}_p^{\infty}$.

\subsection{Proof of Theorem \ref{revbif_thm}}\label{proof_revbif}

We first prove Proposition \ref{revbif_prop} and then we prove Theorem \ref{revbif_thm} in Subsection \ref{proof_revgerm}.

We extend the constructions of Section \ref{proof_revss} to obtain first return maps for unfoldings of $Z_0$. In the sequel we analyze the existence of the fixed points of the first return maps which is used to define the set $\Lambda_p^1$ and conclude the proof of Proposition \ref{revbif_prop}.

\subsubsection{The first return map of a family in $\mathcal{W}_p^{\infty}(1)$}

Let $Z_{\ag}=(X_{\ag},Y_{\ag})\in\mathcal{W}_p^{\infty}(1)$ and consider the coordinate system and the sections $\s_{\e}=f^{-1}(\e)$ and $\s_{-\e}=\varphi(\s_{\e})$ used in Subsection \ref{returnrev_sec}, which do not depend on $\ag$.

Since $p$ is a two-fold singularity of $Z_0$ and fold singularities are persistent under small perturbations, it follows that there exists  a neighborhood $U_0\subset \s$ of $p$ such that, for $\ag$ sufficiently small, $X_{\ag}$ has a curve of fold singularities in $U_0$ which depends smoothly on $\ag$. Moreover, since $Z_{\ag}$ is locally $\varphi$-weakly reversible at these points, we can use the same arguments of Subsection \ref{returnrev_sec} to see that $S_{X_{\ag}}=S_{Y_{\ag}}:=S_{\ag}$ is composed by hyperbolic two-fold singularities of $Z_{\ag}$ and that each $q\in U_0$ satisfies either $q\in\s^c$ or $q\in S_\ag$. Thus $S_\ag$ splits $U_0$ into two subsets $\s^{c}_{+,\ag}$ and $\s^c_{-,\ag}$, where the orbits of $Z_{\ag}$ passing through $\s^c_{+,\ag}$ cross $\s$ from $M^-$ to $M^+$ and the orbits of $Z_{\ag}$ passing through $\s^c_{-,\ag}$ cross $\s$ from $M^+$ to $M^-$.

Analogously to Subsection \ref{returnrev_sec}, we construct the transition map $T_{\ag}:W_{\ag}\rightarrow\varphi(W_{\ag}) $ of $Z_{\ag}$, where $W_\ag=\varphi(T_{+,\ag}(\overline{\s^c_{+,\ag}}))$ and $T_{+,\ag}:\overline{\s^c_{+,\ag}}\rightarrow \s_{\e}$ is the map induced by the orbits of $X_{\ag}$ from $\s$ to the transversal section $\s_{\e}$. Moreover, $T_{\ag}=\varphi|_{W_{\ag}}$ for every $\ag$. We notice that the boundary of $W_{\ag}$ near $p_0$ is the curve
$$\partial W_{\ag}=\varphi(T_{+,\ag}(S_{\ag})),$$
which is the image of the curve of two-fold singularities of $Z_{\ag}$. Since the orbits of $X_{\ag}$ through the points of $S_{\ag}$ reach $\s_{\e}$ transversally, it follows from the Implicit Function Theorem that $\partial W_{\ag}$ is a smooth curve which depends smoothly on $\ag$. Hence, there exists a smooth function $h(\ag,w)$ defined for $\ag$ small and $w\in\s_{-\e}$ near $p_0$, such that $\dfrac{\partial h}{\partial w}(0,p_0)\neq (0,0)$ and
$$W_{\ag}=\{w;\ h(\ag,w)\geq 0\}\quad \textrm{and}\quad \partial W_{\ag}=\{w;\ h(\ag,w)= 0\}.$$
In particular, $h(0,p_0)=0$.

Finally, since $\Gamma_0$ is a $\s$-polycycle of $Z_0$, we have seen that there exists a germ of diffeomorphism $D_0:(\s_\e,p_+)\rightarrow(\s_{-\e},p_-)$ induced by crossing orbits of $Z_0$. From transversality and the smooth dependence on the initial conditions and parameters, for $\ag$ sufficiently small there exists a diffeomorphism  $D_\ag$ from a neighborhood of $p_+$ in $\s_\e$ into $\s_{-\e}$ induced by crossing orbits of $Z_{\ag}$, which depends smoothly on $\ag$.

So, for each $\ag$, we can construct a first return map $P_{\ag}: W_{\ag}\subset \s_{-\e}\rightarrow \s_{-\e}$ induced by the orbits of $Z_{\ag}$ which is the restriction of the diffeomorphism given by:
$$\Pi_{\ag}(w)=D_{\ag}(\varphi(w)).$$

\subsubsection{Fixed points of the first return map}

Let $$\mathcal{K}(\ag,w)=\Pi_{\ag}(w)-w=D_{\ag}(\varphi(w))-w,$$
and notice that
$$\mathcal{K}(0,p_0)=0 \textrm{ and }\dfrac{\partial \mathcal{K}}{\partial w}(0,p_0)= D\Pi_0(p_0)-I.$$

Since $Z_0\in \mathcal{W}_p^{\infty}(0)$, $p_0$ is a hyperbolic fixed point of $\Pi_0$ and it follows that $\dfrac{\partial \mathcal{K}}{\partial w}(0,p_0)$ is an invertible $2\times 2$ matrix. Thus, from the Implicit Function Theorem, there exist a neighborhood $U$ of $p_0$ in $\s_{-\e}$ and a unique smooth function $w^*(\ag)$ for $\ag$ near the origin such that, for $w\in U$, $\mathcal{K}(\ag, w)=0$ if and only if $w=w^*(\ag)$. Moreover, $w^*(0)=p_0$ and
$$w^*(\ag)=p_0-\left(D\Pi_0(p_0)-I\right)^{-1}\dfrac{\partial \Pi_{\ag}}{\partial \ag}(p_0)\Big|_{\ag=0}\ag+\er(\ag^2).$$

Now, we have to analyze when $w^*(\ag)$ belongs to the domain of $P_{\ag}$. More specifically, we have three options:
\begin{enumerate}
	\item If $w^*(\ag)\in \textrm{int}(W_{\ag})$, then $Z_{\ag}$ has a unique (one-loop) crossing limit cycle in a neighborhood of $\Gamma_0$.
	\item If $w^*(\ag)\in \partial W_{\ag}$, then $Z_{\ag}$ has a unique (one-loop) $\s$-polycycle through a two-fold singularity in a neighborhood of $\Gamma_0$.
	\item If $w^*(\ag)\notin W_{\ag}$, then $Z_{\ag}$ has no (one-loop) closed orbits in a neighborhood of $\Gamma_0$.
\end{enumerate}

In order to distinguish these cases, consider the smooth function
$$\rho(\ag)=h(\ag,w^*(\ag)),$$
which satisfies $\rho(0)=h(0,p_0)=0$ and
\begin{equation}\label{rho_eq}
	\rho'(0)=\dfrac{\partial h}{\partial \ag}(0,p_0)-\dfrac{\partial h}{\partial w}(0,p_0)\left(D\Pi_0(p_0)-I\right)^{-1}\dfrac{\partial \Pi_{\ag}}{\partial \ag}(p_0)\Big|_{\ag=0}.
\end{equation}

\subsubsection{The set $\Lambda_p^1$ and conclusion of the proof}

Let $\Lambda^1_p$ be the set of all $Z_{\ag}\in \mathcal{W}_p^{\infty}(1)$ such that $\rho'(0)\neq 0$. It means that the fixed point $w^*(\ag)$ of $\Pi_{\ag}$ crosses the curve $\partial W_{\ag}$ with nonzero velocity at $\ag=0$. Notice that this condition does not depend on the choice of the function $h$.

If $Z_{\ag}\in\Lambda^1_p$, then $\rho(\ag)=\rho'(0)\ag+\er(\ag^2)$ and, for $\ag$ sufficiently small, $w^*(\ag)\in \textrm{int}(W_{\ag})$ if, and only if, $\rho'(0)\ag>0$, and $w^*(\ag)\notin W_{\ag}$ if, and only if, $\rho'(0)\ag<0$. Taking a cylindrical neighborhood $\mathcal{V}_0$ of $\Gamma_0$ such that $\mathcal{V}_0\cap \s_{-\e}=U$, we conclude that $Z_{\ag}$ has a unique (one-loop) crossing limit cycle inside $\mathcal{V}_0$ when $\rho'(0)\ag>0$ and it has no (one-loop) closed orbits in $\mathcal{V}_0$ when $\rho'(0)\ag<0$.

Now, we prove that $\Lambda^1_p$ is open and dense in $\mathcal{W}_p^{\infty}(1)$. From Theorem \ref{revss_thm}, $\mathcal{W}_p^{\infty}(0)$ is open in $\mathcal{W}_p^{\infty}$. Since all the objects in \eqref{rho_eq} depend continuously on the family $Z_{\ag}$, it follows that $\Lambda^1_p$ is open.

Let $Z_{\ag}\in \mathcal{W}_p^{\infty}(1)\setminus\Lambda^1_p$ and let $\xi$ be a vector tangent to $\s_{-\e}$ at $p_0$ such that $\dfrac{\partial h}{\partial w}(0,p_0)\left(D\Pi_0(p_0)-I\right)^{-1}\xi\neq 0$. As in the proof of Theorem \ref{refractivebif_thm}, we can use bump functions to construct, for each $\dg$ small, a family $Z_{\ag}^{\dg}=(X_{\ag}^{\dg},Y_{\ag})$ such that $X_{\ag}^{\dg}=X_{\ag}$ outside a small neighborhood of a point of $\Gamma_0\cap M^+$ which does not intersect $\s$, $X_{0}^{\dg}=X_0$. Since the modification vanishes for $\alpha=0$, we have that $Z^\delta_0=Z_0$, thus the $\Sigma$-polycycle $\Gamma_0$ of $Z_0$ is preserved, and, taking such a neighborhood disjoint from $U$, the family $Z^\delta_\alpha$ is still locally $\varphi$-weakly reversible at $p$, and the corresponding diffeomorphism is given by $\Pi_{\ag}^{\dg}(w)=\Pi_{\ag}(w)+\dg\ag\xi+\er(\ag^2)$. In this case $Z_{\ag}^{\dg}\in\mathcal{W}_p^{\infty}(1)$, the sets $W_{\ag}$ are preserved and $\rho'(0)$ is replaced by $-\dg\dfrac{\partial h}{\partial w}(0,p_0)\left(D\Pi_0(p_0)-I\right)^{-1}\xi\neq 0$, for $\dg\neq 0$. Since $Z_{\ag}^{\dg}\rightarrow Z_{\ag}$ as $\dg\rightarrow 0$, it follows that $\Lambda^1_p$ is dense in $\mathcal{W}_p^{\infty}(1)$, which finishes the proof of Proposition \ref{revbif_prop}.

\begin{remark}
	If the unfolding $Z_{\ag}$ does not change the vector fields in a neighborhood of $p$, as it happens in the example of Subsection \ref{example2_sec}, then $W_{\ag}=W_0$ for every $\ag$ and $\dfrac{\partial h}{\partial \ag}\equiv 0$. In this case, \eqref{rho_eq} shows that $Z_{\ag}\in\Lambda_p^1$ if, and only if, the vector
	$$\left(D\Pi_0(p_0)-I\right)^{-1}\dfrac{\partial \Pi_{\ag}}{\partial \ag}(p_0)\Big|_{\ag=0}$$
	is not contained in the tangent space $T_{p_0}\partial W_{0}$, which is the image of the tangent space of the curve of two-fold singularities $S_0$ at $p$. In the general case, the term $\dfrac{\partial h}{\partial \ag}(0,p_0)$ takes into account the displacement of the curve of two-fold singularities of $Z_{\ag}$.
\end{remark}

\subsubsection{Proof of Theorem \ref{revbif_thm}}\label{proof_revgerm}

The proof follows the same steps of the proof of Theorem \ref{refractivebif_thm} (Subsection \ref{proof_refgerm}), using the coordinate system and the sections $\s_{\pm\e}$ of Subsection \ref{returnrev_sec}, which do not depend on $Z$, and the fact that the flows of $X$ and $Y$ depend on $(Z,w,t)$ in a $\mathcal{C}^1$ way in the Banach space $\mathfrak{X}^r_{\varphi}(K)$. The adaptations are the following.
\begin{itemize}
	\item The displacement map is replaced by $w\mapsto\Pi_Z(w)-w$, where $\Pi_Z=D_Z\circ\varphi$ is the diffeomorphism whose restriction to $W_Z$ is the first return map of $Z$. As in Subsection \ref{returnrev_sec}, the reversibility gives the transition map $\varphi|_{W_Z}$, and the convexity of $t\mapsto f(\varphi_X(w,t))$ (since $X^2f>0$ near $p_0$) ensures that the map induced by $X$ from $\overline{\s^c_{+,Z}}$ to $\s_{\e}$ is injective, without using Vishik's normal form for $Z$.
	\item The invertibility of $M_0$ is replaced by the hyperbolicity of $p_0$, which gives a unique $\mathcal{C}^1$ fixed point $w^*(Z)$ of $\Pi_Z$, also hyperbolic.
	\item The function $Xf$ is replaced by a $\mathcal{C}^1$ function $h(Z,w)$ such that $W_Z=\{h(Z,\cdot)\geq 0\}$, $\partial W_Z=\{h(Z,\cdot)=0\}$ and $\frac{\partial h}{\partial w}(Z_0,p_0)\neq0$, which is the normal coordinate to the curve $\partial W_Z=\varphi(T_{+,Z}(S_Z))$, where $S_Z$ is parameterized through the Implicit Function Theorem applied to $Xf$. Then $F_{\varphi}(Z)=h(Z,w^*(Z))$.
	\item The constant $K_0$ is replaced by $\rho'(0)$. Taking $W=(B,0)$, where $B$ is supported away from $\s$ and $U$ as in the proof of the density of $\Lambda_p^1$, we have that $W_{Z_0+\ag W}=W_{Z_0}$ and, from \eqref{rho_eq}, $DF_{\varphi}(Z_0)W$ is a positive multiple of $\rho'(0)\neq0$. For a general family $Z_{\ag}\in\mathcal{W}_p^{\infty}(1)$, $F_{\varphi}(Z_{\ag})$ and $\rho(\ag)$ differ by a positive continuous factor, which shows that $\Lambda_p^1$ is composed by the families which are transverse to $\Xi^1_{\varphi}$ at $Z_0$.
\end{itemize}

\section*{Acknowledgements}
Marco A. Teixeira is partially supported the Brazilian CNPq grant 301646/2022-8.

\section*{Declaration of generative AI and AI-assisted technologies in the manuscript preparation process}
During the preparation of this work the authors used Claude (Anthropic) to assist, based on the authors' notes and under their guidance, with the writing, language revision and organization of the text, including the presentation of the proofs, the checking of computations, and the preparation of the schematic figures. After using this tool, the authors reviewed and edited the content as needed and take full responsibility for the content of the published article.

\end{document}